\documentclass[11pt]{article}

\usepackage{fullpage}
\usepackage[T1]{fontenc}
\usepackage{lmodern}
\usepackage{amsmath,amssymb,amsthm,mathtools}
\usepackage{booktabs}
\usepackage{graphicx}
\usepackage{float}
\usepackage{xcolor}
\usepackage[most]{tcolorbox}
\usepackage{aliascnt}

\usepackage[round]{natbib}
\usepackage{hyperref}
\providecommand{\doi}[1]{\href{https://doi.org/#1}{doi:\nolinkurl{#1}}}
\usepackage[capitalise]{cleveref}
\hypersetup{
  colorlinks=true,
  linkcolor=blue,
  citecolor=blue!70!black,
  urlcolor=blue
}

\newtheorem{theorem}{Theorem}[section]
\newaliascnt{hairertheorem}{theorem}
\newtheorem{hairertheorem}[hairertheorem]{Theorem}
\aliascntresetthe{hairertheorem}
\newaliascnt{lemma}{theorem}
\newtheorem{lemma}[lemma]{Lemma}
\aliascntresetthe{lemma}
\newaliascnt{proposition}{theorem}
\newtheorem{proposition}[proposition]{Proposition}
\aliascntresetthe{proposition}
\newaliascnt{analysisproposition}{theorem}
\newtheorem{analysisproposition}[analysisproposition]{Proposition}
\aliascntresetthe{analysisproposition}
\newaliascnt{corollary}{theorem}
\newtheorem{corollary}[corollary]{Corollary}
\aliascntresetthe{corollary}
\theoremstyle{definition}
\newaliascnt{definition}{theorem}
\newtheorem{definition}[definition]{Definition}
\aliascntresetthe{definition}
\newaliascnt{assumption}{theorem}

\aliascntresetthe{assumption}
\theoremstyle{remark}
\newtheorem*{remark}{Remark}

\crefname{hairertheorem}{Theorem}{Theorems}
\Crefname{hairertheorem}{Theorem}{Theorems}

\crefname{analysisproposition}{Proposition}{Propositions}
\Crefname{analysisproposition}{Proposition}{Propositions}

\definecolor{resultgray}{RGB}{246,246,246}
\definecolor{gniyellow}{RGB}{255,249,225}
\definecolor{analysisblue}{RGB}{237,245,252}
\tcbset{resultbox/.style={enhanced,breakable,lines before break=4,
  boxrule=0pt,arc=0pt,left=9pt,right=9pt,top=4pt,bottom=4pt,
  before skip=10pt,after skip=10pt}}
\tcolorboxenvironment{theorem}{resultbox,colback=resultgray,colframe=resultgray}
\tcolorboxenvironment{lemma}{resultbox,colback=resultgray,colframe=resultgray}
\tcolorboxenvironment{proposition}{resultbox,colback=resultgray,colframe=resultgray}
\tcolorboxenvironment{corollary}{resultbox,colback=resultgray,colframe=resultgray}
\tcolorboxenvironment{hairertheorem}{resultbox,colback=gniyellow,colframe=gniyellow}
\tcolorboxenvironment{analysisproposition}{resultbox,colback=analysisblue,colframe=analysisblue}
\numberwithin{equation}{section}

\newcommand{\R}{\mathbb{R}}
\newcommand{\C}{\mathbb{C}}
\newcommand{\step}[1]{\par\smallskip\noindent\textit{#1}\ }

\newcommand{\norm}[1]{\lVert #1\rVert}
\newcommand{\inner}[2]{\left\langle #1,#2\right\rangle}

\title{\Large\bfseries Heavy-ball acceleration beyond quadratics via Verlet energies\\[0.25em]
  {\normalfont\small\itshape Version 1. Feedback is welcome}}
\author{
  \textbf{Antonio Orvieto}\\[0.4em]
  {\small ELLIS Institute T\"ubingen, MPI for Intelligent Systems, T\"ubingen AI Center}
}
\date{}

\begin{document}
\maketitle

\begin{abstract}
In 1964, Polyak showed that adding momentum to gradient descent can
speed up convergence near the minimum of a strongly convex function
with continuous second derivatives. On strongly convex quadratics,
the heavy-ball method achieves this asymptotic rate from
any initialization, with the same square-root dependence on the Hessian
condition number $\kappa$ as Nesterov's method. For decades, researchers
asked whether heavy-ball could also match Nesterov's iteration complexity
beyond quadratics. In 2025, Goujaud, Taylor, and Dieuleveut showed that no fixed momentum and
learning rate give heavy-ball an accelerated worst-case asymptotic rate on all smooth
strongly convex functions, even when both are tuned to the smoothness and strong
convexity constants. This leaves open
what rates are possible when the step size and momentum can also depend
on bounds on higher derivatives and on an upper bound on the initial
error in function value. Following the established continuous-time interpretation of momentum
as a damped mechanical system, we write one heavy-ball iteration as a
symplectic St\"ormer--Verlet step between two damping updates. Translating
continuous-time acceleration into an iteration bound requires turning
local energy-conservation estimates from geometric numerical integration
into a convergence guarantee for the full optimization trajectory.
Our contribution is to revisit the theory of modified Hamiltonians for
St\"ormer--Verlet, quantifying the radius on which these estimates hold
and controlling their constants uniformly over a region containing all
iterates, independently of $\kappa$. This gives a Lyapunov function and
one fixed step size valid throughout optimization. For smooth strongly
convex objectives with a Lipschitz Hessian, we show that heavy-ball
started with zero momentum halves the initial error in function value
within $O(\kappa^{3/4})$ iterations. Under uniform factorial bounds on
higher derivatives, our control of the analytic radius improves the
bound to $O(\sqrt\kappa(1+\log\kappa))$ iterations, with explicit
parameter choices and numerical constants. In both estimates,
we allow tuning momentum and learning rate using the derivative bounds and any prescribed
positive upper bound on the initial error in function value. We hold these bounds and the
smoothness constant fixed as $\kappa$ grows. To the best of our knowledge, these are
the first accelerated iteration bounds for heavy-ball that apply uniformly to
strongly convex objectives with the prescribed higher-order regularity and to every
starting point in a ball of any prescribed, $\kappa$-independent radius around the minimizer.
\end{abstract}

\noindent\hfill
\begin{minipage}{0.72\linewidth}
\small\raggedright
\textit{``[\ldots] your version of Lyapunov function looks attractive.
Hope you'll be able to extend the results for non quadratic case.''}\par
\smallskip
{\raggedleft---Boris Polyak, 15 September 2020\\
In a private reply to the author about an early draft of \citet{orvieto}.\\
This work builds on that paper's modified Hamiltonian for quadratics.\par}
\end{minipage}\par

\section*{Introduction}

We consider unconstrained minimization of a convex function $f:\R^d\to\R$.
We assume $f$ is twice continuously differentiable ($f\in C^2(\R^d)$)
and $L$-smooth.\footnote{That is,
$\norm{\nabla f(x)-\nabla f(y)}\le L\norm{x-y}$ for all
$x,y\in\R^d$, where $\norm{\cdot}$ is the Euclidean norm.}
For any minimizer $x_\star$, write $F(x):=f(x)-f(x_\star)$ for the error in function value.

For smooth convex functions, gradient descent (GD) guarantees
$F(x_k)=O(1/k)$ after $k$ gradient evaluations. \citet{nesterov83}
introduced accelerated gradient descent (AGD), which achieves $O(1/k^2)$ and matches the lower bound of
\citet{nemirovski-yudin} in sufficiently high dimension. Interestingly, this difference is also visible
in continuous time. As the step size $\alpha$ vanishes, GD and AGD give
rise to the equations
\begin{align*}
 \dot x(t)+\nabla f(x(t))&=0,\tag{GD-ODE}\\
 \ddot x(t)+\frac{r}{t}\dot x(t)+\nabla f(x(t))&=0.\tag{AGD-ODE}
\end{align*}
Here $t=k\alpha$ for GD and $t=k\sqrt\alpha$ for AGD. Along gradient
flow, $F(x(t))$ decays as $O(1/t)$. For the second equation, started
from $x(0)=x_0$ with $\dot x(0)=0$, it decays as $O(1/t^2)$ when
$r\ge3$. \citet*{su} identified the AGD limit with $r=3$, continuing
the study of iterative methods through continuous-time equations
that goes back to \citet{gavurin}.

\textbf{Polyak and Nesterov Methods.} Two changes bring AGD about. The first is the addition of momentum,
which carries a fraction $\beta_k$ of the previous step into the next
one. The second is a change in \textit{where we evaluate the gradient}, from
$x_k$ to $x_k+\beta_k(x_k-x_{k-1})$. \textit{Are both changes necessary for
acceleration?} The limiting differential equation alone cannot settle
this question: the effect of shifting
the gradient evaluation point disappears in the small-step limit.

However, momentum alone can accelerate convergence near the minimizer.
\citet{polyak64} showed this for strongly convex functions with continuous
second derivatives, nearly two decades before his student \citet{nesterov83} proposed
AGD. Polyak's heavy-ball (HB) method keeps the gradient at $x_k$. With constant
step size $\alpha$ and momentum $\beta$, its update is
\begin{equation*}
 x_{-1}=x_0,\qquad
 x_{k+1}=x_k+\beta(x_k-x_{k-1})-\alpha\nabla f(x_k). \tag{HB}
\end{equation*}
AGD makes the second change as well, evaluating the gradient at the
extrapolated point. With the same initialization, its update is
\begin{equation*}
 x_{k+1}=x_k+\beta(x_k-x_{k-1})
 -\alpha\nabla f\bigl(x_k+\beta(x_k-x_{k-1})\bigr). \tag{AGD}
\end{equation*}
Suppose the Hessian eigenvalues lie between $\mu>0$ and $L$, and write
$\kappa=L/\mu$ for the condition number. With suitable parameters,
\citet{polyak64} obtained a local asymptotic rate for HB with a square-root dependence on
$\kappa$. On quadratics the Hessian is constant, so the same rate holds
from any initial point, as \citet{lessard} show. AGD achieves the same
square-root dependence on the full smooth strongly convex class with
$\alpha=1/L$ and $\beta=(\sqrt\kappa-1)/(\sqrt\kappa+1)$.\footnote{AGD uses the same
recurrence in the smooth convex setting discussed above, where the momentum
coefficient $\beta_k$ varies with $k$. Here the known condition number
allows a constant choice of $\beta$.}
From any initial point, the bounds in \citet{nesterov18} give $O(\sqrt\kappa)$ AGD iterations to reach
$F(x_k)\le F(x_0)/2$, compared with $O(\kappa)$ for GD with the same
step size.

\textbf{How far does Polyak's result extend beyond quadratics?}
\citet*{lessard} gave a one-dimensional strongly convex
function with Lipschitz gradient on which HB fails to converge with
Polyak's quadratic-optimal parameters. \citet*{ghadimi-global} showed that a different choice of momentum and learning rate lets HB match the $O(\kappa)$ iteration bound of GD from any starting point. Another line of work connects AGD's acceleration to stable numerical
integration. In Hamiltonian mechanics, symplectic integrators can keep
the energy error small over many steps. \citet{shi-symplectic}
studied a high-resolution equation that captures the effect of evaluating
the gradient at the extrapolated point. Applied to this equation,
symplectic Euler gives a method close to Nesterov's with the same
accelerated rate. However, HB too admits a symplectic St\"ormer--Verlet
step between two damping updates (\autoref{lem:hb-reduction}).
Moreover, \citet{zhang-euler} recovered AGD by applying explicit Euler
to a different differential equation. As a result, symplectic discretization of an accelerated ODE can be ruled out as a necessary condition for acceleration.  

Until recently, it remained open whether any fixed parameter pair could accelerate HB
on the full smooth strongly convex class. \citet*{gtd-nonacc} settled this question by proving that \textit{no fixed
choice of step size and momentum gives HB an accelerated worst-case
asymptotic rate on smooth strongly convex functions}, even when both momentum and learning rate are tuned to
$\mu$ and $L$. This rules out acceleration from arbitrary starts even for $C^\infty$ functions with prescribed positive bounds on higher derivatives through any fixed order.
However, their result leaves open how fast HB can converge when we tune momentum and learning rate using these bounds and an upper bound on the initial error in function value, $F(x_0)=f(x_0)-f(x_\star)$.\footnote{Polyak's optimal momentum and learning rate on quadratics depend only on $\mu$ and $L$. The same choices therefore apply at every starting point, however large $F(x_0)$ is. Section~\ref{sec:bounded-starting-error} explains when our choice of momentum and learning rate changes.}

\textbf{Outline and contributions.} Our discussion builds on the connection between momentum methods and the numerical integration of Hamiltonian systems. \citet{mj-momentum} used a modified energy for symplectic Euler to show when HB can converge at its local rate even from starting points farther from the minimizer. They recover the accelerated square-root dependence on $\kappa$ when the learning rate is a fixed fraction of $1/L$ and they neglect a small energy error. Keeping this error in their bound can require a smaller learning rate as $\kappa$ grows, as we explain in \autoref{sec:energy-comparison}. We proceed along similar lines, starting from the modified Hamiltonian for Verlet that \citet{orvieto} used to analyze HB on quadratics. Beyond quadratics, we use the derivative bounds and an upper bound $B$ on $F(x_0)$ to control how much the energy can change at each step. With one choice of momentum and learning rate for the whole class, we can then bound how many iterations suffice to halve $F(x_0)$ from any allowed start.

\begin{enumerate}
\item Following the setup of \citet{orvieto}, we first write one HB iteration as a Verlet step between two damping updates (\autoref{sec:elem-verlet}). We then extend the modified Hamiltonian construction in that paper to strongly convex quadratics (\autoref{sec:elem-quadratic}). The proof shows how to turn the energy conserved by Verlet into a Lyapunov function that decreases at every HB iteration. We use this construction as a guide for general strongly convex objectives.
\item Beyond quadratics, the energy can change during the Verlet step. Our master theorem (\autoref{thm:transfer}) shows how small that change must be, relative to the energy at the start of the step, for the Lyapunov function to decrease by a fixed fraction. The proof also keeps every iterate and intermediate Verlet stage inside the region where the energy estimate holds.
\item A Lipschitz Hessian limits how much curvature varies in one Verlet step. We can use the same corrected energy as on quadratics and choose a step size that makes the Lyapunov function decrease. The master theorem then gives $F(x_k)\le F(x_0)/2$ within $O(\kappa^{3/4})$ iterations (\autoref{sec:lipschitz-hb}). Under uniform factorial bounds on higher derivatives, the rate improves to $O(\sqrt\kappa(1+\log\kappa))$ iterations (\autoref{sec:verlet}). Both bounds hold with $L$, the derivative bounds, and $B$ fixed as $\kappa$ grows, so the starting region need not shrink. At fixed normalized analytic radius, any fixed choice of momentum and learning rate that converges throughout the class can require $\Omega(\sqrt\kappa\log\kappa)$ iterations to halve $F(x_0)$ for the first time (\autoref{thm:analytic-lower-bound}).
\item For the analytic rate (Section~\ref{sec:proof-verlet}), we introduce the complex analysis we need and recall the modified Hamiltonian results of \citet*{hairer}. Rescaling gives an explicit analytic radius in terms of the derivative bounds and $B$. We use it to bound the change in corrected energy over one Verlet step by an exponentially small fraction of the current mechanical energy.
\end{enumerate}

\textbf{AI assistance.} The author's earlier work studied the difference between heavy-ball and Nesterov's method in terms of acceleration. With coauthors, the author studied the role of explicit and symplectic Euler discretizations in \citet{zhang-euler} and the variational interpretation of Nesterov's method in \citet{zhang-variational}.
On September 10, 2026, the author worked out an initial proof of the $O(\kappa^{3/4})$ bound with GPT-5.6 Sol. Starting from the modified energy for HB on quadratics in the 2023 preprint of \citet{orvieto}, the author asked whether that Lyapunov function extends to objectives with a Lipschitz Hessian. A few more prompts about connections to the treatment of long-time energy conservation in \emph{Geometric Numerical Integration} by \citet*{hairer} gave an initial proof of the $O(\sqrt\kappa(1+\log\kappa))$ bound.
The author spent nearly three months revising the proof with GPT-6.0 Astra and Moonshot Kimi K3. The main objective was to understand exactly what the proof needed beyond the results in the book. The master theorem (Theorem~\ref{thm:transfer}) collects the optimization argument. Given the energy comparison, symmetry, and curvature in momentum, what remains is to bound the energy change in one undamped Verlet step.
The author wrote most of the manuscript's prose by prompting AI models paragraph by paragraph. The author read each draft, pointed out what was unclear, and asked for revisions, often several times for the same paragraph. Section~\ref{sec:analytic} took particular care. There the author repeatedly asked for a clearer account of why a proof about real iterates uses a holomorphic extension and how Cauchy's integral formula then bounds the Taylor coefficients. These were also the steps the author found hardest to understand. The \colorbox{analysisblue}{pale blue boxes} collect the facts from complex analysis needed for the proof. The author put the results from the book in \colorbox{gniyellow}{yellow boxes} to show exactly what still had to be proved for the master theorem.
The author met in person with Christian Lubich, one of the book's authors, to discuss the radius of analyticity. The book takes a complex neighborhood as given. Here the proof needs a radius that can be computed from the derivative bounds and used throughout the run. What surprised the author was that the energy at the beginning of the step appears as a factor in the bound on the change in modified energy. The author went through many revisions to understand why rescaling gives this factor and to explain the intuition behind it.
On December~5, the author revisited the constant in the analytic rate. Even for arbitrarily large analytic radii, the original contraction factor was approximately $1-(1.73\times10^{-7})/[\sqrt\kappa(1+\log\kappa)]$. A few exchanges with GPT-6.2 Astra Ultra suggested comparing two energy corrections to choose the step. At the same radii this raised the coefficient to $17/160$ \eqref{eq:final-hb-rate}.
To look for earlier proofs and identify closely related work, the author compiled citations by hand, checked the sources, and went back and forth between GPT Astra and Kimi K3 over a ranked list of 61 entries. The author used this ranking to select the comparisons in Section~\ref{sec:main-results}.

\section{Main results and comparison with recent work}\label{sec:main-results}

We first state our two iteration bounds for HB (\autoref{sec:main-iteration-bounds}). \autoref{sec:bounded-starting-error} explains how bounding $f(x_0)-f(x_\star)$ limits the rescaling in the counterexamples of \citet{gtd-nonacc}. A \hyperlink{rem:zero-momentum}{remark on zero initial momentum} closes that discussion. \autoref{sec:local-rates} compares rates measured from the first HB step with an acceleration claim that starts later. In \autoref{sec:energy-comparison}, we compare our results with the energy analysis of \citet{mj-momentum}.

\subsection{Iteration bounds from a prescribed starting region}\label{sec:main-iteration-bounds}

Suppose $f\in C^2(\R^d)$ and $\mu I\preceq\nabla^2 f(x)\preceq LI$ for all $x$, with $0<\mu\le L$. Fix $B>0$ and start HB with $x_{-1}=x_0$ and $F(x_0)\le B$. For each of the two regularity assumptions below, we choose one number $h$ before the first iteration and set the momentum $\beta$ and learning rate $\alpha$ to
\begin{equation*}
 \beta=e^{-h/\sqrt\kappa},\qquad \alpha=\frac{1+\beta}{2L}h^2.
\end{equation*}
One choice works for every allowed objective and start. Only the starting point must satisfy $F(x_0)\le B$. Each result proves that the entire trajectory stays in the stated region and gives an iteration bound for reaching $F(x_k)\le\varepsilon F(x_0)$ for any $0<\varepsilon<1$. Taking $\varepsilon=1/2$ gives the comparison with GD and AGD in the introduction.

\begin{tcolorbox}[resultbox,breakable=false,colback=resultgray,colframe=resultgray]
\textbf{Result 1. A Lipschitz Hessian (\autoref{thm:lip-hb-final}).}
Suppose the Hessian is $M_3$-Lipschitz on the region $F\le8B$, meaning that
\begin{equation*}
 \norm{\nabla^2 f(x)-\nabla^2 f(y)}_{\rm op}\le M_3\norm{x-y}
 \qquad\text{whenever } F(x),F(y)\le8B.
\end{equation*}
Set $\Gamma=M_3\sqrt B/L^{3/2}$ and choose $h=1/(4\sqrt{1+\Gamma\sqrt\kappa})$. Starting from $F(x_0)\le B$, this choice keeps every iterate in $F\le8B/5$ and every intermediate Verlet position in $F<8B$, where the Hessian bound holds. For every $k\ge0$,
\begin{equation*}
 F(x_k)\le\frac85\left(1-\frac{1}{48\sqrt\kappa\sqrt{1+\Gamma\sqrt\kappa}}\right)^k F(x_0).
\end{equation*}
In particular, $F(x_k)\le\varepsilon F(x_0)$ for every
\begin{equation*}
 k\ge\left\lceil48\sqrt\kappa\sqrt{1+\Gamma\sqrt\kappa}\log\frac{8}{5\varepsilon}\right\rceil .
\end{equation*}
\end{tcolorbox}

How far from the minimizer can we start as $\kappa$ grows? For this comparison, fix $L$ and a global Hessian Lipschitz bound $M_3>0$. For $x_{-1}=x_0$, the estimate of \citet{wang-local} gives $O(\sqrt\kappa\log(2\kappa))$ iterations to halve $F(x_0)$ within a starting ball whose radius shrinks as $\kappa^{-3/2}$. In Result~1 we can fix any $B>0$ before varying $\kappa=L/\mu$. Since $F(x)\le L\norm{x-x_\star}^2/2$, every point within distance $\sqrt{2B/L}$ of $x_\star$ is an allowed start for every $\kappa$. As $\mu$ decreases, we adjust the momentum and learning rate and obtain $O(\kappa^{3/4})$ iterations to halve $F(x_0)$ throughout this fixed ball. If $\Gamma\sqrt\kappa$ stays bounded, the count improves to $O(\sqrt\kappa)$.

\begin{tcolorbox}[resultbox,breakable=false,colback=resultgray,colframe=resultgray]
\hypertarget{res:analytic-overview}{}\textbf{Result 2. A uniform analytic radius (\autoref{cor:hb-units}).}
Suppose there is a number $\rho_f>0$ such that
\begin{equation*}
 \norm{D^jf(x)}_{\rm op}\le j!L\rho_f^{\,2-j}
 \qquad\text{for all }x\in\R^d\text{ and all }j\ge3.
\end{equation*}
Set $\rho=\rho_f\sqrt{L/B}$ and choose $h$ by the rule in \autoref{thm:hb}. Starting from $F(x_0)\le B$, this choice keeps every iterate in $F\le8B/5$ and every intermediate Verlet position in $F<5B/2$. For every $k\ge0$,
\begin{equation*}
 F(x_k)\le\frac85\left(1-\frac{17\min\{1,\rho\}}
 {160\sqrt\kappa(1+\log\kappa)}\right)^k F(x_0).
\end{equation*}
In particular, $F(x_k)\le\varepsilon F(x_0)$ for every
\begin{equation*}
 k\ge\left\lceil\frac{160\sqrt\kappa(1+\log\kappa)}
 {17\min\{1,\rho\}}\log\frac{8}{5\varepsilon}\right\rceil .
\end{equation*}
\end{tcolorbox}

At fixed $0<\rho<\infty$, Result~2 matches the AGD bound up to a logarithmic factor. Can we remove the logarithm? For each $\kappa$, choose a fixed momentum and learning rate that give convergence on the entire analytic class from every allowed $x_{-1}=x_0$. Already in dimension three, HB can take $\Omega_\rho(\sqrt\kappa\log\kappa)$ iterations to reach $F(x_k)\le F(x_0)/2$ for the first time (\autoref{thm:analytic-lower-bound}). Result~2 guarantees this reduction in the same order of iterations.

\subsection{Why bound the initial error in function value?}\label{sec:bounded-starting-error}

How can HB improve on GD given the counterexamples of \citet*{gtd-nonacc}? They allow any choice of momentum and learning rate. Fix $\mu$ and $L$, choose $\beta$ and $\alpha$, and ask for convergence on every $L$-smooth, $\mu$-strongly convex objective from every starting pair. Their theorem gives two possibilities.

\begin{tcolorbox}[resultbox,breakable=false,colback=red!4,colframe=red!4]
\textbf{Non-acceleration.} \citet[Theorem~3.6 and Corollary~3.7]{gtd-nonacc} prove that there is an absolute constant $C>0$ such that, for every $0<\mu<L$ and every fixed $(\alpha,\beta)$, at least one of the following holds.

\textit{Slow convergence on a quadratic.} On some $L$-smooth, $\mu$-strongly convex quadratic there is a starting pair for which
$\limsup_{k\to\infty}\norm{x_k-x_\star}^{1/k}\ge(\kappa-C)/(\kappa+C)$.

\textit{Cycling on a nonquadratic.} On some $L$-smooth, $\mu$-strongly convex objective in two dimensions there is a starting pair for which HB repeats a nonconstant cycle.

\citet{foto-1d} prove that the same alternative holds in one dimension, with the same constant $C$.
\end{tcolorbox}

\begin{figure}[H]
\centering
\includegraphics[width=\linewidth]{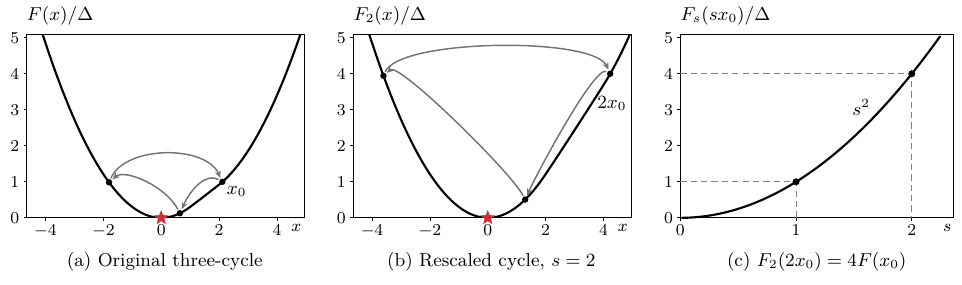}
\caption[Rescaling a heavy-ball cycle]{\textbf{Rescaling a heavy-ball cycle.}\newline
\textbf{(a)} HB visits the same three points in turn on this smoothed version of the example of \citet[Fig.~7]{lessard}. Uniformly averaging the original gradient over $[x-1/10,x+1/10]$ preserves its value at each cycle point $x$ because it is affine on each of those intervals. The leftmost dot is $x_{-1}$, the rightmost is $x_0$, and the star is the minimizer. Both objective plots show height above the minimum in units of $\Delta=f(x_0)-f(x_\star)$.\newline
\textbf{(b)} Can the same cycle persist when the Hessian varies more slowly? Following \citet[Lemma~5.4]{gtd-nonacc}, set $f_s(x)=s^2 f(x/s)$. Since $f_s'(sx)=sf'(x)$, scaling both starting points by $s$ gives the iterates $sx_k$. Since $f_s''(sx)=f''(x)$, the Hessian is constant except where it varies linearly between $1$ and $25$ over a distance $s/5$. Its Lipschitz constant is $24/(s/5)=120/s$, which is $60$ at $s=2$. The curvature bounds are the same in both panels, so Polyak's quadratic-optimal momentum $\beta=4/9$ and learning rate $\alpha=1/9$ apply at both scales.\newline
\textbf{(c)} How far above the minimum does the rescaled run start? Its minimizer is $sx_\star$, so $F_s(sx_0)=f_s(sx_0)-f_s(sx_\star)=s^2\Delta$. At $s=2$ the initial error in function value is $4\Delta$. A prescribed bound $F_s(sx_0)\le B$ therefore limits the scale to $s\le\sqrt{B/\Delta}$.}
\label{fig:cycle-rescaling}
\end{figure}

Can HB still cycle if we bound how fast the Hessian varies? For a cycle through equally spaced points on a circle, \citet[Theorem~5.2]{gtd-nonacc} construct a smooth objective with the same cycle whenever the momentum and learning rate lie in the interior of its parameter region. \autoref{fig:cycle-rescaling} illustrates their rescaling argument. Panel~(a) shows a one-dimensional cycle from \citet{lessard}. Panel~(b) doubles its scale. HB still cycles with the same momentum and learning rate, although the Hessian Lipschitz constant is now half as large. Panel~(c) shows that the starting value is now four times as far above the minimum.

Panel~(b) shows why a Hessian Lipschitz bound alone is insufficient. We can meet any prescribed $M_3>0$ by increasing $s$. Since $D^jf_s(sx)=s^{2-j}D^jf(x)$ for $j\ge3$, \citet[Section~5.3]{gtd-nonacc} obtain the same conclusion for any finite list of positive bounds on higher derivatives. Panel~(c) explains what changes when we also require $F_s(sx_0)\le B$. If the original Hessian Lipschitz constant is $M$ and $\Delta=f(x_0)-f(x_\star)$, the scale must satisfy
\begin{equation*}
 \frac{M}{M_3}\le s\le\sqrt{\frac{B}{\Delta}}.
\end{equation*}
If this interval is empty, every scale that meets the Hessian bound puts the starting point outside $F_s\le B$. Result~1 uses $M_3$ and $B$ together to choose momentum and learning rate. Rescaling both bounds as in the figure leaves $\Gamma=M_3\sqrt B/L^{3/2}$ unchanged, since $M_3$ becomes $M_3/s$ and $B$ becomes $s^2B$. Allowing a larger $B$ at the same $M_3>0$ gives a smaller learning rate and larger momentum. This choice works for every $x_{-1}=x_0$ with $F(x_0)\le B$.

Result~2 also requires a common analytic radius. The smooth examples of \citet[Lemma~5.3]{gtd-nonacc} agree with a quadratic near a cycle point and differ from it elsewhere. An analytic function on $\R^d$ that agrees with a quadratic on an open set agrees with it everywhere, so these examples fall outside Result~2.

\begin{samepage}
\begin{remark}[\hypertarget{rem:zero-momentum}{Zero initial momentum}]
Taking $x_{-1}=x_0$ makes the first HB step a gradient step. This matters because Results~1--2 measure progress relative to $F(x_0)=f(x_0)-f(x_\star)$. Suppose $x_0=x_\star$, so $F(x_0)=0$. If $x_{-1}\ne x_0$ and $\beta>0$, momentum alone moves the first iterate away from the minimizer. In \autoref{fig:cycle-rescaling} we start HB at two successive points on the cycle of \citet{lessard}. \citet{foto-1d} use the same initialization for their one-dimensional cycles. Even with $x_{-1}=x_0$, HB can still approach a cycle. \citet{liu-init} show this for a whole interval of starting points on a smooth objective with a Lipschitz Hessian.\footnote{For counterexamples from equal starts with momentum and learning rate chosen for fast convergence on quadratics, see \citet{pvt-answers} and \citet{pvt-discrete}. \citet{hernanz-rate} gives a sharp asymptotic lower bound on the worst-case distance factor from equal starts in dimensions three and higher.} Results~1--2 also use the derivative bounds and the upper bound $B$ on $F(x_0)$ to choose the momentum and learning rate.
\end{remark}
\end{samepage}

\subsection{When does the accelerated rate begin?}\label{sec:local-rates}

Counting from $x_{-1}=x_0$, \citet{ghadimi-global} guarantee that HB halves $F(x_0)$ within $O(\kappa)$ iterations on smooth strongly convex functions. In Result~1 we use the Hessian Lipschitz bound $M_3$ and an upper bound $B$ on $F(x_0)$ to choose the momentum and learning rate. With $L,M_3,B$ fixed, $O(\kappa^{3/4})$ iterations suffice from every allowed starting point.\footnote{For large $\kappa$, this choice falls outside the range covered by \citet{ghadimi-global}. If the Hessian Lipschitz bound $M_3>0$ holds globally, \citet{liu-init} also guarantee convergence with this choice whenever $F(x_0)\le B$.}

For strongly convex objectives with a globally Lipschitz Hessian, \citet[Corollary~1]{wang-averaged} claim that fixed momentum and learning rate eventually give a geometric factor of $1-\Theta(1/\sqrt\kappa)$ for the distance to the minimizer. How soon does this faster rate begin? Their estimate allows an initial period of order $\kappa$ iterations, up to logarithmic factors, and measures progress relative to the distance at the end of that period. It therefore leaves open how soon HB halves $F(x_0)$. Their erratum adds a condition on the eigenvectors of successive averaged Hessians. Even in one dimension, where this condition holds, \citet[p.~5]{gtd-riddles} identify a sign error in the proof of the claimed rate.

\subsection{What does a modified energy tell us about HB?}\label{sec:energy-comparison}

\citet[Proposition~9]{mj-momentum} adapt the construction of \citet*{hairer} to bound the change in a modified energy during one symplectic Euler step. For analytic objectives, their bound is proportional to the squared norm of the Hamiltonian gradient at the start of the step. They use this bound to show when damping guarantees convergence of HB. Our \hyperlink{res:analytic-overview}{Result~2} uses the same idea for Verlet to bound how many iterations suffice to halve $F(x_0)$.

Fix a smooth strongly convex $f$ with a Lipschitz Hessian and take all $x_{-1}=x_0$ with $F(x_0)\le B$. \citet[Eq.~(3)]{mj-momentum} define their condition number using the Hessian at $x_\star$. Applying their HB recurrence (36) to $f/L$ with our global $\kappa=L/\mu$ and eliminating the velocity gives momentum $\beta=1-2\sqrt{\alpha\mu}$ for learning rate $\alpha$ on $f$. Their Proposition~10 shows that, for a sufficiently small learning rate $\alpha$, HB converges from every start in this set. In the proof of Proposition~3, all these trajectories reach a neighborhood of $x_\star$ within a common finite time. The proposition therefore extends the local geometric rate to the whole set. Applying it to their linearization gives the following distance bound in our notation, with one constant $C=C(f,B,\alpha)$ for all these starts.
\begin{equation*}
 \norm{x_k-x_\star}\le C\left(1-\frac{\sqrt{\alpha\mu}}{2}\right)^k\norm{x_0-x_\star},\qquad k\ge0.
\end{equation*}
The bound holds from the first iterate because $C$ accounts for the time spent reaching that neighborhood.\footnote{For $\alpha L\le1/16$, the characteristic roots in their linearization (Eq.~(15)) have modulus strictly less than $1-\sqrt{\alpha\mu}/2$ for every Hessian eigenvalue in $[\mu,L]$. We use this upper bound in Proposition~3. With zero initial momentum, the initial state norm equals the initial distance. Using $\mu,L$ to convert distance to function value, $k\ge\log(2\kappa C^2)/\sqrt{\alpha\mu}$ suffices to halve $F(x_0)$.}

What happens as $\kappa$ grows? Since $\mu=L/\kappa$, the factor in our bound on the linearized HB iteration is $1-\sqrt{\alpha L}/(2\sqrt\kappa)$. If the learning rate $\alpha$ stays a fixed fraction of $1/L$, the numerator $\sqrt{\alpha L}$ stays constant. \citet[Definition~7]{mj-momentum} call the rate accelerated if the distance in phase space is bounded by $C_f e^{-ak/\sqrt\kappa}$ times the initial distance, with one $a>0$ for the class and a prefactor $C_f$ that may depend on the objective. Immediately before Proposition~11 they set aside an exponentially small energy error when characterizing acceleration. They give HB as an example in (36). Retaining the error in their stability proof can require a smaller learning rate as damping weakens.\footnote{In our notation, the damping estimate in their Appendix~D gives the sufficient condition $e^{-a/\sqrt{\alpha L}}\le c\sqrt{\alpha\mu}$, where $a,c>0$ depend on the bounds used in that proof.} Thus their theorem gives a rate for each fixed objective. To bound how soon HB halves $F(x_0)$ across objectives, one must also control the admissible learning rate and the prefactor $C$ across that class.

To choose the learning rate, we rescale the Verlet equations around each state by the size of the Hamiltonian gradient there. The factorial derivative bounds and $B$ then give a common radius of analyticity in the step size. We can keep the same number of terms in the modified energy throughout the region and bound its one-step error by an explicit fraction of the current energy (\autoref{thm:verlet}). To control the prefactor, we use the symmetry of Verlet under momentum reversal and bound the curvature of the modified energy in momentum. This quantifies how much energy the two damping updates remove. Adding a correction that couples position and momentum then gives a Lyapunov function that contracts at every HB iteration. Its bounds keep the iterates in the region and give the prefactor $8/5$ in the function-value estimate of \hyperlink{res:analytic-overview}{Result~2}.

\section{Preliminaries and notation}\label{sec:prelim}
\textbf{Boxed results.} We use \colorbox{gniyellow}{yellow boxes} for established results from geometric numerical integration, \colorbox{resultgray}{grey boxes} for results proved in this paper, and \colorbox{analysisblue}{pale blue boxes} for the standard analysis results recalled in \autoref{prop:analytic-facts} and \autoref{prop:cauchy-tools}.

\textbf{Smoothness.} Fix a dimension $d\ge1$. For integers $n\ge1$ and $j\ge0$, $C^j(\R^n)$ denotes the space of functions
$\R^n\to\R$ whose derivatives through order $j$ are continuous.
The space $C^\infty(\R^n)$ consists of functions with continuous derivatives
of every order. A map is $C^\infty$ \emph{near a set} $A$ if it is
defined and has continuous derivatives of every order on an open set
containing $A$. The set $A$ need not be open. For a map depending on
$(s,z)$, this means joint smoothness in all variables on such an open
neighborhood; its width need not be uniform over an unbounded set.
For vector-valued maps, regularity is understood componentwise.
We use $n=d$ for potentials and $n=2d$ for energies depending on
generalized positions and momenta.

\textbf{Norms and matrix order.} For $v\in\R^d$, we denote by $\norm v:=\sqrt{v^\top v}$ its Euclidean norm. For a matrix $A$, we denote by $\norm A_{\rm op}:=\sup_{\norm v=1}\norm{Av}$ its operator norm. A real square matrix $A$ is symmetric if $A^\top=A$. For symmetric matrices of the same size, we write $A\preceq B$ if $v^\top Av\le v^\top Bv$ for every $v$. The identity matrix is denoted by $I$.

\textbf{Multilinear maps.} The analysis of analytic potentials will require higher derivatives.
For integers $j,n,r\ge1$, a map $T:(\R^n)^j\to\R^r$ is
\emph{$j$-linear} if it is linear in each argument with the others fixed.
It is \emph{symmetric} if, for every permutation $\pi$ of
$\{1,\ldots,j\}$ and all $v_1,\ldots,v_j\in\R^n$,
\begin{equation*}
 T[v_{\pi(1)},\ldots,v_{\pi(j)}]=T[v_1,\ldots,v_j].
\end{equation*}
The same definitions apply to maps $(\C^n)^j\to\C^r$, with
complex linearity in each argument.

\textbf{Higher derivatives.} For $U\in C^j(\R^d)$, the $j$th derivative $D^jU(q)$ is the
$j$-linear map defined by
\begin{equation*}
 D^jU(q)[v_1,\ldots,v_j]
 :=\left.\frac{\partial^j}{\partial t_1\cdots\partial t_j}
 U\left(q+\sum_{i=1}^j t_i v_i\right)\right|_{t_1=\cdots=t_j=0}.
\end{equation*}
The chain rule makes $D^jU(q)$ linear in each argument.
Schwarz's theorem (equality of continuous mixed partial derivatives)
implies that it is symmetric.

\textbf{Norms of multilinear maps.} The operator norm of $D^jU(q)$ is
\begin{equation*}
 \norm{D^jU(q)}_{\rm op}
 :=\sup_{\norm{v_1}=\cdots=\norm{v_j}=1}
 \left|D^jU(q)[v_1,\ldots,v_j]\right|.
\end{equation*}
In particular, $DU(q)[v]=\nabla U(q)^\top v$ and
$D^2U(q)[v_1,v_2]=v_1^\top\nabla^2U(q)v_2$.
Their norms are $\norm{\nabla U(q)}$ and
$\norm{\nabla^2U(q)}_{\rm op}$, respectively.
For vector-valued maps, derivatives are taken componentwise; the same
operator norm uses the Euclidean norm of the output in place of its
absolute value.
For any $j$-linear map $T$, define $\norm T_{\rm op}$ in the same way.
Scaling each nonzero input to unit norm gives
\begin{equation*}
 \norm{T[v_1,\ldots,v_j]}
 \le\norm T_{\rm op}\prod_{i=1}^j\norm{v_i}.
\end{equation*}
If an input is zero, the inequality follows from multilinearity.

\section{Heavy-ball as damped St\"ormer--Verlet}\label{sec:elem-verlet}

We first change variables, then introduce the Hamiltonian dynamics and its St\"ormer--Verlet
discretization. We then add damping and eliminate the generalized
momentum to obtain exactly the ordinary heavy-ball recurrence.

\subsection{Change of variables}
Let $f\in C^2(\R^d)$ satisfy
$\mu I\preceq\nabla^2f(x)\preceq LI$ everywhere, with $0<\mu\le L$.
By strong convexity, $f$ has a unique minimizer $x_\star$.
Define $F(x):=f(x)-f(x_\star)$ and $\kappa:=L/\mu$.
Fix an initial point $x_0\in\R^d$ and choose $B>0$ such that
$F(x_0)\le B$. We impose this bound only at initialization. When $F(x_0)>0$, we may take $B:=F(x_0)$.

To simplify the connection with numerical integration, we use the following
change of variables:
\begin{equation*}\tag{N}\label{eq:elem-normalization}
 \ell:=\sqrt{B/L},\quad q:=\frac{x-x_\star}{\ell},\quad
 U(q):=\frac{F(x_\star+\ell q)}{B}.
\end{equation*}
Here $\ell$ is a fixed length scale, not an integration step.
The normalized initial point is $q_0:=(x_0-x_\star)/\ell$.
The chain rule gives
\begin{equation*}
 \nabla U(q)=\frac\ell B\nabla f(x_\star+\ell q),\quad
 \nabla^2U(q)=\frac1L\nabla^2f(x_\star+\ell q).
\end{equation*}
Thus
\begin{equation}\label{eq:normalized-bounds}
 U(0)=0,\quad U(q_0)=F(x_0)/B\le1,\quad
 \kappa^{-1}I\preceq\nabla^2U(q)\preceq I.
\end{equation}

Choose a step size $\alpha>0$, a momentum parameter $\beta\in\R$,
and a previous state $x_{-1}\in\R^d$. Starting from $x_{-1},x_0$,
the heavy-ball (HB) method is
\begin{equation*}
 x_{k+1}=x_k+\beta(x_k-x_{k-1})-\alpha\nabla f(x_k),\quad k\ge0.
\end{equation*}
For every $k\ge-1$, set $q_k:=(x_k-x_\star)/\ell$.
Subtract $x_\star$ from the recurrence and divide by $\ell$ to obtain
\begin{equation*}\tag{HB}\label{eq:normalized-hb}
 q_{k+1}=q_k+\beta(q_k-q_{k-1})-\alpha L\nabla U(q_k).
\end{equation*}
The gradient coefficient becomes $\alpha L$ because
$(\alpha/\ell)\nabla f(x_k)=(\alpha B/\ell^2)\nabla U(q_k)$
and $B/\ell^2=L$. Conversely, $x_k=x_\star+\ell q_k$ recovers
exactly the original HB iterates, at the same indices $k$.
Most importantly, for $F(x_0)>0$,
\begin{equation*}
 \frac{F(x_k)}{F(x_0)}=\frac{U(q_k)}{U(q_0)}.
\end{equation*}
A relative convergence rate for $U(q_k)$ therefore gives the same rate
for $F(x_k)$, with the same condition number $\kappa$.
If $F(x_0)=0$ and $x_{-1}=x_0$, HB stays at the minimizer, so no ratio is needed.
In what follows, we first prove each convergence rate for damped Verlet
on $U$. Writing $h>0$ for the Verlet time step, we then state a
corollary for HB on $f$, using $\alpha=(1+\beta)h^2/(2L)$ and
$F(x_k)=BU(q_k)$.

\subsection{Hamiltonian dynamics}
\begin{definition}[Hamiltonian dynamics]\label{def:hamiltonian}
Let $q,p\in\R^d$ denote generalized positions and momenta,
respectively. For a time-independent Hamiltonian $H\in C^1(\R^{2d})$,
Hamilton's equations are\footnote{The energy calculation below applies to
any differentiable solution. If $\nabla H$ is locally Lipschitz, every
initial state determines a unique solution on an open interval containing zero.
This holds, in particular, when $H\in C^2(\R^{2d})$.}
\begin{equation}\label{eq:hamiltonian_full}
 \dot p=-\nabla_qH(p,q),\quad \dot q=\nabla_pH(p,q).
\end{equation}
Following \citet{hairer}, we write $H(p,q)=H(p_1,\ldots,p_d,q_1,\ldots,q_d)$
with the momentum coordinates first.

\end{definition}

The scalar $H$ represents the total energy. The energy is constant along every differentiable solution, since
\begin{equation*}
 \frac{d}{dt}H(p(t),q(t))
 =\nabla_pH^\top\dot p+\nabla_qH^\top\dot q
 =-\nabla_pH^\top\nabla_qH+\nabla_qH^\top\nabla_pH=0.
\end{equation*}
For our purposes, it suffices to use a separable Hamiltonian with
quadratic kinetic energy:
\begin{equation}\label{eq:hamiltonian}
 H(p,q):=\frac12\norm p^2+U(q),\quad
 \dot p=-\nabla U(q),\quad \dot q=p.
\end{equation}

We discretize this system with the St\"ormer--Verlet method described by
\citet{hairer}.
Its symmetry and symplecticity will be defined and verified in
\autoref{sec:construction}.
The numerical updates need not preserve $H$.
We will compute its change and consider a corrected energy.
For quadratic potentials, the corrected energy is constant; for the
nonlinear potentials considered below, we will bound its change.

\begin{definition}[St\"ormer--Verlet]\label{def:verlet}
For the Hamiltonian \eqref{eq:hamiltonian}, start from a state
$(p_0,q_0)\in\R^{2d}$ and choose a step $h>0$.
Following \citet{hairer}, we write the St\"ormer--Verlet
updates in kick--drift--kick form. For $k\ge0$,
\begin{equation}\label{eq:verlet}
\begin{aligned}
 p_{k+1/2}&:=p_k-\frac h2\nabla U(q_k),\\
 q_{k+1}&:=q_k+hp_{k+1/2},\\
 p_{k+1}&:=p_{k+1/2}-\frac h2\nabla U(q_{k+1}).
\end{aligned}
\end{equation}
Each of these three updates is called a \textit{stage}. The one-step map is
$\Phi_h(p_k,q_k):=(p_{k+1},q_{k+1})$.
For a single step we omit the index $k$, write
$(p^+,q^+):=\Phi_h(p,q)$, and set $w:=p_{k+1/2}$.
Thus $w=p-h\nabla U(q)/2$, $q^+=q+hw$, and
$p^+=w-h\nabla U(q^+)/2$.
\end{definition}

We abbreviate St\"ormer--Verlet to \emph{Verlet} below.
The connection between HB and Verlet motivates the discrete-energy
argument of \citet{orvieto}. Here $\Phi_h$ denotes the \emph{undamped}
method; \autoref{sec:hb-connection} adds damping and derives the exact
fixed-parameter HB recurrence.

\subsection{Basic properties}

We first bound $H$ during the three updates of a Verlet step. Later,
these estimates will let us check that the derivatives are evaluated
where the assumed bounds apply. \autoref{lem:elem-work} then gives an exact formula for the change in a corrected energy. It is the error made when we use the average of the gradients at the two ends of the step to estimate the change in potential (the trapezoidal rule).

For a target relative accuracy $0<\varepsilon<1$, meaning
$U(q_k)\le\varepsilon U(q_0)$, conservation of this energy for
quadratics leads to a convergence bound with $\sqrt\kappa$ iterations,
up to a factor $\log(2/\varepsilon)$;
see \autoref{sec:elem-quadratic}. For a Lipschitz Hessian,
\autoref{sec:lipschitz-hb} gives a $\kappa^{3/4}$ bound with the same
accuracy factor at fixed normalized Hessian Lipschitz constant.
For analytic potentials,
\autoref{sec:hb} proves a bound with
$\sqrt\kappa(1+\log\kappa)$ iterations, up to the same accuracy
factor. In that comparison, the normalized analytic radius is fixed.

\begin{lemma}[Two basic energy estimates]\label{lem:energy-basic}
Let $U\in C^2(\R^d)$. If $U\ge0$ and $\nabla^2U\preceq I$ everywhere, then
\begin{equation}\label{eq:gradient-bound}
 \norm{\nabla U(q)}^2\le2U(q),\quad
 |p^\top\nabla U(q)|\le H(p,q).
\end{equation}
If also $U(0)=0$ and $mI\preceq\nabla^2U$ everywhere for some $m>0$, then
\begin{equation}\label{eq:hb-basic}
 \frac m2\norm q^2\le U(q),\quad
 U(q)\le q^\top\nabla U(q),\quad
 \norm{\nabla U(q)}^2\le2U(q).
\end{equation}
\end{lemma}
\begin{proof}
Since $U\ge0$ and $\nabla^2U\preceq I$, Taylor's inequality gives
$0\le U(q-\nabla U(q))\le U(q)-\norm{\nabla U(q)}^2/2$.
Cauchy--Schwarz and Young's inequality then give
\begin{equation*}
 |p^\top\nabla U(q)|\le\norm p^2/2+\norm{\nabla U(q)}^2/2\le H(p,q).
\end{equation*}
Since $0$ is a minimizer, $\nabla U(0)=0$, and strong convexity at $0$
gives $U(q)\ge m\norm q^2/2$.
Convexity at $q$ gives $0=U(0)\ge U(q)-q^\top\nabla U(q)$.
\end{proof}

\begin{lemma}[A bound along each Verlet stage]\label{lem:stage}
Let $U\in C^2(\R^d)$ satisfy $U\ge0$ and $\nabla^2U\preceq I$ everywhere.
Then, for every $h\ge0$, the stages defined by \eqref{eq:verlet} satisfy
\begin{equation}\label{eq:stage-growth}
\begin{aligned}
 H(w,q)&\le e^{h/2}H(p,q),\\
 H(w,q^+)&\le e^{3h/2}H(p,q),\\
 H(p^+,q^+)&\le e^{2h}H(p,q).
\end{aligned}
\end{equation}
The bound $e^{2h}H(p,q)$ also holds at every intermediate state:
$(p-\tau\nabla U(q),q)$ and $(w-\tau\nabla U(q^+),q^+)$ for
$0\le\tau\le h/2$, and $(w,q+\tau w)$ for $0\le\tau\le h$.
\end{lemma}
\begin{proof}
During a kick beginning at $(p,q)$, the state is
$(p(t),q(t))=(p-t\nabla U(q),q)$, so
\begin{equation*}
 \frac{d}{dt}H(p(t),q(t))=-p(t)^\top\nabla U(q(t)).
\end{equation*}
During a drift beginning at $(p,q)$, the state is
$(p(t),q(t))=(p,q+tp)$, and differentiation gives
\begin{equation*}
 \frac{d}{dt}H(p(t),q(t))=p(t)^\top\nabla U(q(t)).
\end{equation*}
In both cases, \eqref{eq:gradient-bound} gives
\begin{equation*}
 \left|\frac{d}{dt}H(p(t),q(t))\right|\le H(p(t),q(t)).
\end{equation*}
Consequently, $e^{-t}H(p(t),q(t))$ has nonpositive derivative,
and a stage of duration $t\ge0$ satisfies
$H(p(t),q(t))\le e^tH(p,q)$.
Applying this estimate successively for durations $h/2,h,h/2$
gives the cumulative factors $e^{h/2},e^{3h/2},e^{2h}$.
For an intermediate state, use the same estimate with the elapsed
duration of its stage. The sum of the elapsed stage durations is
at most $2h$, which proves the final assertion.
\end{proof}

The next identity holds for any $U\in C^2(\R^d)$.
Convexity and bounds on derivatives will only be needed later, when
we compare the corrected energy with $U$ and estimate its change.

\begin{lemma}[An identity for the change in energy]\label{lem:elem-work}
Let $U\in C^2(\R^d)$, $h>0$, and define
\begin{equation}\label{eq:elem-energy}
 \widehat H_h(p,q):=H(p,q)-\frac{h^2}{8}\norm{\nabla U(q)}^2.
\end{equation}
Then an undamped Verlet step $(p^+,q^+):=\Phi_h(p,q)$ satisfies,
with $d:=q^+-q$,
\begin{equation}\label{eq:elem-work}
\begin{split}
 \widehat H_h(p^+,q^+)-\widehat H_h(p,q)
 &=U(q+d)-U(q)\\
 &\quad-\frac12\bigl(\nabla U(q+d)+\nabla U(q)\bigr)^\top d.
\end{split}
\end{equation}
If $U$ is quadratic, this difference is zero, so $\widehat H_h$
is exactly conserved by the undamped method.
\end{lemma}
\begin{proof}
The drift gives $w=d/h$. The two half-kicks therefore imply
\begin{equation*}
 p=\frac dh+\frac h2\nabla U(q),\quad
 p^+=\frac dh-\frac h2\nabla U(q+d).
\end{equation*}
Expanding the two squared norms yields
\begin{equation*}
\begin{split}
 \frac12\bigl(\norm{p^+}^2-\norm p^2\bigr)
 &=-\frac12\bigl(\nabla U(q+d)+\nabla U(q)\bigr)^\top d\\
 &\quad+\frac{h^2}{8}\bigl(\norm{\nabla U(q+d)}^2-\norm{\nabla U(q)}^2\bigr).
\end{split}
\end{equation*}
Consequently,
\begin{equation*}
\begin{split}
 \widehat H_h(p^+,q^+)-\widehat H_h(p,q)
 &=U(q+d)-U(q)+\frac12\bigl(\norm{p^+}^2-\norm p^2\bigr)\\
 &\quad-\frac{h^2}{8}\bigl(\norm{\nabla U(q+d)}^2-\norm{\nabla U(q)}^2\bigr)\\
 &=U(q+d)-U(q)\\
 &\quad-\frac12\bigl(\nabla U(q+d)+\nabla U(q)\bigr)^\top d.
\end{split}
\end{equation*}
For a quadratic potential, the gradient is affine, and hence
$\nabla U(q+sd)=(1-s)\nabla U(q)+s\nabla U(q+d)$.
The fundamental theorem of calculus now gives
\begin{equation*}
\begin{aligned}
 U(q+d)-U(q)
 &=\int_0^1 d^\top\nabla U(q+sd)ds\\
 &=\int_0^1 d^\top\bigl((1-s)\nabla U(q)+s\nabla U(q+d)\bigr)ds\\
 &=\frac12\bigl(\nabla U(q)+\nabla U(q+d)\bigr)^\top d.
\end{aligned}
\end{equation*}
Substituting into \eqref{eq:elem-work} proves exact conservation.
\end{proof}

\subsection{Damping and the heavy-ball recurrence}\label{sec:hb-connection}

We now add damping to the generalized momentum, keeping the same
potential $U$ and the same Verlet step.

\begin{definition}[Damping around Verlet]\label{def:hb-damping}
For $0<\beta\le1$, define
$\mathrm{C}_\beta(p,q):=(\sqrt\beta p,q)$.
For the energy bounds, the intermediate states of this update are
$(a p,q)$ with $\sqrt\beta\le a\le1$.
The damped Verlet iteration is
\begin{equation}\label{eq:hb-damped-map}
 (p_{k+1},q_{k+1}):=\mathrm{C}_\beta\circ\Phi_h\circ\mathrm{C}_\beta(p_k,q_k).
\end{equation}
Expanding the two damping maps and the three Verlet stages gives
\begin{equation}\label{eq:hb-expanded-map}
\begin{aligned}
 w_k&:=\sqrt\beta p_k-\frac h2\nabla U(q_k),\\
 q_{k+1}&:=q_k+hw_k,\\
 p_{k+1}&:=\sqrt\beta\left(w_k-\frac h2\nabla U(q_{k+1})\right).
\end{aligned}
\end{equation}
\end{definition}

\begin{lemma}[Equivalence with heavy-ball]\label{lem:hb-reduction}
Fix $h>0$ and $0<\beta\le1$. The positions of damped Verlet satisfy,
for every $k\ge1$,
\begin{equation}\label{eq:hb-recurrence}
 q_{k+1}=q_k+\beta(q_k-q_{k-1})
 -\frac{1+\beta}{2}h^2\nabla U(q_k).
\end{equation}
For $q_{-1}=q_0$, this recurrence also holds at $k=0$ if and only
if the momentum is initialized as
\begin{equation}\label{eq:hb-initial-momentum}
 p_0:=-\frac{\sqrt\beta h}{2}\nabla U(q_0).
\end{equation}
\end{lemma}
\begin{proof}
For $k\ge1$, the last two updates of the preceding step in
\eqref{eq:hb-expanded-map} give
\begin{equation*}
 w_{k-1}=\frac{q_k-q_{k-1}}h,\quad
 p_k=\sqrt\beta\left(\frac{q_k-q_{k-1}}h
                           -\frac h2\nabla U(q_k)\right).
\end{equation*}
Substituting into the first two updates of the current step yields
\begin{equation*}
\begin{aligned}
 q_{k+1}-q_k
 &=h\sqrt\beta p_k-\frac{h^2}{2}\nabla U(q_k)\\
 &=\beta(q_k-q_{k-1})-\frac{1+\beta}{2}h^2\nabla U(q_k).
\end{aligned}
\end{equation*}
At $k=0$, damped Verlet gives
$q_1-q_0=h\sqrt\beta p_0-h^2\nabla U(q_0)/2$.
Since $h\sqrt\beta>0$, this agrees with
\eqref{eq:hb-recurrence} for $q_{-1}=q_0$ precisely when
\eqref{eq:hb-initial-momentum} holds.
\end{proof}

The normalized gradient coefficient is $(1+\beta)h^2/2$.
By \eqref{eq:elem-normalization}, this is ordinary HB on $f$ with
$\alpha=(1+\beta)h^2/(2L)$, without any change in its relative rate.
Notice that $q_{-1}=q_0$ corresponds to the initial generalized
momentum in \eqref{eq:hb-initial-momentum}, rather than to $p_0=0$.

\section{Accelerated convergence on strongly convex quadratics}\label{sec:elem-quadratic}

We first consider a quadratic potential. We will use the invariant
from the previous section to construct a Lyapunov function for damped
Verlet. Its value decreases by the factor $\beta$ at every iteration.
Comparing this value with $U(q_k)$ will then give a convergence rate.
The following corollary translates the result to HB.

\begin{theorem}[Damped Verlet on a strongly convex quadratic]\label{thm:elem-quadratic}
Let $U(q):=q^\top A q/2$ with $\kappa^{-1}I\preceq A\preceq I$ and
$\kappa\ge1$. Choose
\begin{equation}\label{eq:elem-quadratic-tuning}
 \beta:=\left(1-\frac{1}{2\sqrt\kappa}\right)^2,\quad
 h:=\sqrt{\frac{2}{1+\beta}}.
\end{equation}
Then the positions of damped Verlet \eqref{eq:hb-damped-map}, initialized at
$p_0=-\sqrt\beta h A q_0/2$,
satisfy, for every $k\ge0$,
\begin{equation}\label{eq:elem-quadratic-normalized-rate}
 U(q_k)\le\frac43\beta^kU(q_0)
 \le\frac43e^{-k/\sqrt\kappa}U(q_0).
\end{equation}
\end{theorem}
\begin{proof}
We proceed in a series of steps.\par
\step{1. Conservation becomes contraction.}
For $k\ge1$, the invariant $\widehat H_h$ from
\autoref{lem:elem-work} has the following expression in consecutive
positions along undamped Verlet:
\begin{equation*}
 \widehat H_h(p_k,q_k)
 =\frac{1}{2h^2}\left(\norm{q_k}^2-q_{k+1}^\top q_{k-1}\right).
\end{equation*}
Indeed, the first two updates of undamped Verlet \eqref{eq:verlet} give
\begin{equation*}
 q_{k+1}=q_k+h\left(p_k-\frac h2Aq_k\right)
 =q_k+hp_k-\frac{h^2}{2}Aq_k.
\end{equation*}
For $q_{k-1}$, use the last two updates of the preceding step, from $k-1$ to $k$:
\begin{equation*}
 q_k=q_{k-1}+hp_{k-1/2},\quad
 p_k=p_{k-1/2}-\frac h2Aq_k.
\end{equation*}
The second equality gives $p_{k-1/2}=p_k+hAq_k/2$.
Substituting into the first and solving for $q_{k-1}$, we obtain
\begin{equation*}
\begin{aligned}
 q_{k-1}&=q_k-hp_{k-1/2}\\
 &=q_k-h\left(p_k+\frac h2Aq_k\right)
 =q_k-hp_k-\frac{h^2}{2}Aq_k.
\end{aligned}
\end{equation*}
Multiplying these expressions and expanding the square yields
\begin{equation*}
\begin{aligned}
 \norm{q_k}^2-q_{k+1}^\top q_{k-1}
 &=\norm{q_k}^2-\norm{q_k-\frac{h^2}{2}Aq_k}^2+h^2\norm{p_k}^2\\
 &=h^2q_k^\top Aq_k-\frac{h^4}{4}\norm{Aq_k}^2+h^2\norm{p_k}^2
 =2h^2\widehat H_h(p_k,q_k).
\end{aligned}
\end{equation*}
Multiplying by the fixed positive scalar $2h^2$ does not change
whether the energy is constant or decreases by a given factor.
For the damped-Verlet iterates, set $q_{-1}:=q_0$; this agrees with
their prescribed initialization by \autoref{lem:hb-reduction}.
We evaluate the expression in parentheses along these iterates and
define, for $k\ge0$,
\begin{equation}\label{eq:elem-hatH-quadratic}
 \hat H_k:=\norm{q_k}^2-q_{k+1}^\top q_{k-1}.
\end{equation}
The equality with $2h^2\widehat H_h(p_k,q_k)$ was derived for the
undamped method. We now compute the change of $\hat H_k$ along the
damped method. Since $(1+\beta)h^2/2=1$, \autoref{lem:hb-reduction}
gives
\begin{equation}\label{eq:elem-quadratic-hb}
 C_A:=(1+\beta)I-A,\quad q_{k+1}=C_Aq_k-\beta q_{k-1}.
\end{equation}
Using $C_A^\top=C_A$ and the recurrence twice,
\begin{equation}\label{eq:elem-exact-contraction}
\begin{aligned}
 \hat H_{k+1}
 &=\norm{q_{k+1}}^2-(C_Aq_{k+1}-\beta q_k)^\top q_k\\
 &=\norm{q_{k+1}}^2-q_{k+1}^\top(q_{k+1}+\beta q_{k-1})
   +\beta\norm{q_k}^2\\
 &=\beta\bigl(\norm{q_k}^2-q_{k+1}^\top q_{k-1}\bigr)=\beta\hat H_k.
\end{aligned}
\end{equation}
At initialization, $q_{-1}=q_0$ and $q_1=(I-A)q_0$, so
$\hat H_0=q_0^\top A q_0=2U(q_0)$.

\step{2. Compare the energy with the objective.}
Substitute \eqref{eq:elem-quadratic-hb} into $\hat H_k$ and complete a square:
\begin{equation}\label{eq:elem-quadratic-square}
\begin{aligned}
 \hat H_k&=\norm{q_k}^2+\beta\norm{q_{k-1}}^2-q_k^\top C_Aq_{k-1}\\
 &=\beta\norm{q_{k-1}-\frac{C_Aq_k}{2\beta}}^2
   +q_k^\top\left(I-\frac{C_A^2}{4\beta}\right)q_k.
\end{aligned}
\end{equation}
Our choice $\beta=(1-1/(2\sqrt\kappa))^2$ gives
\begin{equation*}
 0\le1-\beta=\frac1{\sqrt\kappa}-\frac1{4\kappa}
 \le\frac1{\sqrt\kappa},\quad
 (1-\beta)^2I\preceq\kappa^{-1}I\preceq A\preceq I.
\end{equation*}
We will use these inequalities to bound the matrix in
\eqref{eq:elem-quadratic-square} from below. First, expand
$C_A^2=((1+\beta)I-A)^2$ and collect terms:
\begin{equation}\label{eq:elem-quadratic-factor}
\begin{aligned}
 I-\frac{C_A^2}{4\beta}
 &=\frac{4\beta I-(1+\beta)^2I+2(1+\beta)A-A^2}{4\beta}\\
 &=\frac{-(1-\beta)^2I+2(1+\beta)A-A^2}{4\beta}\\
 &=\left(1-\frac\beta4\right)A
   +\frac{-A^2+\bigl(1+(1-\beta)^2\bigr)A-(1-\beta)^2I}{4\beta}\\
 &=\left(1-\frac\beta4\right)A
   +\frac{(I-A)\bigl(A-(1-\beta)^2I\bigr)}{4\beta}.
\end{aligned}
\end{equation}
The bounds $(1-\beta)^2I\preceq A\preceq I$ imply that both
factors in the last numerator are positive semidefinite. To verify
that their product is positive semidefinite as well, let $v$ be an
eigenvector of $A$ with eigenvalue $\lambda$. Then
\begin{equation*}
 (I-A)\bigl(A-(1-\beta)^2I\bigr)v
 =(1-\lambda)\bigl(\lambda-(1-\beta)^2\bigr)v.
\end{equation*}
The scalar coefficient is nonnegative because
$(1-\beta)^2\le\lambda\le1$. Since $A$ has an orthonormal
basis of eigenvectors, the product is positive semidefinite.
Consequently, using $0<\beta\le1$,
\begin{equation*}
 I-\frac{C_A^2}{4\beta}
 \succeq\left(1-\frac\beta4\right)A\succeq\frac34A.
\end{equation*}
Dropping the nonnegative square in \eqref{eq:elem-quadratic-square},
\begin{equation*}
 \hat H_k\ge q_k^\top\left(I-\frac{C_A^2}{4\beta}\right)q_k
 \ge\frac34q_k^\top A q_k=\frac32U(q_k).
\end{equation*}
Thus
\begin{equation*}
 U(q_k)\le\frac23\hat H_k=\frac23\beta^k\hat H_0
 =\frac43\beta^kU(q_0).
\end{equation*}
Finally, $1-t\le e^{-t}$ gives
$\beta^k=(1-1/(2\sqrt\kappa))^{2k}\le e^{-k/\sqrt\kappa}$.
\end{proof}

\begin{corollary}[Heavy-ball on a strongly convex quadratic]\label{cor:quadratic-units}
Let $f:\R^d\to\R$ be quadratic, with minimizer $x_\star$ and Hessian
$A_0$ satisfying $\mu I\preceq A_0\preceq LI$, where $0<\mu\le L$.
Set $F(x):=f(x)-f(x_\star)=(x-x_\star)^\top A_0(x-x_\star)/2$
and $\kappa:=L/\mu$.
Ordinary HB, initialized at $x_{-1}=x_0$, with
\begin{equation*}
 \alpha:=\frac1L,\quad
 \beta:=\left(1-\frac1{2\sqrt\kappa}\right)^2,
\end{equation*}
satisfies, for every $k\ge0$,
\begin{equation}\label{eq:elem-quadratic-rate}
 F(x_k)\le\frac43\beta^kF(x_0)
 \le\frac43e^{-k/\sqrt\kappa}F(x_0).
\end{equation}
\end{corollary}
\begin{proof}
Choose $B>0$ with $F(x_0)\le B$ and use
\eqref{eq:elem-normalization}. Then $U(q)=q^\top Aq/2$ with
$A=A_0/L$. The step in \autoref{thm:elem-quadratic} satisfies
$(1+\beta)h^2/2=1=\alpha L$. By \autoref{lem:hb-reduction},
the damped-Verlet positions therefore satisfy the normalized HB
recurrence \eqref{eq:normalized-hb}, with $q_{-1}=q_0$.
The two position sequences coincide because they have the same
recurrence and initial values. Multiplying
\eqref{eq:elem-quadratic-normalized-rate} by $B$ proves the claim,
since $F(x_k)=BU(q_k)$.
\end{proof}

\begin{remark}
The Lyapunov function $\hat H_k$ also appears in
\citet{merkulov}, with indices shifted by one.
Here we have obtained its form from the Verlet invariant and used it
to prove the stated convergence rate.
\end{remark}

\section{From a corrected energy to a convergence rate}\label{sec:transfer}

The quadratic argument used an energy that undamped Verlet conserves
exactly. For a nonlinear potential, we instead ask that a corrected
energy $E_h$ change by at most a small multiple of $hH/\sqrt\kappa$
per step. The theorem below converts this estimate into a convergence
rate for damped Verlet. The theorem treats $E_h$ as given and applies
directly to the explicit energy of \autoref{lem:elem-work}.
For analytic potentials, \autoref{sec:verlet} uses the same energy
decomposition with sharper comparisons and both damping updates;
Appendix~\ref{app:explicit-upper} gives that quantitative calculation.

Damping acts directly on momentum. To obtain a decrease proportional
to the potential as well, the proof adds a term involving both position
and momentum to $E_h$. It also proves that every iterate stays in the
region on which the corrected-energy estimates hold.

\begin{theorem}[Convergence from a corrected energy]\label{thm:transfer}
Let $U\in C^2(\R^d)$ attain its minimum $U(0)=0$ and satisfy
$\kappa^{-1}I\preceq\nabla^2U\preceq I$ everywhere, with
$\kappa\ge1$. Suppose $U(q_0)\le1$. Fix $0<h\le1/4$ and set
$\beta:=e^{-h/\sqrt\kappa}$.

Suppose $E_h:\R^{2d}\to\R$ is continuous and has continuous first
and second derivatives with respect to $p$. For every $(p,q)$ with
$H(p,q)\le8$, assume
\begin{equation}\label{eq:transfer-shape}
\begin{gathered}
 |E_h(p,q)-H(p,q)|\le\frac18H(p,q),\\
 E_h(-p,q)=E_h(p,q),\quad
 \nabla^2_{pp}E_h(p,q)\succeq\frac78I.
\end{gathered}
\end{equation}
For every $(p,q)$ with $H(p,q)\le5/2$, assume also
\begin{equation}\label{eq:transfer-error}
 |E_h(\Phi_h(p,q))-E_h(p,q)|
 \le\frac{h}{32\sqrt\kappa}H(p,q).
\end{equation}
Initialize damped Verlet \eqref{eq:hb-damped-map} with
$p_0=-\sqrt\beta h\nabla U(q_0)/2$. Then, for every $k\ge0$,
\begin{equation}\label{eq:transfer-rate}
\begin{aligned}
 H(p_k,q_k)&\le\frac{56}{25}U(q_0)<\frac52,\\
 U(q_k)&\le\frac85\left(1-\frac{h}{12\sqrt\kappa}\right)^kU(q_0)
 \le\frac85e^{-kh/(12\sqrt\kappa)}U(q_0).
\end{aligned}
\end{equation}
Throughout every damped-Verlet step, including the intermediate
stages, the Hamiltonian is less than $8$.
In particular, for $0<\varepsilon<1$, it suffices to take
\begin{equation}\label{eq:transfer-iterations}
 k\ge\left\lceil\frac{12\sqrt\kappa}{h}
       \log\frac{8}{5\varepsilon}\right\rceil
\end{equation}
to obtain $U(q_k)\le\varepsilon U(q_0)$.
\end{theorem}

The two sublevels serve different purposes: $H\le5/2$ bounds the
completed iterates, while $H<8$ contains the intermediate states of
each step. Starting from the smaller sublevel, the stage estimate
places the next step inside the larger one. The Lyapunov decrease
then returns its endpoint to the smaller sublevel. Thus boundedness
of the iterates is a conclusion of the theorem.
For fixed $h$, the iteration bound is proportional to
$\sqrt\kappa\log(8/(5\varepsilon))$, up to integer rounding. In the applications below, the
one-step energy error determines how large $h$ can be.

\begin{proof}[Proof sketch]
Write $t:=h/\sqrt\kappa$ and $\delta:=1-\beta$. Define the
Lyapunov function directly in the Verlet variables by
\begin{equation}\label{eq:transfer-main-lyapunov}
\begin{aligned}
 V(p,q):={}&E_h(p,q)
 +\frac{\delta\sqrt\beta}{2h(1+\beta)}q^\top p
 +\frac{\delta\beta}{4(1+\beta)}q^\top\nabla U(q)\\
 &+\frac{\delta^2}{4h^2(1+\beta)}\norm q^2.
\end{aligned}
\end{equation}
The added terms are chosen so that their one-step change is
$\delta(\norm{w_k}^2-q_k^\top\nabla U(q_k))/4$, where $w_k$
is the drift momentum in \eqref{eq:hb-expanded-map}. The term
$-q_k^\top\nabla U(q_k)\le-U(q_k)$ supplies the potential decrease.
Strong convexity, \eqref{eq:transfer-shape},
and $h\le1/4$ give, on $\{H\le8\}$,
\begin{equation}\label{eq:transfer-main-comparison}
 \frac58H\le V\le\frac74H,\quad
 \frac78U\le V.
\end{equation}
For the prescribed initialization, $H(p_0,q_0)<5/2$ and
$V(p_0,q_0)\le7U(q_0)/5$.

Set $H_k:=H(p_k,q_k)$ and $V_k:=V(p_k,q_k)$. Suppose
$H_k\le5/2$. Evenness in $p$ and the momentum-Hessian bound give
\begin{equation}\label{eq:transfer-main-damping}
 E_h(\sqrt\beta p,q)-E_h(p,q)
 \le-\frac{7\delta}{16}\norm p^2,\quad H(p,q)<8.
\end{equation}
Apply this to the first damping update; the second damping
cannot increase $E_h$ either. The undamped
step changes $E_h$ by at most $tH_k/32$. The change of the added
terms in \eqref{eq:transfer-main-lyapunov} is at most
$\delta\norm{p_k}^2/3-7\delta U(q_k)/32$.
Combining these estimates gives
\begin{equation}\label{eq:transfer-main-contraction}
\begin{aligned}
 V_{k+1}-V_k
 &\le-\frac{5\delta}{48}\norm{p_k}^2
       -\frac{7\delta}{32}U(q_k)+\frac{t}{32}H_k\\
 &\le-\left(\frac{5\delta}{24}-\frac{t}{32}\right)H_k
 \le-\frac{t}{12}V_k,
\end{aligned}
\end{equation}
where the last inequality uses $\delta\ge7t/8$ and
$V_k\le7H_k/4$.

It remains to justify using these bounds at every step. Starting
from $H_k\le5/2$, the Verlet stage estimate and the two damping
updates put every intermediate state and the endpoint in
$\{H\le e^{2h}H_k\}\subset\{H<8\}$. Thus all estimates above
apply to this step. By induction, contraction and the lower bound
in \eqref{eq:transfer-main-comparison} then give
\begin{equation*}
 H_{k+1}\le\frac85V_{k+1}\le\frac85V_0
 \le\frac{56}{25}U(q_0)<\frac52.
\end{equation*}
This restores the bound needed to start the next step. Finally,
$U(q_k)\le8V_k/7$, $V_0\le7U(q_0)/5$, and
$V_k\le(1-t/12)^kV_0$ yield \eqref{eq:transfer-rate}.
The estimates used here and the complete induction are proved in
Appendix~\ref{app:transfer}.
\end{proof}

For a first application, return to the quadratic potential of
\autoref{thm:elem-quadratic}. Exact conservation makes the one-step
error in \eqref{eq:transfer-error} vanish for every $h$.

\begin{corollary}[The quadratic case of the convergence theorem]
\label{cor:transfer-quadratic}
Let $U(q)=q^\top Aq/2$, with $\kappa^{-1}I\preceq A\preceq I$,
and let $U(q_0)\le1$. Choose
\begin{equation*}
 h:=\frac14,\quad \beta:=e^{-1/(4\sqrt\kappa)},\quad
 p_0:=-\frac{\sqrt\beta h}{2}Aq_0.
\end{equation*}
Then damped Verlet satisfies
\begin{equation}\label{eq:transfer-quadratic-rate}
 U(q_k)\le\frac85
 \left(1-\frac1{48\sqrt\kappa}\right)^kU(q_0).
\end{equation}
The Hamiltonian bounds in \autoref{thm:transfer} also hold.
\end{corollary}
\begin{proof}
Use the exactly conserved energy from \autoref{lem:elem-work}:
\begin{equation*}
 E_h(p,q):=\widehat H_h(p,q)
 =H(p,q)-\frac{h^2}{8}\norm{Aq}^2.
\end{equation*}
By \eqref{eq:gradient-bound}, $\norm{Aq}^2\le2U(q)$, so
\begin{equation*}
 0\le H(p,q)-E_h(p,q)
 \le\frac{h^2}{4}U(q)=\frac1{64}U(q)\le\frac1{64}H(p,q).
\end{equation*}
Moreover, $E_h(-p,q)=E_h(p,q)$ and $\nabla^2_{pp}E_h=I$,
because the correction $-h^2\norm{Aq}^2/8$ is independent of $p$.
These bounds verify \eqref{eq:transfer-shape}.
Exact conservation from \autoref{lem:elem-work} gives
\eqref{eq:transfer-error} with zero left-hand side.
Applying \autoref{thm:transfer} with $h=1/4$ proves
\eqref{eq:transfer-quadratic-rate} and the Hamiltonian bounds.
\end{proof}

This recovers the $\sqrt\kappa$ iteration dependence from the common
theorem. The direct quadratic argument in \autoref{thm:elem-quadratic}
permits a larger step and gives exact contraction by $\beta$,
with the sharper numerical constants stated there.

\section{Heavy-ball acceleration with a Lipschitz Hessian}\label{sec:lipschitz-hb}

On a quadratic, the undamped Verlet step preserves $\widehat H_h$ exactly. For a general potential, \autoref{lem:elem-work} compares the actual change in potential with the change estimated from the average of the gradients at the two ends of the step. Their difference is exactly the change in $\widehat H_h$. A Lipschitz Hessian lets us bound this difference and apply \autoref{thm:transfer}.

\begin{theorem}[Heavy-ball with a Lipschitz Hessian]\label{thm:lip-hb-final}
Let $f\in C^2(\R^d)$ satisfy
$\mu I\preceq\nabla^2 f(x)\preceq LI$ for every $x\in\R^d$,
where $0<\mu\le L$. Let $x_\star$ be its minimizer, write
$F(x):=f(x)-f(x_\star)$, and choose $B>0$ with $F(x_0)\le B$.
Assume that for some $M_3\ge0$,
\begin{equation*}
 \norm{\nabla^2 f(x)-\nabla^2 f(y)}_{\rm op}\le M_3\norm{x-y}
 \quad\text{whenever }F(x),F(y)\le8B.
\end{equation*}
Set $\kappa:=L/\mu$, $\Gamma:=M_3\sqrt B/L^{3/2}$, and choose
\begin{equation}\label{eq:lip-hb-step}
 h:=\frac{1}{4\sqrt{1+\Gamma\sqrt\kappa}},\quad
 \beta:=e^{-h/\sqrt\kappa},\quad
 \alpha:=\frac{1+\beta}{2L}h^2.
\end{equation}
Then ordinary heavy-ball, initialized at $x_{-1}=x_0$, satisfies
\begin{equation}\label{eq:lip-hb-rate}
 F(x_k)\le\frac85
 \left(1-\frac{1}{48\sqrt\kappa\sqrt{1+\Gamma\sqrt\kappa}}\right)^k
 F(x_0),\quad k\ge0.
\end{equation}
Every iterate satisfies $F(x_k)\le8B/5$, and every intermediate
Verlet position satisfies $F<8B$, so the Hessian bound applies throughout the run.
For $0<\varepsilon<1$, it therefore suffices to take
\begin{equation}\label{eq:lip-hb-count}
 k\ge\left\lceil 48\sqrt\kappa\sqrt{1+\Gamma\sqrt\kappa}
             \log\frac{8}{5\varepsilon}\right\rceil
\end{equation}
to obtain $F(x_k)\le\varepsilon F(x_0)$. For fixed $\Gamma$, the
iteration bound is $O(\kappa^{3/4}\log(2/\varepsilon))$.
\end{theorem}

\begin{proof}
\step{1. Verify the shape of the energy.}
Use the normalized potential $U$ in \eqref{eq:elem-normalization},
with $\ell=\sqrt{B/L}$. It satisfies \eqref{eq:normalized-bounds}.
Since $\nabla^2U(q)=\nabla^2 f(x_\star+\ell q)/L$, its Hessian is
$\Gamma$-Lipschitz on $\{U\le8\}$, with
$\Gamma=M_3\ell/L$. Take $E_h:=\widehat H_h$ from
\eqref{eq:elem-energy}. The correction is independent of $p$, so
$E_h$ is even in $p$ and $\nabla^2_{pp}E_h=I$. By
\eqref{eq:gradient-bound} and $h\le1/4$,
\begin{equation*}
 0\le H-E_h=\frac{h^2}{8}\norm{\nabla U(q)}^2
 \le\frac{h^2}{4}U(q)\le\frac1{64}H.
\end{equation*}
These estimates verify \eqref{eq:transfer-shape}.

\step{2. Bound the energy change in one undamped step.}
Fix $(p,q)$ with $H:=H(p,q)\le5/2$ and put
$d:=q^+-q=h(p-h\nabla U(q)/2)$. By \autoref{lem:stage},
every point of the drift segment has potential at most
$e^{2h}H\le(5/2)e^{1/2}<8$. Hence the Hessian Lipschitz bound
applies along the whole segment.

Write $\varphi(t):=U(q+td)$. By \eqref{eq:elem-work}, the energy
change $\Delta E_h:=E_h(\Phi_h(p,q))-E_h(p,q)$ is the trapezoidal
error for $\varphi'$. Integration by parts gives
\begin{equation*}
\begin{aligned}
 \Delta E_h
 &=\varphi(1)-\varphi(0)-\frac{\varphi'(0)+\varphi'(1)}{2}\\
 &=\int_0^1(1/2-t)\bigl(\varphi''(t)-\varphi''(1/2)\bigr)dt,
\end{aligned}
\end{equation*}
where we used $\int_0^1(1/2-t)dt=0$.
Since $\varphi''(t)=d^\top\nabla^2U(q+td)d$, the Hessian bound gives
$|\varphi''(t)-\varphi''(1/2)|\le\Gamma\norm d^3|t-1/2|$.
Integrating $(t-1/2)^2$ gives $|\Delta E_h|\le\Gamma\norm d^3/12$.
Equivalently, \citet{marumo-trap} bound the error in using the average of the endpoint gradients to estimate $U(q+d)-U(q)$. Applying their inequality with the endpoints in both orders gives the absolute bound above.

To express this in terms of the starting energy, Cauchy--Schwarz
and \eqref{eq:gradient-bound} give
\begin{equation*}
 \frac{\norm d^2}{h^2}
 \le(1+h^2/4)\bigl(\norm p^2+\norm{\nabla U(q)}^2\bigr)
 \le2(1+h^2/4)H\le\frac94H.
\end{equation*}
It follows that
\begin{equation}\label{eq:lip-hb-defect}
 |\Delta E_h|\le\frac9{32}\Gamma h^3H^{3/2}
 \le\frac12\Gamma h^3H,
\end{equation}
where the last inequality uses $\sqrt H\le\sqrt{5/2}<16/9$.

\step{3. Apply the master theorem.}
Comparing \eqref{eq:lip-hb-defect} with \eqref{eq:transfer-error},
it suffices that $\Gamma h^2\le1/(16\sqrt\kappa)$.
The choice \eqref{eq:lip-hb-step} satisfies this inequality.
With $p_0=-\sqrt\beta h\nabla U(q_0)/2$, \autoref{thm:transfer}
therefore gives
$U(q_k)\le(8/5)(1-h/(12\sqrt\kappa))^kU(q_0)$.
By \autoref{lem:hb-reduction}, these are the normalized positions
of ordinary heavy-ball with $x_{-1}=x_0$ and the stated $\alpha,\beta$.
Multiplying by $B$ and substituting $h$ proves \eqref{eq:lip-hb-rate},
and \eqref{eq:transfer-iterations} gives \eqref{eq:lip-hb-count}.
The master theorem also gives $U\le H<8$ throughout each step, hence $F<8B$ in the original coordinates.
For fixed $\Gamma>0$, the step in \eqref{eq:lip-hb-step} is of
order $\kappa^{-1/4}$. Thus the factor $\sqrt\kappa/h$ in the iteration
bound \eqref{eq:transfer-iterations} has order $\kappa^{3/4}$. When $\Gamma=0$,
the same formula gives $h=1/4$ and a factor of order $\sqrt\kappa$.
\end{proof}

To see why the Lipschitz-Hessian case merits a separate bound,
consider $f(x)=x^2+e^{-1/x^2}$ for $x\ne0$, extended by $f(0)=0$.
Every derivative of the exponential term away from zero is a
polynomial in $1/x$ times $e^{-1/x^2}$, so the term extends smoothly
with all derivatives zero at the origin. Thus every Taylor polynomial of
$f$ at zero of degree at least two is $x^2$.
If the derivative-growth assumption of \autoref{sec:verlet},
$|f^{(j)}|\le L j!\rho_f^{2-j}$ for $j\ge3$, held on a neighborhood
of zero for some $L,\rho_f>0$, Taylor's
remainder bound would give, for every $j\ge3$ and all sufficiently
small $x\ne0$,
\begin{equation*}
 0< f(x)-x^2=e^{-1/x^2}
 \le \frac{|x|^j}{j!}\sup_{|y|\le |x|}|f^{(j)}(y)|
 \le L\rho_f^2\left(\frac{|x|}{\rho_f}\right)^j.
\end{equation*}
Fixing $0<|x|<\rho_f$ in this neighborhood and letting $j\to\infty$
gives a contradiction. This also excludes the normalized bound
\eqref{eq:U-derivatives}, by the change of variables
\eqref{eq:elem-normalization}.

The same objective is strongly convex and has a Lipschitz Hessian.
Indeed, for $x\ne0$, put $t=1/x^2$. Then
$f''(x)=2-2te^{-t}(3t-2t^2)$. Since $3t-2t^2\le9/8$ and
$te^{-t}\le1/e$, we have $f''(x)\ge2-9/(4e)>1$.
The second derivative is continuous and tends to $2$ as $|x|\to\infty$,
so it is bounded above. Differentiating once more gives
$f'''(x)=(24x^{-5}-36x^{-7}+8x^{-9})e^{-1/x^2}$ for $x\ne0$.
This derivative is continuous at zero and tends to zero at infinity,
hence is bounded on $\R$. The mean-value theorem gives the global
Lipschitz bound on $f''$.

\section{A corrected energy and accelerated convergence for analytic potentials}\label{sec:verlet}

A uniform factorial bound on the derivatives of $U$ allows us to correct
the energy to higher order. Its one-step change is then exponentially
small in $1/h$, so the step need only decrease logarithmically with
$\kappa$ at fixed analytic radius. We quantify this estimate and use
both damping updates in the energy-to-rate argument. A polynomial
correction also supplies a larger admissible step when $\kappa$ is
moderate. The two estimates give one explicit parameter choice,
fixed before the iteration starts.

\begin{theorem}[A corrected energy for analytic potentials]\label{thm:verlet}
Let $U\in C^\infty(\R^d)$ attain its minimum $U(0)=0$.
Suppose that, for some $\kappa\ge1$, $\rho>0$, and every $q\in\R^d$,
\begin{subequations}\label{eq:U-assumptions}
\begin{align}
 \kappa^{-1}I\preceq\nabla^2U(q)\preceq I,
   &\label{eq:U-curvature}\\
 \norm{D^jU(q)}_{\rm op}\le j!\rho^{2-j},\quad j\ge3.
   &\label{eq:U-derivatives}
\end{align}
\end{subequations}
Set $\sigma:=\min\{1,\rho\}$. For every
$0<h\le57\sigma/(2400e)$, there is a function
$H_h^\sharp\in C^\infty(\R^{2d})$, even in $p$, such that,
whenever $H(p,q)\le5/2$,
\begin{equation}\label{eq:relative-properties}
 \left|H_h^\sharp(p,q)-H(p,q)\right|\le\frac1{1250}H(p,q),\quad
 \norm{\nabla^2_{pp}H_h^\sharp(p,q)-I}_{\rm op}\le\frac3{500}.
\end{equation}
On the same sublevel,
\begin{equation}\label{eq:relative-error}
 \left|H_h^\sharp(\Phi_h(p,q))-H_h^\sharp(p,q)\right|
 \le100e h\exp\left(-\frac{57\sigma}{100e h}\right)H(p,q).
\end{equation}
These constants are independent of $d$ and $\kappa$.
\end{theorem}

The proof in \autoref{sec:proof-verlet} constructs the same finite
modified Hamiltonian at every state. The factor $H(p,q)$ in
\eqref{eq:relative-error} is essential: the estimate remains relative
to the current energy as the trajectory approaches the minimizer.

\subsection{Accelerated rates for damped Verlet and heavy-ball}\label{sec:hb}

To make the right-hand side of \eqref{eq:relative-error} at most
$hH/(32\sqrt\kappa)$, it suffices to solve
\begin{equation*}
 100e\exp\left(-\frac{57\sigma}{100e h}\right)
 \le\frac1{32\sqrt\kappa}.
\end{equation*}
Together with the step cap in \autoref{thm:verlet}, this gives the
candidate $h_{\mathrm I}$ below. Thus the logarithm comes directly
from balancing an exponentially small energy error against damping.
The candidate $h_{\mathrm p}$ uses an explicit polynomial corrected
energy. We compare the two contraction estimates once, using only
$\kappa$ and $\rho$, and keep the selected step for the whole run.
All logarithms are natural.

\begin{theorem}[Damped Verlet for an analytic potential]\label{thm:hb}
Let $U$ satisfy the assumptions of \autoref{thm:verlet}, let $U(q_0)\le1$, and
set $\sigma:=\min\{1,\rho\}$. Define
\begin{equation}\label{eq:hb-tuning}
\begin{aligned}
 h_{\mathrm p}&:=\min\left\{\frac14,
       \left(\frac{2\sigma^3}{25\sqrt\kappa}\right)^{1/4}\right\},\\
 h_{\mathrm I}&:=\frac{57\sigma}
 {100e\max\{24,\log(3200e)+\tfrac12\log\kappa\}}.
\end{aligned}
\end{equation}
Choose $h=h_{\mathrm p}$ if $17h_{\mathrm p}/40\ge119h_{\mathrm I}/200$,
and $h=h_{\mathrm I}$ otherwise. Set
\begin{equation*}
 \beta:=e^{-h/\sqrt\kappa},\quad
 s:=\max\left\{\frac{17h_{\mathrm p}}{40},
                  \frac{119h_{\mathrm I}}{200}\right\}.
\end{equation*}
Then damped Verlet, initialized at
$p_0=-\sqrt\beta h\nabla U(q_0)/2$, satisfies, for every $k\ge0$,
\begin{equation}\label{eq:analytic-final-rate}
 H(p_k,q_k)\le\frac{151}{100}U(q_0),\quad
 U(q_k)\le\frac85\left(1-\frac{s}{\sqrt\kappa}\right)^kU(q_0).
\end{equation}
The Hamiltonian is less than $5/2$ throughout every step. Moreover,
\begin{equation}\label{eq:analytic-log-rate}
 U(q_k)\le\frac85
 \left(1-\frac{17\min\{1,\rho\}}
 {160\sqrt\kappa(1+\log\kappa)}\right)^kU(q_0).
\end{equation}
For $0<\varepsilon<1$, it suffices to take
\begin{equation}\label{eq:analytic-iterations}
 k\ge\left\lceil
 \frac{160\sqrt\kappa(1+\log\kappa)}{17\min\{1,\rho\}}
 \log\frac8{5\varepsilon}\right\rceil
\end{equation}
to obtain $U(q_k)\le\varepsilon U(q_0)$.
\end{theorem}
\begin{proof}
For $h=h_{\mathrm I}$, \autoref{thm:verlet} bounds the energy error
by $hH/(32\sqrt\kappa)$ and supplies the shape estimates.
The Lyapunov calculation in Appendix~\ref{app:explicit-upper}
uses both damping losses to obtain the factor
$1-119h_{\mathrm I}/(200\sqrt\kappa)$. Its preliminary invariant
bound is $H(p_k,q_k)\le151U(q_0)/100$; since $h_{\mathrm I}<0.009$,
\autoref{lem:stage} places all intermediate states in $\{H<5/2\}$,
where the corrected-energy estimates apply.

For $h=h_{\mathrm p}$, the polynomial calculation in the same
appendix gives the factor $1-17h_{\mathrm p}/(40\sqrt\kappa)$
and the stronger invariant bound $H(p_k,q_k)\le64U(q_0)/63$.
Here $h_{\mathrm p}\le1/4$, so the stage bound again gives $H<5/2$.
Both objective estimates have prefactor at most $8/5$. Selecting the
smaller contraction factor proves \eqref{eq:analytic-final-rate}.
The comparison in Appendix~\ref{app:explicit-upper} gives
\begin{equation*}
 s\ge\frac{17\sigma}{160(1+\log\kappa)},
\end{equation*}
which proves \eqref{eq:analytic-log-rate}. Finally, $1-u\le e^{-u}$
and \eqref{eq:analytic-log-rate} give \eqref{eq:analytic-iterations}.
\end{proof}

\begin{corollary}[Heavy-ball for an analytic objective]\label{cor:hb-units}
Let $f\in C^\infty(\R^d)$ satisfy, for every $x\in\R^d$,
\begin{equation}\label{eq:hb-units-assumptions}
 \mu I\preceq\nabla^2f(x)\preceq LI,\quad
 \norm{D^jf(x)}_{\rm op}\le j!L\rho_f^{2-j},\quad j\ge3,
\end{equation}
where $0<\mu\le L$ and $\rho_f>0$. Let $x_\star$ be its minimizer,
write $F(x):=f(x)-f(x_\star)$ and $\kappa:=L/\mu$, and choose
$B>0$ with $F(x_0)\le B$. Set
$\ell:=\sqrt{B/L}$ and $\rho:=\rho_f/\ell$.
Choose $h,\beta$ by \autoref{thm:hb} at this normalized radius,
and set $\alpha:=(1+\beta)h^2/(2L)$.
Then ordinary heavy-ball, initialized at $x_{-1}=x_0$, satisfies
\begin{equation}\label{eq:final-hb-rate}
 F(x_k)\le\frac85
 \left(1-\frac{17\min\{1,\rho\}}
 {160\sqrt\kappa(1+\log\kappa)}\right)^kF(x_0),\quad k\ge0.
\end{equation}
Every iterate satisfies $F(x_k)\le8B/5$, and every intermediate
Verlet position satisfies $F<5B/2$. The iteration bound
\eqref{eq:analytic-iterations} gives the same relative accuracy
for $F$. For fixed class data $L,\mu,\rho_f,B$, the parameters
are the same for every allowed starting point and every accuracy.
\end{corollary}
\begin{proof}
Use the normalized potential from \eqref{eq:elem-normalization}.
Its Hessian satisfies $\kappa^{-1}I\preceq\nabla^2U\preceq I$,
and $U(q_0)\le1$. For $j\ge3$, the chain rule and $L\ell^2=B$ give
\begin{equation*}
\begin{aligned}
 \norm{D^jU(q)}_{\rm op}
 &=\frac{\ell^j}{B}\norm{D^jf(x_\star+\ell q)}_{\rm op}\\
 &\le j!\ell^{j-2}\rho_f^{2-j}
 =j!\left(\frac{\rho_f}{\ell}\right)^{2-j}.
\end{aligned}
\end{equation*}
Thus \autoref{thm:hb} applies with $\rho=\rho_f/\ell$.
By \autoref{lem:hb-reduction}, its positions are exactly the
normalized HB iterates, including the initialization.
Multiply \eqref{eq:analytic-log-rate} by $B$ and use
$F(x_k)=BU(q_k)$ to obtain \eqref{eq:final-hb-rate}.
\end{proof}

The corrected energy is used only in the proof and is chosen
once with the step $h$. The algorithm is ordinary heavy-ball with fixed
$\alpha,\beta$; it does not evaluate the corrected energy.
Appendix~\ref{app:explicit-upper} also gives an optional third fixed
parameter pair. Including it in the initial comparison replaces
$17/160$ in \eqref{eq:final-hb-rate} by $4/25$.

\begin{theorem}[A matching lower bound for equal initial points]\label{thm:analytic-lower-bound}
Fix a normalized analytic radius $0<\rho<\infty$. For each $\kappa$,
choose one real parameter pair $(\alpha,\beta)$ from the class data
in \autoref{cor:hb-units}, and hold it fixed throughout every run.
Assume HB converges to the minimizer for every objective in the class
and every $x_{-1}=x_0$ with $F(x_0)\le B$.
Let $K_{1/2}$ be the supremum, over these objectives and starts, of the first
index $k\ge0$ at which $F(x_k)\le F(x_0)/2$. Then, for sufficiently large
$\kappa$, already in dimension three,
\begin{equation}\label{eq:analytic-halving-lower}
 K_{1/2}=\Omega_\rho(\sqrt\kappa\log\kappa).
\end{equation}
Moreover, any uniform estimate
$F(x_k)\le M_\kappa(1-\gamma_\kappa)^kF(x_0)$ with a finite
prefactor $M_\kappa$ and $0<\gamma_\kappa<1$ must satisfy
$\gamma_\kappa=O_\rho((\sqrt\kappa\log\kappa)^{-1})$.
The constants in these lower bounds are qualitative.
\end{theorem}

A small step or large damping slows HB on a weak quadratic mode.
For sufficiently weak damping, we construct an analytic perturbation of a
quadratic with an attracting cycle on one coordinate. Its basin contains
an equal starting pair. The construction uses an $n$-step return map with
$n$ of order $1/\sqrt{\alpha L}$. The exponential cost of interpolation
in $n$ sets a lower bound on damping. Combining it with the quadratic
mode gives the logarithm in \eqref{eq:analytic-halving-lower}
(Appendix~\ref{app:analytic-lower-bound}).

\section{Construction of the corrected energy for analytic potentials}
\label{sec:proof-verlet}

We now prove \autoref{thm:verlet}. Write $z=(p,q)\in\R^{2d}$
and $\sigma:=\min\{1,\rho\}$. We construct one globally defined,
momentum-even energy $H_h^\sharp$. On $\{H\le5/2\}$, it must satisfy
\begin{equation*}
\begin{aligned}
 |H_h^\sharp-H|&\le H/1250,\\
 \norm{\nabla^2_{pp}H_h^\sharp-I}_{\rm op}&\le3/500,\\
 |H_h^\sharp(\Phi_h(z))-H_h^\sharp(z)|
 &\le100e h\exp\left(-\frac{57\sigma}{100e h}\right)H(z).
\end{aligned}
\end{equation*}
Throughout this section, $h>0$ is the algorithm's step, whereas
$s$ is a variable used to expand the undamped map. The integer
$N\ge1$ denotes the truncation order. We first keep $N$ fixed,
obtain estimates with explicit dependence on $N$, and only then
choose $N=N(h)$.

The idea is to find a differential equation whose exact flow closely
approximates one Verlet step. This \emph{modified equation} has a
Hamiltonian, which it conserves exactly. Finite flow matching then
makes the numerical change of this Hamiltonian vanish to high order
in the step. We use a finite sum of modified coefficients;
convergence of an infinite modified equation is not required.

The proof has five steps. Step~1 constructs the finite modified
Hamiltonians and explains the roles of symplecticity, symmetry, and
momentum reversal. Step~2 turns the derivative assumption into a
complex analytic extension. Step~3 rescales the field at each starting state
and bounds forward and backward Verlet iterates on complex step-size disks
whose radii are uniform over those states. Step~4 uses centered interpolation
of these iterates to bound the modified coefficients. Step~5 fixes one
truncation for all centers, bounds the one-step energy change by the maximum
modulus principle, and controls the value and momentum Hessian of the modified energy. The rescaling supplies two factors of
$\norm{\nabla H(z)}$, converting this error into a bound
proportional to $H(z)$, independently of $d$ and $\kappa$.

\subsection{Step 1: Preliminaries on backward error analysis, modified Hamiltonians}\label{sec:construction}

We seek a finite modified Hamiltonian $\widetilde H_{N,s}$ with
\begin{equation*}
 \widetilde H_{N,s}=H+O(s^2),\quad
 \widetilde H_{N,s}(-p,q)=\widetilde H_{N,s}(p,q),
\end{equation*}
whose Hamiltonian flow agrees with one Verlet step through order $N$.
Here $N$ is fixed and $s$ is a variable step near zero.
The later estimates will track the dependence on $N$, so that the
truncation order can grow as the actual step $h$ decreases.

For a remainder $R(s,z)$ and an integer $m\ge0$, the notation
$R(s,z)=O(s^m)$ uniformly on a compact set $K$ means that there
are constants $C,s_0>0$ such that $\norm{R(s,z)}\le C|s|^m$
for every $z\in K$ and $|s|\le s_0$. In Euclidean space, a set
is compact precisely when it is closed and bounded.
The same constants work for all points of $K$, but may depend on
$K$ and on fixed parameters such as $N$.
For scalar remainders, the norm is absolute value.

\paragraph{Vector fields, finite modified equations, and their flows.}
For a scalar function $K\in C^1(\R^{2d})$, define
\begin{equation}\label{eq:structure-J}
 J:=\begin{pmatrix}0&I\\-I&0\end{pmatrix},\quad
 X_K(z):=J^{-1}\nabla K(z)=(-\nabla_qK(z),\nabla_pK(z)).
\end{equation}
Thus $X_K(z)$ is the velocity in Hamilton's equations, and
$\norm{X_K(z)}=\norm{\nabla K(z)}$.

For the coefficient construction, let $X:\R^{2d}\to\R^{2d}$ be
$C^\infty$. Let $\Psi_s(z)$ be $C^\infty$ jointly in $(s,z)$ near
$\{0\}\times\R^{2d}$ and consistent with $X$, meaning
\begin{equation}\label{eq:method-consistency}
 \Psi_0(z)=z,\quad \left.\partial_s\Psi_s(z)\right|_{s=0}=X(z).
\end{equation}
We reserve $\Phi_s$ for the Verlet map.
Let $\varphi_t(z)$ denote the solution at time $t$ of
$\dot y=X(y)$ with initial condition $y(0)=z$.
For an integer $r\ge1$, the method has \emph{order $r$} if
$\Psi_s(z)-\varphi_s(z)=O(s^{r+1})$ uniformly on each fixed compact
set of initial states for sufficiently small $|s|$.
Given smooth fields $X_1:=X,X_2,\ldots,X_N$, put
\begin{equation}\label{eq:modified-field}
 F_{N,s}:=\sum_{j=1}^N s^{j-1}X_j.
\end{equation}
For fixed $N$ and $s$, let $\widetilde\varphi_{N,t}(z)$ be the flow
of $F_{N,s}$, using the notation of
\citet{hairer}:
\begin{equation}\label{eq:modified-ivp}
 \frac{\partial}{\partial t}\widetilde\varphi_{N,t}(z)
 =F_{N,s}\bigl(\widetilde\varphi_{N,t}(z)\bigr),\quad
 \widetilde\varphi_{N,0}(z)=z.
\end{equation}
Here $t$ is time; the parameter $s$ is held fixed in the ODE and is
suppressed in the flow notation. For fixed $N$ and a compact set of
initial states, this family is jointly $C^\infty$ in $(t,s,z)$ for
sufficiently small $|t|$ and $|s|$.
The expression $\widetilde\varphi_{N,s}(z)$ denotes its value at
$t=s$, with coefficient parameter $s$. When this expression is
differentiated with respect to $s$, both the coefficient parameter
and the final time vary.

\begin{proposition}[Finite modified equation]\label{prop:finite-matching}
Let $X:\R^{2d}\to\R^{2d}$ be $C^\infty$. Assume that $\Psi_s(z)$
is jointly $C^\infty$ near $\{0\}\times\R^{2d}$ and satisfies
the consistency conditions \eqref{eq:method-consistency}.
Then there is a unique sequence of $C^\infty$ fields $X_j$, with $X_1=X$,
such that, for every fixed $N\ge1$,
\begin{equation}\label{eq:modified-matching}
 \Psi_s(z)-\widetilde\varphi_{N,s}(z)=O(s^{N+1}).
\end{equation}
The bound is uniform on each fixed compact set of initial states for
sufficiently small $|s|$. Its constant and the permitted range of $s$
may depend on that set and on $N$.

The coefficients are determined recursively by
\begin{equation}\label{eq:coefficient-recursion}
 X_{r+1}(z):=\left.\frac1{(r+1)!}\partial_s^{r+1}
       \bigl(\Psi_s(z)-\widetilde\varphi_{r,s}(z)\bigr)\right|_{s=0},\quad r\ge1.
\end{equation}
More precisely,
\begin{equation}\label{eq:modified-leading-difference}
 \Psi_s(z)-\widetilde\varphi_{r,s}(z)
 =s^{r+1}X_{r+1}(z)+s^{r+2}R_r(s,z),
\end{equation}
where $R_r$ is jointly $C^\infty$ near $\{0\}\times\R^{2d}$.
In particular, $R_r$ and $D_zR_r$ are bounded on each fixed compact
set for sufficiently small $|s|$.
\end{proposition}

The coefficient recursion follows \citet[Section IX.1 and Lemma IX.7.3]{hairer}.
\autoref{app:finite-matching} proves the expansion with a smooth remainder
and the uniform bounds on compact sets.
All modified vector fields used below are finite sums; no convergence
of the infinite modified equation is required.

\begin{definition}[Symplecticity, symmetry, and reversibility]\label{def:method-structure}
Let $\Psi_s$ be a smooth family of locally invertible maps on an open
subset of $\R^{2d}$. All identities below are understood on their common
domains for sufficiently small $|s|$.
\begin{enumerate}
\item The method is \emph{symplectic} if
\begin{equation*}
 D\Psi_s(z)^\top JD\Psi_s(z)=J.
\end{equation*}
\item The method is \emph{symmetric} if reversing the step inverts the map:
\begin{equation*}
 \Psi_{-s}=\Psi_s^{-1}.
\end{equation*}
\item Let $\mathcal R$ be a linear involution, so $\mathcal R^2=I$.
The method is \emph{$\mathcal R$-reversible} if
\begin{equation*}
 \mathcal R\Psi_s\mathcal R=\Psi_s^{-1}.
\end{equation*}
The differential equation $\dot z=X(z)$ is $\mathcal R$-reversible if
$X(\mathcal Rz)=-\mathcal R X(z)$.
\end{enumerate}
For Verlet we use the momentum reversal $\mathcal R(p,q)=(-p,q)$.
\end{definition}

\paragraph{What these properties provide.}
Symplecticity supplies Hamiltonians for the modified coefficients.
After their additive constants are chosen to vanish at the origin,
symmetry removes the odd powers of $s$ from the finite modified
Hamiltonian. Reversibility under momentum reversal implies that this
Hamiltonian is even in $p$.
The following statements establish these three implications.

\begin{hairertheorem}[Hamiltonian coefficients: Theorem IX.3.1 of \citet{hairer}]
\label{thm:book-Hamiltonian}
Let $H\in C^\infty(\R^{2d})$ and $X=X_H$.
Suppose $\Psi_s$ satisfies the hypotheses of
\autoref{prop:finite-matching} and is symplectic.
Then, for every $j\ge2$, there is $H_j\in C^\infty(\R^{2d})$ such that
$X_j=J^{-1}\nabla H_j$. Consequently,
\begin{equation}\label{eq:modified-Hamiltonian}
 \widetilde H_{N,s}:=H+\sum_{j=2}^N s^{j-1}H_j,\quad
 F_{N,s}=J^{-1}\nabla\widetilde H_{N,s}.
\end{equation}
Each $H_j$ is determined up to an additive constant.
\end{hairertheorem}

\begin{hairertheorem}[Symmetry: Theorem IX.2.2 of \citet{hairer}]
\label{thm:book-symmetric}
If $\Psi_s$ satisfies the hypotheses of
\autoref{prop:finite-matching} and is symmetric, then $X_j=0$ for every
even $j$. Thus $F_{N,s}$ contains only even powers of $s$.
\end{hairertheorem}

\begin{hairertheorem}[Reversibility: Theorem IX.2.3 of \citet{hairer}]
\label{thm:book-reversible}
Suppose $\Psi_s$ satisfies the hypotheses of
\autoref{prop:finite-matching}. If the differential equation and the
method are both $\mathcal R$-reversible, then
\begin{equation*}
 X_j(\mathcal Rz)=-\mathcal R X_j(z)\quad(j\ge1),\qquad
 F_{N,s}(\mathcal Rz)=-\mathcal R F_{N,s}(z).
\end{equation*}
\end{hairertheorem}

These three theorems require smoothness, without convexity or analyticity.
Following \citet{hairer}, we write $H_j$ for the coefficients
and $\widetilde H$ for the modified Hamiltonian.
Our additional indices $N,s$ record the finite truncation
and its step parameter. The book's vector fields $f_j$ are denoted by
$X_j$ here, since $f$ already denotes the optimization objective.

\begin{lemma}[The modified Hamiltonian for Verlet]\label{lem:Verlet-structure}
Let $U\in C^\infty(\R^d)$ and $H(p,q)=\norm p^2/2+U(q)$.
Then all three preceding theorems apply to $\Phi_s$, with
$X=X_H$ and $\mathcal R(p,q)=(-p,q)$.
Choose $H_j(0,0)=0$ for $j\ge2$.
Then $H_j=0$ for even $j$, and $\widetilde H_{N,s}$ is even in $p$.
In particular, $\widetilde H_{N,s}-H=O(s^2)$ for each fixed $N$.
\end{lemma}

\begin{proof}
\step{1. Check the Verlet stages.}
The kick and drift maps are
\begin{equation*}
 \mathrm K_s(p,q):=(p-s\nabla U(q),q),\quad
 \mathrm D_s(p,q):=(p,q+sp),
\end{equation*}
with
\begin{equation}\label{eq:verlet-splitting}
 \Phi_s=\mathrm K_{s/2}\circ\mathrm D_s\circ\mathrm K_{s/2}.
\end{equation}
Their Jacobians satisfy
\begin{equation*}
\begin{aligned}
 D\mathrm K_s&=\begin{pmatrix}I&-s\nabla^2U(q)\\0&I\end{pmatrix},\quad
 D\mathrm D_s=\begin{pmatrix}I&0\\sI&I\end{pmatrix},\\
 (D\mathrm K_s)^\top JD\mathrm K_s
 &=\begin{pmatrix}0&I\\-I&s(\nabla^2U(q)-\nabla^2U(q)^\top)\end{pmatrix}=J,\\
 (D\mathrm D_s)^\top JD\mathrm D_s&=J.
\end{aligned}
\end{equation*}
The equality $\nabla^2U(q)^\top=\nabla^2U(q)$ follows from
$U\in C^2$. If $\Psi$ and $\Theta$ are symplectic maps whose composition
is defined, the chain rule gives
\begin{equation*}
\begin{aligned}
 D(\Psi\circ\Theta)(z)^\top J D(\Psi\circ\Theta)(z)
 &=D\Theta(z)^\top
   \bigl(D\Psi(\Theta(z))^\top J D\Psi(\Theta(z))\bigr)D\Theta(z)\\
 &=D\Theta(z)^\top JD\Theta(z)=J.
\end{aligned}
\end{equation*}
Applying this identity to the three stages in
\eqref{eq:verlet-splitting} proves that $\Phi_s$ is symplectic.

The stage formulas are smooth and give $\Phi_0(z)=z$ and
\begin{equation*}
 \left.\partial_s\Phi_s(p,q)\right|_{s=0}
 =\left(-\tfrac12\nabla U(q),0\right)+(0,p)
   +\left(-\tfrac12\nabla U(q),0\right)=X_H(p,q).
\end{equation*}
Thus $\Phi_s$ is consistent. Also,
$\mathrm K_s^{-1}=\mathrm K_{-s}$ and
$\mathrm D_s^{-1}=\mathrm D_{-s}$. Reversing the order of the three
stages gives
\begin{equation*}
 \Phi_s^{-1}
 =\mathrm K_{-s/2}\circ\mathrm D_{-s}\circ\mathrm K_{-s/2}
 =\Phi_{-s}.
\end{equation*}
For $\mathcal R(p,q)=(-p,q)$, direct substitution gives
\begin{equation*}
 \mathcal R\mathrm K_s\mathcal R=\mathrm K_{-s},\quad
 \mathcal R\mathrm D_s\mathcal R=\mathrm D_{-s},\quad
 X_H(\mathcal Rz)=-\mathcal R X_H(z).
\end{equation*}
Hence $\mathcal R\Phi_s\mathcal R=\Phi_{-s}=\Phi_s^{-1}$.

\step{2. Obtain the Hamiltonian and its parity.}
By \autoref{thm:book-Hamiltonian}, each coefficient has a Hamiltonian
$H_j$, and their finite sum is $\widetilde H_{N,s}$.
Symmetry of $\Phi_s$ and \autoref{thm:book-symmetric} imply $X_j=0$
for even $j$. For these indices, $\nabla H_j=JX_j=0$ on the connected
space $\R^{2d}$, so $H_j$ is constant. The normalization $H_j(0,0)=0$
then implies $H_j=0$.
The differential equation and $\Phi_s$ are both $\mathcal R$-reversible,
so \autoref{thm:book-reversible} implies
$F_{N,s}(\mathcal Rz)=-\mathcal R F_{N,s}(z)$. In terms of its
Hamiltonian, this identity is
\begin{equation*}
 \nabla_p\widetilde H_{N,s}(-p,q)
   =-\nabla_p\widetilde H_{N,s}(p,q),\quad
 \nabla_q\widetilde H_{N,s}(-p,q)
   =\nabla_q\widetilde H_{N,s}(p,q).
\end{equation*}
For fixed $N,s$, define
$G(p,q):=\widetilde H_{N,s}(-p,q)-\widetilde H_{N,s}(p,q)$.
The preceding identities and the chain rule give
\begin{equation*}
\begin{aligned}
 \nabla_pG(p,q)
 &=-\nabla_p\widetilde H_{N,s}(-p,q)
   -\nabla_p\widetilde H_{N,s}(p,q)=0,\\
 \nabla_qG(p,q)
 &=\nabla_q\widetilde H_{N,s}(-p,q)
   -\nabla_q\widetilde H_{N,s}(p,q)=0.
\end{aligned}
\end{equation*}
Thus $G$ is constant on $\R^{2d}$. Since $G(0,q)=0$, it is identically
zero, proving that $\widetilde H_{N,s}$ is even in $p$.
\end{proof}

\paragraph{Where the structure enters the convergence proof.}
The identity $F_{N,s}=J^{-1}\nabla\widetilde H_{N,s}$ makes
$\widetilde H_{N,s}$ constant along the truncated modified flow.
This will turn the matching estimate into a bound for the numerical
energy change. The size estimates in \autoref{lem:finite-field} use
$X_2=0$ to obtain an $O(s^2)$ correction; second-order accuracy would
also supply this particular fact. Symmetry implies that every odd power
of $s$ has zero coefficient in both $F_{N,s}$ and the normalized
$\widetilde H_{N,s}$.
Finally, evenness in $p$ gives
\begin{equation*}
 \nabla_p\widetilde H_{N,s}(0,q)=0.
\end{equation*}
Together with the momentum-Hessian lower bound, this is precisely
what yields the damping estimate \eqref{eq:transfer-main-damping}
in the proof sketch of \autoref{thm:transfer};
Appendix~\ref{app:transfer-estimates} gives its full derivation.
These are the structural properties
used in the master theorem.

\paragraph{Global Hamiltonians and local flows.}
For fixed $N$ and $s$, \autoref{thm:book-Hamiltonian} defines
$\widetilde H_{N,s}$ on all of $\R^{2d}$.
\autoref{app:hamiltonians} proves this directly by constructing
each coefficient as a segment integral. The corresponding flow
$\widetilde\varphi_{N,t}$ exists on the interval supplied by the
local ODE theorem; global definition of its Hamiltonian does not
ensure existence for every time. We use this flow only for one
step, on an interval whose existence is justified in each application.

\paragraph{The first energy correction.}
For the kick--drift--kick ordering in \eqref{eq:verlet-splitting},
\begin{equation}\label{eq:first-modified-correction}
 H_3(p,q)=\frac1{12}p^\top\nabla^2U(q)p
          -\frac1{24}\norm{\nabla U(q)}^2
          +\frac1{24}\norm{\nabla U(0)}^2.
\end{equation}
This follows from the general Strang-splitting formula on p.~349 of
\citet{hairer}, with $H^{[1]}=U$ and $H^{[2]}=\norm p^2/2$.
The displayed formula (IX.4.6) in the book uses the opposite stage
ordering. The additive constant in \eqref{eq:first-modified-correction}
enforces $H_3(0,0)=0$. It vanishes under \autoref{thm:verlet},
where $\nabla U(0)=0$.
For $N\ge3$, the first terms of $\widetilde H_{N,s}$ are
$H+s^2H_3$. The remaining proof bounds the full finite sum.

\subsection{Step 2: Preliminaries on analytic functions and derivative bounds}
\label{sec:analytic}

For fixed $N$ and a fixed compact set of initial states, the finite
construction gives constants $C_N,s_N>0$ such that
\begin{equation*}
 \norm{\Psi_s(z)-\widetilde\varphi_{N,s}(z)}\le C_N|s|^{N+1},
 \quad |s|\le s_N.
\end{equation*}
The constants $C_N$ may grow and the admissible radii $s_N$ may shrink
with $N$. To choose $N=N(h)$, we need estimates that display this
dependence. Analyticity supplies them through Cauchy's coefficient
formula. We first introduce the analytic notions and explain why the
derivative bound in \autoref{thm:verlet} is sufficient.

All iterates remain real. Complex variables are used to bound Taylor
coefficients and the modified-energy error. In these preliminaries,
$m,\ell\ge1$ are integers denoting domain and target dimensions.
For $w\in\C^m$, set
$\norm w^2:=\sum_{i=1}^m|w_i|^2$; matrix norms are induced operator norms.

\begin{definition}[Power series and convergence]\label{def:series}
Let $a\in\C^m$ and $c_\alpha\in\C^\ell$ for
$\alpha\in\mathbb N_0^m$, where $\mathbb N_0=\{0,1,2,\ldots\}$.
Write
\begin{equation*}
 (w-a)^\alpha:=\prod_{i=1}^m(w_i-a_i)^{\alpha_i},\quad
 |\alpha|:=\sum_{i=1}^m\alpha_i,\quad
 S_n(w):=\sum_{|\alpha|\le n}c_\alpha(w-a)^\alpha.
\end{equation*}
The monomial $(w-a)^\alpha$ is a scalar: for example, when
$m=2$ and $\alpha=(2,1)$, it equals $(w_1-a_1)^2(w_2-a_2)$.
The coefficient $c_\alpha$ makes the corresponding summand a vector.
\begin{enumerate}
\item The series converges to $f(w)$ at a point $w$ if $S_n(w)\to f(w)$.
\item It converges absolutely if $\sum_\alpha\norm{c_\alpha(w-a)^\alpha}<\infty$.
\item It converges uniformly to $f$ on a set $E$ if $\sup_{w\in E}\norm{S_n(w)-f(w)}\longrightarrow0$.
\item It converges uniformly absolutely on $E$ if $\sup_{w\in E}\sum_{|\alpha|>n}
       \norm{c_\alpha(w-a)^\alpha}\longrightarrow0$.
\end{enumerate}
These definitions also apply to real variables.
\end{definition}

Uniform convergence bounds the truncation error simultaneously over
$E$. Absolute convergence requires summability of the individual
term norms.

\begin{definition}[Holomorphic and real analytic maps]\label{def:holomorphic}
Let $\Omega\subset\C^m$ be open.
\begin{enumerate}
\item A map $f:\Omega\to\C^\ell$ is \emph{holomorphic}, or complex
analytic, if each $a\in\Omega$ has a ball $\{w:\norm{w-a}<r\}\subset\Omega$
on which $f$ has a power-series representation:\footnote{For a power-series
representation valid throughout this ball, convergence is absolute at its
interior points. This follows from the representation on a neighborhood,
not from openness alone.}
\begin{equation*}
 f(w)=\sum_{\alpha\in\mathbb N_0^m}c_\alpha(w-a)^\alpha.
\end{equation*}
\item Following \citet{lebl}, we call a map on an open
subset of $\R^m$ \emph{real analytic} if it has the same local
representation with real variables and real coefficients.
\item ``Holomorphic near a set $A$'' means holomorphic on an open
set containing $A$. Let $D\subset\R^m$ be open and let
$f:D\to\R^\ell$. For $a\in D$, a holomorphic extension of
$f$ near $a$ is a holomorphic map $F:\Omega\to\C^\ell$,
where $\Omega\subset\C^m$ is an open neighborhood of $a$,
$\Omega\cap\R^m\subset D$, and $F(x)=f(x)$ for every
$x\in\Omega\cap\R^m$.
\end{enumerate}
\end{definition}

For maps of real variables, ``analytic'' is an abbreviation for
``real analytic''; in particular, this is the meaning of ``analytic
potential'' in this paper. For maps on an open complex domain,
``complex analytic'' means ``holomorphic''. In the complex-neighborhood
hypotheses of \citet{hairer}, ``analytic'' has
this latter meaning. We use the explicit terms when passing between
real maps and their complex extensions.

For $s\in\C$ and $z=(z_1,\ldots,z_{2d})\in\C^{2d}$,
joint holomorphy of $\Psi_s(z)$ means holomorphy in all these
complex variables together.

The following properties of holomorphic functions are given in
\citet{lebl}. They apply componentwise to the vector-valued maps below.

\begin{analysisproposition}[Holomorphic extensions]
\label{prop:analytic-facts}
The following statements hold:
\begin{enumerate}
\item Let $D\subset\R^m$ be open and let $f:D\to\R^\ell$.
Then $f$ is real analytic if and only if it admits a holomorphic
extension near every point of $D$.
\item Let $\Omega\subset\C^m$ be open. Suppose holomorphic maps
$f_n:\Omega\to\C^\ell$ converge to $f$ uniformly on every compact
set $K\subset\Omega$, meaning
$\sup_{w\in K}\norm{f_n(w)-f(w)}\to0$ as $n\to\infty$
for each such $K$. Then $f$ is holomorphic on $\Omega$.
\item Let $\Omega\subset\C^m$ be open and connected, with
$\Omega\cap\R^m\ne\varnothing$. Two holomorphic maps on $\Omega$
that agree on $\Omega\cap\R^m$ agree throughout $\Omega$.
\item Sums, derivatives, and
compositions of holomorphic maps, and products of scalar holomorphic
functions, are holomorphic wherever these operations are defined.
\end{enumerate}
\end{analysisproposition}

\begin{analysisproposition}[Cauchy--Riemann equations and Cauchy estimates]
\label{prop:cauchy-tools}
We use the following one-variable results from
\citet{lebl}.
\begin{enumerate}
\item Let $\Omega\subset\C$ be open, and write
$f(x+iy)=u(x,y)+iv(x,y)$ with $u,v\in C^1(\Omega;\R)$.
Then $f$ is holomorphic on $\Omega$ if and only if
$u_x=v_y$ and $u_y=-v_x$ throughout $\Omega$.
\item Let $f:\{s\in\C:|s|<s_0\}\to\C^\ell$ be holomorphic,
where $s_0>0$ and $\ell\ge1$. For $0<r<s_0$, $|s|<r$, and
every integer $j\ge0$, Cauchy's formula gives
\begin{equation*}
 f^{(j)}(s)=\frac{j!}{2\pi i}\int_{|\zeta|=r}
       \frac{f(\zeta)}{(\zeta-s)^{j+1}}d\zeta.
\end{equation*}
In particular,
\begin{equation*}
\begin{aligned}
 \norm{f^{(j)}(s)}
 &\le\frac{j!r}{(r-|s|)^{j+1}}
       \sup_{|\zeta|=r}\norm{f(\zeta)},\\
 \left\|\frac{f^{(j)}(0)}{j!}\right\|
 &\le r^{-j}\sup_{|\zeta|=r}\norm{f(\zeta)}.
\end{aligned}
\end{equation*}
The case $j=0$ is the integral formula for $f$ itself. The formulas
apply componentwise, and the estimates use the Euclidean norm.
\end{enumerate}
\end{analysisproposition}

The circle is traversed counterclockwise: substituting
$\zeta=re^{i\theta}$ and $d\zeta=ire^{i\theta}d\theta$, with
$0\le\theta\le2\pi$, turns the contour integral into an ordinary
integral in $\theta$. We will use the estimate in the step variable
to bound Taylor coefficients, and along a complex line in the state
variable to bound a first derivative.

\begin{remark}
\begin{itemize}
\item \emph{Agreement on real inputs is not enough.}
Both $z^2$ and $|z|^2$ restrict to $x^2$ on the real axis, but
$|z|^2$ fails the Cauchy--Riemann equations away from zero and is
not holomorphic near zero. Uniqueness in
\autoref{prop:analytic-facts}(3) requires holomorphy of both extensions.
\item \emph{Analyticity does not imply a uniform radius.}
The real-analytic function $1/x$ on $(0,\infty)$ has Taylor radius
$a$ at each $a>0$, tending to zero as $a\downarrow0$.
Our estimates require a radius uniform over all admissible centers.
\end{itemize}
\end{remark}

To apply \autoref{prop:analytic-facts}(2) on an open ball, it suffices
to prove uniform convergence on each smaller closed ball with the
same center: every compact subset lies in one of them. The error
bound may depend on the smaller radius.

The next proposition constructs the required extension directly
from the derivative bound \eqref{eq:U-derivatives}, without assuming
real analyticity separately. Writing $g:=\nabla U$, it first proves
that the real Taylor series equals $g$, then uses the same coefficients
to define a holomorphic extension. The construction gives more than
local existence: the complex radius $\rho/2$ is valid at every real
center, and \eqref{eq:complex-Taylor-tail-bound} bounds the nonlinear
remainder for displacements of norm at most $\rho/16$.

Recall the multilinear derivatives and operator norms from
\autoref{sec:prelim}: $D^mg(q)$ is vector-valued, whereas
$D^{m+1}U(q)$ is scalar-valued. Their norms are related as follows.

\begin{lemma}[Higher derivatives of the gradient]\label{lem:gradient-derivatives}
Let $m\ge1$, $U\in C^{m+1}(\R^d)$, and $g:=\nabla U$.
Then, for every $q\in\R^d$ and $w,v_1,\ldots,v_m\in\R^d$,
\begin{equation*}
 w^\top D^mg(q)[v_1,\ldots,v_m]
 =D^{m+1}U(q)[w,v_1,\ldots,v_m].
\end{equation*}
Consequently, $\norm{D^mg(q)}_{\rm op}
=\norm{D^{m+1}U(q)}_{\rm op}$.
\end{lemma}
\begin{proof}
Fix $w$ and apply $D^m$ to the scalar identity
$w^\top g(q)=DU(q)[w]$. On the left, the fixed linear functional
$w^\top$ commutes with differentiation. On the right, the definition
of higher derivatives and equality of mixed partial derivatives
give $D^{m+1}U(q)[w,v_1,\ldots,v_m]$, proving the first identity.
The Euclidean dual-norm identity
$\norm y=\sup_{\norm w=1}|w^\top y|$ then gives
\begin{equation*}
\begin{aligned}
 \norm{D^mg(q)}_{\rm op}
 &=\sup_{\norm{v_1}=\cdots=\norm{v_m}=\norm w=1}
     |D^{m+1}U(q)[w,v_1,\ldots,v_m]|\\
 &=\norm{D^{m+1}U(q)}_{\rm op}.
\end{aligned}
\end{equation*}
\end{proof}

\begin{proposition}[Factorial derivative growth gives analytic extensions]
\label{prop:factorial-analytic}
Let $U\in C^\infty(\R^d)$, set $g:=\nabla U$, and suppose that
\begin{equation}\label{eq:factorial-growth}
 \norm{D^jU(q)}_{\rm op}\le j!\rho^{2-j},
 \quad q\in\R^d,\quad j\ge3,
\end{equation}
for some $\rho>0$. Then, at every center $a\in\R^d$:
\begin{enumerate}
\item \emph{Real Taylor representation.} For $v\in\R^d$ with $\norm v<\rho$,
\begin{equation}\label{eq:real-gradient-Taylor-series}
 g(a+v)=\sum_{m=0}^{\infty}\frac{D^mg(a)[v,\ldots,v]}{m!},
\end{equation}
where the term with $m=0$ means $g(a)$. 
\item \emph{Holomorphic extension with a uniform bound.}
The same series, with the derivatives extended by complex
multilinearity, defines a holomorphic extension $g_a^{\C}$ on
$\{a+v:v\in\C^d,\ \norm v<\rho/2\}$.
Moreover,
\begin{equation}\label{eq:complex-Taylor-tail-bound}
 \norm{g_a^{\C}(a+v)-g(a)-\nabla^2U(a)v}\le\norm v,
 \qquad v\in\C^d,\quad\norm v\le\rho/16.
\end{equation}
\end{enumerate}
The radii and the displayed bound are independent of the chosen center $a$.
\end{proposition}
\begin{proof}
\step{1. Prove the real Taylor representation.}
By \autoref{lem:gradient-derivatives} and \eqref{eq:factorial-growth},
for every $m\ge2$ and $q\in\R^d$,
\begin{equation}\label{eq:gradient-derivative-growth}
 \norm{D^mg(q)}_{\rm op}
 =\norm{D^{m+1}U(q)}_{\rm op}\le(m+1)!\rho^{1-m}.
\end{equation}
For real $v$ and $n\ge2$, Taylor's integral remainder gives
\begin{equation}\label{eq:gradient-Taylor-remainder}
 \left\|g(a+v)-\sum_{m=0}^{n-1}
       \frac{D^mg(a)[v,\ldots,v]}{m!}\right\|
 \le\frac{\norm v^n}{n!}
       \sup_{0\le t\le1}\norm{D^ng(a+tv)}_{\rm op}
 \le(n+1)\norm v\left(\frac{\norm v}{\rho}\right)^{n-1}.
\end{equation}
If $\norm v<\rho$, the right-hand side tends to zero as
$n\to\infty$. This proves \eqref{eq:real-gradient-Taylor-series}.

\step{2. Construct the holomorphic extension.}
For each $m\ge1$, the real derivative $D^mg(a)$ is symmetric and
multilinear. By \autoref{lem:complex-multilinear}, it has a unique
extension to complex inputs that is complex linear in each argument.
We retain the same notation for this extension; the constant term
remains $g(a)$. The operator norms below are taken over real unit
inputs. For $m\ge2$ and $v\in\C^d$, the lemma and
\eqref{eq:gradient-derivative-growth} give
\begin{equation*}
 \norm{D^mg(a)[v,\ldots,v]}
 \le\norm{D^mg(a)}_{\rm op}(2\norm v)^m
 \le(m+1)!\rho^{1-m}(2\norm v)^m.
\end{equation*}
The Taylor term contains the factor $1/m!$. Since
$(m+1)!=(m+1)m!$, its bound simplifies to
\begin{equation*}
\begin{aligned}
 \left\|\frac{D^mg(a)[v,\ldots,v]}{m!}\right\|
 &\le\frac{(m+1)!}{m!}
       \frac{(2\norm v)^m}{\rho^{m-1}}\\
 &=(m+1)\frac{(2\norm v)^m}{\rho^{m-1}}
 =2\norm v(m+1)
       \left(\frac{2\norm v}{\rho}\right)^{m-1}.
\end{aligned}
\end{equation*}
For every $0<r<\rho/2$ and $m\ge2$, this gives
\begin{equation*}
 \sup_{\norm v\le r}
       \left\|\frac{D^mg(a)[v,\ldots,v]}{m!}\right\|
 \le2r(m+1)\left(\frac{2r}{\rho}\right)^{m-1}.
\end{equation*}
Since $2r/\rho<1$, the scalar bounds on the right form a convergent
series in $m$. Each Taylor term is a homogeneous polynomial: a
finite sum of monomials of total degree $m$.
The Weierstrass $M$-test, as stated by
\citet{lebl-analysis}, therefore gives uniform
convergence of the series of homogeneous polynomials on
$\{v:\norm v\le r\}$. Indeed, every finite tail of these polynomial
terms has norm bounded by the corresponding tail of the scalar
series, independently of $v$. Those scalar tails tend to zero,
giving one truncation-error bound valid throughout the closed ball.
Each partial sum is a polynomial in the
complex coordinates of $v$, and hence is holomorphic. Every compact
subset of $\{v:\norm v<\rho/2\}$ lies in one such closed ball.
By \autoref{prop:analytic-facts}(2), the limit
\begin{equation}\label{eq:complex-gradient-extension}
 g_a^{\C}(a+v):=\sum_{m=0}^{\infty}
       \frac{D^mg(a)[v,\ldots,v]}{m!},\qquad\norm v<\rho/2,
\end{equation}
is holomorphic. Step~1 proves agreement with $g$ at real arguments.

\step{3. Bound the nonlinear part on a smaller ball.}
For $0\le x<1$, the geometric-series identity and its termwise
derivative are
\begin{equation*}
 \sum_{m=0}^{\infty}x^m=\frac1{1-x},\quad
 \sum_{m=1}^{\infty}m x^{m-1}=\frac1{(1-x)^2}.
\end{equation*}
Differentiation is valid inside the radius of convergence.
Split $m+1$ into $m$ and $1$, and remove the $m=1$ term from each sum:
\begin{equation*}
\begin{aligned}
 \sum_{m=2}^{\infty}(m+1)x^{m-1}
 &=\sum_{m=2}^{\infty}m x^{m-1}
   +\sum_{m=2}^{\infty}x^{m-1}\\
 &=\left(\frac1{(1-x)^2}-1\right)
   +\left(\frac1{1-x}-1\right)\\
 &=\frac{x(3-2x)}{(1-x)^2}.
\end{aligned}
\end{equation*}
At $x=1/8$, this sum is $22/49$.
For $\norm v\le\rho/16$, we have $2\norm v/\rho\le1/8$,
so the termwise estimate from Step~2 gives
\begin{equation*}
 \norm{g_a^{\C}(a+v)-g(a)-\nabla^2U(a)v}
 \le2\norm v\sum_{m=2}^{\infty}(m+1)(1/8)^{m-1}
 =\frac{44}{49}\norm v\le\norm v.
\end{equation*}
This proves \eqref{eq:complex-Taylor-tail-bound}.
\end{proof}

Assumption \eqref{eq:factorial-growth} is exactly the
derivative-growth condition \eqref{eq:U-derivatives} in
\autoref{thm:verlet}.

\begin{remark}[Smoothness alone does not give a Taylor representation]
The function $u(x)=e^{-1/x^2}$ for $x\ne0$, with $u(0)=0$, belongs
to $C^\infty(\R)$. Indeed, for each $j\ge0$, differentiation on
$\R\setminus\{0\}$ gives
$u^{(j)}(x)=P_j(1/x)e^{-1/x^2}$ for a polynomial $P_j$.
Both this expression and its quotient by $x$ tend to zero as $x\to0$.
Induction on $j$ therefore proves that every derivative extends
continuously to zero and that $u^{(j)}(0)=0$.
Thus the Taylor series at zero is identically zero, whereas
$u(x)>0$ for $x\ne0$.
For every fixed derivative order $j$, the function $u^{(j)}$ is
bounded on $[-1,1]$. However, there are no constants $C,A,\delta>0$
such that $\sup_{|x|<\delta}|u^{(j)}(x)|\le CA^j j!$ for every
$j\ge0$: Taylor's remainder estimate would then force $u$ to equal
its zero Taylor series near the origin. A bound of the form $CA^j j!$,
common to all derivative orders and all points in a fixed neighborhood,
is sufficient for real analyticity. The issue is growth with derivative
order, not a singularity of any fixed derivative at zero.
\end{remark}

\subsection{Step 3: Rescaling and a complex time disk for Verlet iterates}
\label{sec:book-estimates}\label{sec:uniform-estimates}

We use the global modified Hamiltonians constructed in Step~1.
The estimates below quantify their coefficients directly from finitely
many forward and backward Verlet steps. This allows us to choose the
same truncation throughout the energy region, while keeping explicit
constants in the resulting convergence rate.

Throughout Steps~3--5, assume the hypotheses of \autoref{thm:verlet}
and write $g=\nabla U$ and $\sigma=\min\{1,\rho\}$.
The curvature and derivative assumptions imply
\begin{subequations}\label{eq:conditional-derivative-bounds}
\begin{align}
 \norm{\nabla^2U(q)}_{\rm op}&\le1,
 \label{eq:conditional-Hessian-bound}\\
 \norm{D^jU(q)}_{\rm op}&\le j!\rho^{2-j},\quad j\ge3.
 \label{eq:conditional-higher-derivatives}
\end{align}
\end{subequations}
At a center $z_c=(p_c,q_c)$ with $0<H(z_c)\le5/2$, the gradient
bound in \autoref{lem:energy-basic} gives
\begin{equation}\label{eq:energy-scale-bound}
 0<\epsilon_c^2:=\norm{\nabla H(z_c)}^2
 =\norm{p_c}^2+\norm{g(q_c)}^2\le2H(z_c)\le5.
\end{equation}
The affine chart $z=z_c+\epsilon_cY$ therefore normalizes the
field at its center, with a scale bounded independently of $\kappa$.
The center and scale are held fixed when differentiating in $Y$;
the time variable and step size are unchanged.

\begin{lemma}[The equations and maps under rescaling]\label{lem:rescaling}
Let $U\in C^\infty(\R^d)$ satisfy
\eqref{eq:conditional-derivative-bounds}. Fix $z_c=(p_c,q_c)$ and set
\begin{equation}\label{eq:gradient-scale}
 \epsilon_c:=\norm{\nabla H(z_c)}
 =\sqrt{\norm{p_c}^2+\norm{\nabla U(q_c)}^2}.
\end{equation}
Assume $0<\epsilon_c\le\sqrt5$, and define $A_c(Y):=z_c+\epsilon_cY$.
Then $\norm{p_c}/\epsilon_c\le1$ and
$\norm{\nabla U(q_c)}/\epsilon_c\le1$. With $X:=X_H$ and
$Y=(P,Q)$, the following identities hold for real variables.
\begin{enumerate}
\item \emph{Differential equation and Hamiltonian.} Define
\begin{equation}\label{eq:transformed-field-map}
\begin{aligned}
 \bar X(Y)&:=\epsilon_c^{-1}X(A_c(Y)),\\
 \bar H(Y)&:=\epsilon_c^{-2}\bigl(H(A_c(Y))-H(z_c)\bigr).
\end{aligned}
\end{equation}
Then $z(t)=A_c(Y(t))$ solves $\dot z=X(z)$ if and only if
$Y$ solves $\dot Y=\bar X(Y)$. Moreover,
$\bar X=J^{-1}\nabla_Y\bar H$ and $\norm{\bar X(0)}=1$.

\item \emph{Verlet map.} The conjugated map
$\bar\Phi_s:=A_c^{-1}\circ\Phi_s\circ A_c$ is exactly Verlet
applied to the transformed Hamiltonian $\bar H$, with the same step $s$.
Writing $\bar g(Q):=\nabla U(q_c+\epsilon_cQ)/\epsilon_c$, its stages are
\begin{equation}\label{eq:rescaled-verlet-stages}
\begin{aligned}
 P^{1/2}&=P-\frac{s}{2}\bar g(Q),\\
 Q^+&=Q+s(p_c/\epsilon_c+P^{1/2}),\\
 P^+&=P^{1/2}-\frac{s}{2}\bar g(Q^+).
\end{aligned}
\end{equation}
The map is jointly $C^\infty$ in $(s,Y)$, symplectic, and consistent:
$\bar\Phi_0(Y)=Y$ and $\partial_s\bar\Phi_s(Y)|_{s=0}=\bar X(Y)$.

\item \emph{Modified equation, flow, and Hamiltonian.}
Let $\bar X_j$ be the modified coefficients of $\bar\Phi_s$ from
\autoref{prop:finite-matching}, and set
$\bar F_{N,s}:=\sum_{j=1}^Ns^{j-1}\bar X_j$. Then
\begin{equation}\label{eq:field-covariance}
\begin{aligned}
 \bar X_j(Y)&=\epsilon_c^{-1}X_j(A_c(Y)),\quad j\ge1,\\
 \bar F_{N,s}(Y)&=\epsilon_c^{-1}F_{N,s}(A_c(Y)).
\end{aligned}
\end{equation}
For fixed $N,s$, its flow is
$A_c^{-1}\circ\widetilde\varphi_{N,t}\circ A_c$ wherever defined.
Its Hamiltonian is
\begin{equation*}
\begin{aligned}
 \bar H_{N,s}(Y)&:=\epsilon_c^{-2}
 \bigl(\widetilde H_{N,s}(A_c(Y))-\widetilde H_{N,s}(z_c)\bigr),\\
 \nabla_Y\bar H_{N,s}&=J\bar F_{N,s}.
\end{aligned}
\end{equation*}
In the original variables, the gradient therefore satisfies
\begin{equation}\label{eq:rescaled-gradient}
 \nabla\widetilde H_{N,s}(A_c(Y))=\epsilon_cJ\bar F_{N,s}(Y).
\end{equation}
\end{enumerate}
The transformation identities require only smoothness and
$\epsilon_c>0$; the upper bound $\sqrt5$ and the derivative bounds are
used in the subsequent uniform estimates.
\end{lemma}
\begin{proof}
\step{1. Transform the equation and the Verlet stages.}
The component bounds follow from the definition of $\epsilon_c$.
Since $DA_c=\epsilon_cI$, the chain rule gives
$\dot z=\epsilon_c\dot Y$ and
$\nabla_Y\bar H=\epsilon_c^{-1}\nabla H\circ A_c$.
These identities prove item~1, including
$\norm{\bar X(0)}=\norm{X(z_c)}/\epsilon_c=1$.

Substitute $p=p_c+\epsilon_cP$, $q=q_c+\epsilon_cQ$,
$p^{1/2}=p_c+\epsilon_cP^{1/2}$, and the corresponding expressions
for $p^+,q^+$ into the original Verlet updates.
Subtracting the center and dividing each update by $\epsilon_c$
gives \eqref{eq:rescaled-verlet-stages}.
The transformed Hamiltonian is separable, with
$\nabla_Q\bar H=\bar g(Q)$ and
$\nabla_P\bar H=p_c/\epsilon_c+P$.
Thus these are its kick--drift--kick stages, with field
$\bar X(P,Q)=(-\bar g(Q),p_c/\epsilon_c+P)$.
Smoothness follows from the stages, and differentiation at $s=0$
gives consistency.

Although $A_c$ need not be symplectic, its scalar derivative cancels:
\begin{equation*}
 D\bar\Phi_s(Y)=\epsilon_c^{-1}D\Phi_s(A_c(Y))(\epsilon_cI)
 =D\Phi_s(A_c(Y)).
\end{equation*}
Hence $D\bar\Phi_s(Y)^\top JD\bar\Phi_s(Y)=J$ by symplecticity
of $\Phi_s$, proving the same property for $\bar\Phi_s$.

\step{2. Identify the modified coefficients and their Hamiltonian.}
Fix $N$, the center, and its scale. With $s$ held fixed, define
$\psi_{N,t}:=A_c^{-1}\circ\widetilde\varphi_{N,t}\circ A_c$.
The chain rule gives
\begin{equation*}
 \partial_t\psi_{N,t}(Y)
 =\epsilon_c^{-1}F_{N,s}(A_c(\psi_{N,t}(Y))),\quad
 \psi_{N,0}(Y)=Y.
\end{equation*}
Thus this is the flow with coefficients
$\epsilon_c^{-1}X_j\circ A_c$. At $t=s$,
\begin{equation*}
\begin{aligned}
 \bar\Phi_s(Y)-\psi_{N,s}(Y)
 &=\epsilon_c^{-1}
   \bigl(\Phi_s(A_c(Y))-\widetilde\varphi_{N,s}(A_c(Y))\bigr)\\
 &=O(s^{N+1}).
\end{aligned}
\end{equation*}
The matching estimate from \autoref{prop:finite-matching} is uniform
on each fixed compact set of $Y$, since its image under $A_c$ is
compact; its constant may depend on the fixed center and scale.
For every $N$, these coefficients therefore satisfy the matching
property for $\bar\Phi_s$. Uniqueness in that proposition identifies
them with $\bar X_j$, proving \eqref{eq:field-covariance} and the
flow identity. Finally, the same chain rule as in item~1, together
with $\nabla\widetilde H_{N,s}=JF_{N,s}$, gives the transformed
Hamiltonian and \eqref{eq:rescaled-gradient}.
\end{proof}

\begin{lemma}[A common complex time disk for integer Verlet iterates]
\label{lem:analytic-chart}
Fix a center with $0<H(z_c)\le5/2$ and use the chart of
\autoref{lem:rescaling}. Set
\begin{equation}\label{eq:interpolation-radii}
 R_q=\frac{3\sigma}{10},\quad R_z=\frac{3\sigma}{100},\quad
 R_p=\frac18,\quad \tau=\frac{19\sigma}{100}.
\end{equation}
If $P_*\in\C^d$, $\norm{P_*}\le R_p$, and
$\norm{(P-P_*,Q)}<R_z$, then, for every integer $m\ge1$, the
map $s\mapsto\bar\Phi_s^m(P,Q)$ is holomorphic on $|s|<\tau/m$.
Every position stage belongs to $\{\norm Q<R_q\}$, and
\begin{equation}\label{eq:local-displacement}
 \norm{\bar\Phi_s^m(P,Q)-(P,Q)}
 \le\frac{18}{5}m|s|.
\end{equation}
The same statements hold with $s$ replaced by $-s$.
\end{lemma}
\begin{proof}
Write $v_c=p_c/\epsilon_c$, $g_c=g(q_c)/\epsilon_c$, and
$\bar g(Q)=g(q_c+\epsilon_cQ)/\epsilon_c$, so that
$\norm{v_c}^2+\norm{g_c}^2=1$.

\step{1. Bound the complex gradient on the position ball.}
For $w=u+iv$, \autoref{lem:complex-multilinear} bounds the $j$th
derivative on $j$ copies of $w$ by $\norm{D^jg(a)}_{\rm op}(\norm u+\norm v)^j$.
Since $\norm u+\norm v\le\sqrt2\norm w$, the Taylor series in
\autoref{prop:factorial-analytic} converges on $\norm w<\rho/\sqrt2$.
This ball contains the closed ball of radius $\epsilon_cR_q$, since
$\epsilon_cR_q\le3\sqrt5\,\sigma/10<\rho/\sqrt2$.

For $Q=Q_1+iQ_2$, expand at the real point
$a=q_c+\epsilon_cQ_1$. The extensions centered at $q_c$ and $a$
agree on their overlap: that overlap is convex, contains a real
open set, and both extensions equal $g$ there. The real gradient
change and the linear imaginary term satisfy
\begin{equation*}
 \norm{\epsilon_c^{-1}(g(a)-g(q_c))
       +i\nabla^2U(a)Q_2}^2
 \le\norm{Q_1}^2+\norm{Q_2}^2.
\end{equation*}
For higher terms, the even powers of $iQ_2$ are real and the odd
powers are purely imaginary. With $z_*=3\sqrt5/10$, the factorial
bounds therefore give
\begin{equation*}
 \norm{\bar g(Q)-g_c}
 \le\left(1+\sqrt{E_*^2+O_*^2}\right)\norm Q
 \le\frac{42}{5}\norm Q,
\end{equation*}
where
\begin{equation*}
 E_*:=\sum_{j\ge2,\ j\text{ even}}(j+1)z_*^{j-1}
      =\frac{3z_*-z_*^3}{(1-z_*^2)^2},\quad
 O_*:=\sum_{j\ge3,\ j\text{ odd}}(j+1)z_*^{j-1}
      =\frac{4z_*^2-2z_*^4}{(1-z_*^2)^2}.
\end{equation*}
Here $1+\sqrt{E_*^2+O_*^2}<8.297<42/5$.

\step{2. Keep every drift inside the position ball.}
While preceding positions lie in the ball, the momentum used in
the $i$th drift has changed from its initial value by at most
$(i-1/2)|s|(\norm{g_c}+(42/5)R_q)$.
Summing the drifts and using $m|s|\le\tau$ bounds every new
position norm by
\begin{equation*}
 R_z+\tau\left(R_p+R_z+\sqrt{1+\tau^2/4}\right)
       +\frac{\tau^2}{2}\frac{42R_q}{5}
 <0.296\sigma<R_q.
\end{equation*}
Here $\norm{v_c}+(\tau/2)\norm{g_c}\le\sqrt{1+\tau^2/4}$.
The initial position is inside the ball, so induction verifies
the premise at every stage. All compositions are consequently
holomorphic in $s$ on the stated disk.

\step{3. Bound the endpoint displacement.}
After division by $m|s|$, the momentum and position displacements
are bounded respectively by
$\norm{g_c}+(42/5)R_q$ and
$\norm{v_c}+R_p+R_z+\tau(1+(42/5)R_q)/2$.
Their combined Euclidean norm is at most
\begin{equation*}
 1+\sqrt{\left(\frac{42R_q}{5}\right)^2+
 \left(R_p+R_z+\frac\tau2\left(1+\frac{42R_q}{5}\right)\right)^2}
 <3.568<\frac{18}{5}.
\end{equation*}
This proves \eqref{eq:local-displacement}; only $|s|$ was used.
\end{proof}

\subsection{Step 4: Coefficient bounds from centered interpolation}

The recursion in \autoref{prop:finite-matching} uses finite sums,
products, and derivatives of the numerical map and vector field.
It therefore defines holomorphic coefficients on the complex
domains above, agreeing with the global real coefficients.
The following estimate uses the symmetry
$\bar\Phi_s^{-1}=\bar\Phi_{-s}$ to include both signs of the step.

\begin{lemma}[Bounds for the finite modified field]
\label{lem:finite-field}
Use the constants and domains of \autoref{lem:analytic-chart}, and set
\begin{equation}\label{eq:interpolation-coefficient-constants}
 a=\frac{54}{5},\quad b=\frac1{3\tau},\quad
 d_a=\frac1{eb}=\frac{57\sigma}{100e}.
\end{equation}
For every odd $j\ge3$ and every $(P,Q)$ with $\norm{(P-P_*,Q)}<R_z$
for some $P_*$ satisfying $\norm{P_*}\le R_p$,
\begin{equation}\label{eq:scaled-coefficient-bound}
 \norm{\bar X_j}\le a(bj)^{j-1}.
\end{equation}
The even coefficients vanish. If $0<h\le d_a/24$ and
$N=\lfloor d_a/h\rfloor$, then
\begin{equation}\label{eq:finite-field-bounds}
 \norm{\bar F_{N,h}-\bar X-h^2\bar X_3}
 \le1161a(bh)^4<\frac7{10000}.
\end{equation}
\end{lemma}
\begin{proof}
\step{1. Express one coefficient using integer iterates.}
Fix an odd $j\ge3$, let $n=j-1$, and put $K=(j+1)/2$.
The derivative at zero of the polynomial interpolating a function
at the nodes $-K,\ldots,K$ is
\begin{equation*}
 \sum_{m=1}^K\frac{(-1)^{m-1}p_m}{m}
                 \bigl(f(m)-f(-m)\bigr),\quad
 p_m:=\frac{(K!)^2}{(K-m)!(K+m)!}.
\end{equation*}
Differentiating the Lagrange basis polynomials gives these weights,
and the formula is exact on polynomials of degree at most $2K$.
\citet{gelfreich-vieiro} use the same weights
on forward and backward iterates to construct an interpolating vector
field. Here we use them to bound the modified Verlet coefficients in
the rescaled chart, uniformly in the dimension.
Expand the time-$t$ flow of $\bar F_{2K,s}$ from $Y$ through order $2K$
and set $t=ws$. Each power $t^r$ contributes $w^rs^r$, so the coefficient
of $s^l$ is a polynomial in $w$ of degree at most $l$. For $l\le2K$,
interpolation differentiates this polynomial exactly. The flow derivative at
$w=0$ is $s\bar F_{2K,s}(Y)$. At integer $w=m$, repeated finite flow matching
identifies the flow with $\bar\Phi_s^m(Y)$ through order $2K$, using symmetry for $m<0$. Consequently,
\begin{equation}\label{eq:centered-interpolation-identity}
 s\bar F_{2K,s}(Y)
 =\sum_{m=1}^K\frac{(-1)^{m-1}p_m}{m}
  \bigl(\bar\Phi_s^m(Y)-\bar\Phi_{-s}^m(Y)\bigr)
  +O(s^{2K+1}).
\end{equation}
This identity is needed only for finitely many Taylor coefficients.
It makes no convergence assertion about an infinite modified field.

By \autoref{lem:analytic-chart}, each displacement divided by $s$
is holomorphic on $|s|<\tau/m$ and has norm at most $(18/5)m$.
Cauchy's coefficient bound in \eqref{eq:centered-interpolation-identity}
therefore gives
\begin{equation*}
 \norm{\bar X_j}
 \le\frac{36}{5}\tau^{-n}\sum_{m=1}^Kp_m m^n.
\end{equation*}
Thus \eqref{eq:scaled-coefficient-bound} follows from
\begin{equation}\label{eq:centered-weight-bound}
 2\sum_{m=1}^Kp_m\left(\frac{3m}{j}\right)^n\le3.
\end{equation}

\step{2. Bound the interpolation weights.}
For $j=3,5,7,9,11,13$, direct substitution bounds the left-hand
side of \eqref{eq:centered-weight-bound} by
$2.667,2.489,2.085,1.660,1.283,0.973$, respectively.
For $n\ge14$, let $S$ be the sum of $2K=n+2$ independent signs,
each taking $-1$ and $1$ with equal probability.
Then $p_m=\Pr(S=2m)/\Pr(S=0)$.
The central-binomial recurrence gives
$\Pr(S=0)^{-1}\le2\sqrt K$ by induction.
For $y\ge0$ and $\lambda>0$,
$y^n\le(n/(e\lambda))^n e^{\lambda y}$.
Applying this with $y=|S|/2$, using symmetry, and choosing
$\lambda=12/5$ bounds the left-hand side by
\begin{equation*}
 4\sqrt{\frac{n+2}{2}}\cosh(6/5)^2
 \left(\frac{3\cosh(6/5)}{(12/5)e}\right)^n.
\end{equation*}
The base in parentheses is less than $0.833$.
The expression is less than $2.855$ at $n=14$ and decreases
thereafter, proving \eqref{eq:centered-weight-bound}.

\step{3. Sum the correction after the first nonzero term.}
Symmetry gives $\bar X_j=0$ for even $j$.
For the chosen truncation, $N\ge24$ and $bhN\le1/e$.
Hence
\begin{equation*}
\begin{aligned}
 \norm{\bar F_{N,h}-\bar X-h^2\bar X_3}
 &\le a(bh)^4\sum_{j\ge5,\ j\text{ odd}}j^4e^{-(j-5)}\\
 &\le a(bh)^4\sum_{k\ge0}\frac{(5+2k)^4}{7^k}
 <1161a(bh)^4\\
 &\le\frac{1161a}{(24e)^4}<\frac7{10000}.
\end{aligned}
\end{equation*}
We used $e^2>7$; the rational series is less than $1160.402$.
\end{proof}

\subsection{Step 5: Relative shape bounds and exponentially small energy change}
\label{sec:relative}

The same globally normalized finite Hamiltonian will be used at
every state. Finite flow matching makes its one-step change vanish to
high order at zero. A bound on a larger complex disk then gives an
exponentially small error at $h$. Finally, the coefficient bounds
control the value and momentum Hessian of the modified energy.

\begin{lemma}[The change of the finite modified energy]
\label{lem:finite-energy-defect}
Under the assumptions of \autoref{thm:verlet}, let
$d_a=57\sigma/(100e)$, $0<h\le d_a/24$, and
$N=\lfloor d_a/h\rfloor$.
Then, for every state $z$ with $H(z)\le5/2$,
\begin{equation}\label{eq:finite-energy-defect}
 |\widetilde H_{N,h}(\Phi_h(z))-\widetilde H_{N,h}(z)|
 \le100e h e^{-d_a/h}H(z).
\end{equation}
The truncation index and the global Hamiltonian are the same at
every state.
\end{lemma}
\begin{proof}
If $H(z)=0$, then $p=0$ and $g(q)=0$, so every Verlet stage
leaves $z$ unchanged. Otherwise center the chart at $z$ and
write $Y_s=\bar\Phi_s(0)$.
The numbers $h,N,z,\epsilon_c$ remain fixed; only $s$ varies.

\step{1. Locate the complex one-step endpoint.}
For $|s|\le eh\le3\tau/24$, the first kick and drift give
\begin{equation*}
 \norm{Q^+}\le|s|\sqrt{1+|s|^2/4}<0.025\sigma.
\end{equation*}
On this smaller position ball, the even/odd Taylor sums in
\autoref{lem:analytic-chart} yield
$\norm{\bar g(Q)-g_c}\le(6/5)\norm Q$.
Subtracting $s(-g_c,v_c)$ from the full endpoint gives
\begin{equation*}
 \norm{Y_s-s(-g_c,v_c)}
 \le\frac{|s|^2}{2}
       \sqrt{1+(6/5)^2(1+|s|^2/4)}.
\end{equation*}
Since $\norm{(-g_c,v_c)}=1$, it follows that
$\norm{Y_s}\le1.03|s|<R_z$.
The entire segment from $0$ to $Y_s$ lies in this ball.

\step{2. Bound the holomorphic energy change.}
On this segment, the original rescaled field has norm less than
$18/5$, by the displacement bound as $s\to0$.
The coefficient estimate and $b|s|N\le1$ imply
\begin{equation*}
 \norm{\bar F_{N,s}}
 \le\frac{18}{5}+\frac{54}{5}
              \sum_{j=3}^N\left(\frac jN\right)^{j-1}
 \le\frac{18}{5}+\frac{54}{5}
       \left(\frac12+\frac1{1-e^{-1/3}}\right)<48.
\end{equation*}
For the sum, terms with $j\le N/2$ are bounded by $2^{1-j}$;
for $j>N/2$, use $(j/N)^{j-1}\le e^{-(N-j)/3}$.
The finite Hamiltonian difference from the chart center has the
holomorphic extension
\begin{equation*}
 \epsilon_c^2\int_0^1
       \bigl(J\bar F_{N,s}(\lambda Y)\bigr)^\top Yd\lambda.
\end{equation*}
Indeed, its integrand is holomorphic jointly in $(s,Y)$, and on
real arguments the fundamental theorem of calculus and
\eqref{eq:rescaled-gradient} identify it with
$\widetilde H_{N,s}(A_c(Y))-\widetilde H_{N,s}(z_c)$.
Integration along the complex segment therefore gives
\begin{equation*}
 |\widetilde H_{N,s}(\Phi_s(z))-\widetilde H_{N,s}(z)|
 \le48(1.03)\epsilon_c^2|s|
 \le100H(z)|s|.
\end{equation*}

\step{3. Use finite flow matching to extract the exponential factor.}
For fixed $N$, let
\begin{equation*}
 D_N(s):=\widetilde H_{N,s}(\Phi_s(z))-\widetilde H_{N,s}(z).
\end{equation*}
This function is holomorphic for $|s|\le eh$ and slightly beyond.
For real $s$ sufficiently close to zero,
\autoref{prop:finite-matching} gives an endpoint error
$O(s^{N+1})$ relative to the time-$s$ modified flow. The latter
conserves $\widetilde H_{N,s}$, so $D_N(s)=O(s^{N+1})$.
Its Taylor coefficients through order $N$ therefore vanish.
Apply the maximum modulus principle to $D_N(s)/s^{N+1}$,
removing the singularity at zero. The preceding boundary bound
on $|s|=eh$ yields
\begin{equation*}
 |D_N(h)|\le100h e^{-N}H(z)
 \le100e h e^{-d_a/h}H(z),
\end{equation*}
because $N=\lfloor d_a/h\rfloor\ge d_a/h-1$.
This proves \eqref{eq:finite-energy-defect}.
\end{proof}

\begin{proof}[Proof of \autoref{thm:verlet}]
Choose $d_a,h,N$ as in \autoref{lem:finite-energy-defect} and set
\begin{equation}\label{eq:chosen-modified-energy}
 H_h^\sharp:=\widetilde H_{N,h}.
\end{equation}
It is a globally defined smooth function, is even in $p$, and
vanishes at zero by \autoref{lem:Verlet-structure}.
Write
$R_h:=H_h^\sharp-H-h^2H_3$, with $H_3$ from
\eqref{eq:first-modified-correction}.

\step{1. Control the remainder gradient and momentum Hessian.}
At every center with $0<H(z_c)\le5/2$,
\eqref{eq:rescaled-gradient} and \eqref{eq:finite-field-bounds} give
\begin{equation}\label{eq:relative-gradient-Hessian}
 \norm{\nabla R_h(z_c)}
 \le\frac7{10000}\norm{\nabla H(z_c)},\quad
 \norm{\nabla^2_{pp}R_h(z_c)}_{\rm op}
 \le\frac{7}{10000R_p}.
\end{equation}
For the second bound, apply the one-variable Cauchy estimate
to the vector field remainder at $(P,Q)=(\zeta v,0)$,
$\norm v=1$, on $|\zeta|<R_p$.
The first bound in \eqref{eq:finite-field-bounds} holds at every
such complex momentum. Differentiating the physical gradient
contributes a factor $\epsilon_c$ and differentiating the chart
contributes its inverse, so these factors cancel.
Restricting to the momentum block gives the displayed bound.
Both comparisons extend to $z_c=0$ by continuity.

\step{2. Convert the gradient bound into a value bound.}
Starting from a state with $H(z)\le5/2$, follow
$\dot z=-\nabla H(z)$.
The global Hessian bound gives existence for all positive times;
strong convexity gives $z(t)\to0$.
Along this flow, $H$ decreases and
$dH(z(t))/dt=-\norm{\nabla H(z(t))}^2$.
Since $R_h(0)=0$, integration of
\eqref{eq:relative-gradient-Hessian} therefore gives
\begin{equation}\label{eq:relative-value-bound}
 |R_h(z)|
 \le\frac7{10000}\int_0^\infty\norm{\nabla H(z(t))}^2dt
 =\frac7{10000}H(z).
\end{equation}

\step{3. Add the first correction and the one-step defect.}
The explicit formula for $H_3$, together with
$0\preceq\nabla^2U\preceq I$ and $\norm{g}^2\le2U$, gives
$|H_3|\le H/6$ and
$\norm{\nabla^2_{pp}H_3}_{\rm op}\le1/6$.
Since $h\le57/(2400e)<0.009$ and $R_p=1/8$,
\begin{equation*}
 \frac{h^2}{6}+\frac7{10000}<\frac1{1250},\quad
 \frac{h^2}{6}+\frac7{10000R_p}<\frac3{500}.
\end{equation*}
These are precisely the shape bounds in
\eqref{eq:relative-properties} on $H\le5/2$.
Finally, \autoref{lem:finite-energy-defect} proves
\eqref{eq:relative-error}.
All constants and the truncation depend only on $h,\rho$;
the estimates are uniform in the center, dimension, and condition number.
\end{proof}

\section{Conclusion}\label{sec:conclusion}
Consider HB on smooth strongly convex objectives, with $x_{-1}=x_0$ and a prescribed upper bound $F(x_0)=f(x_0)-f(x_\star)\le B$.
For each $\kappa=L/\mu$, we use $B$ and the derivative bounds to choose the momentum and learning rate once for all allowed objectives and starting points.
With a Lipschitz Hessian, HB halves $F(x_0)$ within $O(\kappa^{3/4})$ iterations.
Under uniform factorial bounds on higher derivatives, $O(\sqrt\kappa(1+\log\kappa))$ iterations suffice.
In both cases we hold $L$, $B$, and the derivative bounds fixed as $\kappa$ grows, so the starting region need not shrink.

Both rates follow by bounding the change in modified energy over one Verlet step relative to the energy at the beginning of that step.
This gives a Lyapunov function that decreases at every HB iteration and keeps all iterates and intermediate Verlet positions in the region where the bound holds.
At fixed normalized analytic radius, suppose the momentum and learning rate are fixed and HB converges throughout the class.
In the worst case, HB needs $\Omega(\sqrt\kappa\log\kappa)$ iterations to reach $F(x_k)\le F(x_0)/2$ for the first time (\autoref{thm:analytic-lower-bound}).
Our analysis leaves open whether the exponent $3/4$ can be improved for objectives with a Lipschitz Hessian.

\section*{Acknowledgments}
\addcontentsline{toc}{section}{Acknowledgments}
The author is supported by the Hector Foundation. The author thanks Christian Lubich for many discussions (started in 2018) on geometric numerical integration and modified Hamiltonians, most recently on October~30, 2026. The author also thanks Giancarlo Benettin for the discussions around Hamiltonian dynamics and symplectic methods during summer 2020. Finally, the author would like to Boris Polyak himself: though I never had the opportunity to meet him in person, he inspiredy many of my calculations. I sent him on September 15th, 2020, a preliminary version of my modified energy argument then published in~\citet{orvieto}. He replied ``\textit{[...] your version of Lyapunov function looks attractive. Hope you’ll be able to extend the results for non quadratic case}''. I will forever wonder what he thinks of this paper!

\pdfbookmark[1]{References}{references}
\bibliographystyle{plainnat}
\bibliography{references}

\clearpage
\appendix
\pdfbookmark[1]{Appendix}{appendix-title}
{\centering\huge Appendix\par}

\section*{Appendix guide}
\phantomsection
\addcontentsline{toc}{section}{Appendix guide}
The supporting arguments are grouped by their role in the main text.
Each group can be read with the corresponding theorem or construction.

\begin{center}
\begin{tabular}{@{}p{0.17\textwidth}p{0.76\textwidth}@{}}
\toprule
Location & Contents and main-text connection \\
\midrule
Appendix~\ref{app:transfer} & Full Lyapunov calculation for
\autoref{thm:transfer}, followed by its additional consequences. \\[0.3em]
Appendix~\ref{app:bea} & Finite modified equations and global modified
Hamiltonians used in \autoref{sec:construction}. \\[0.3em]
Appendix~\ref{app:complex-multilinear} & Complex multilinear extensions
and norm bounds used in \autoref{prop:factorial-analytic}. \\[0.3em]
Appendix~\ref{app:explicit-upper} & Quantitative Lyapunov estimates,
the two candidate steps, and the optional third fixed pair. \\[0.3em]
Appendix~\ref{app:analytic-lower-bound} & Matching lower bound for
stationary heavy-ball with equal initial points. \\
\bottomrule
\end{tabular}
\end{center}

\section{Proof and consequences of the convergence theorem}\label{app:transfer}

We give the complete proof of \autoref{thm:transfer}.
\autoref{app:transfer-estimates} introduces the auxiliary velocity
coordinates and establishes the one-step estimates.
\autoref{app:transfer-proof} combines them into the Lyapunov argument
and proves that the energy bounds hold at every iteration.
\autoref{app:transfer-consequences} records the algebraic-error
and ordinary heavy-ball consequences.

\subsection{Velocity coordinates and one-step estimates}\label{app:transfer-estimates}

\paragraph{Coordinates for the Lyapunov calculation.}
Fix the step and damping parameters of \autoref{thm:transfer}. Define
\begin{equation}\label{eq:hb-velocity-momentum}
 r(p,q):=\frac p{\sqrt\beta}+\frac h2\nabla U(q),\quad
 r_k:=r(p_k,q_k).
\end{equation}
The final line of \eqref{eq:hb-expanded-map} gives $r_{k+1}=w_k$.
Substituting $p_k=\sqrt\beta(r_k-h\nabla U(q_k)/2)$ into its first
line therefore yields
\begin{equation}\label{eq:hb-velocity-recurrence}
 r_{k+1}=\beta r_k-\frac{h(1+\beta)}2\nabla U(q_k),\quad
 q_{k+1}=q_k+hr_{k+1}.
\end{equation}
With \eqref{eq:hb-initial-momentum}, we have $r_0=0$. Thus, on
setting $q_{-1}:=q_0$, the drift identity also gives
\begin{equation}\label{eq:hb-backward-velocity}
 r_k=\frac{q_k-q_{k-1}}h,\quad k\ge0.
\end{equation}

\begin{lemma}[Parameter inequalities and bounds on the energy]\label{lem:hb-basic}\label{lem:hb-stages}
For $\kappa\ge1$ and $0<h\le1/4$, set
$t:=h/\sqrt\kappa$, $\beta:=e^{-t}$, and $\delta:=1-\beta$.
Then
\begin{equation}\label{eq:hb-parameter-bounds}
 \beta\ge\frac34,\quad
 \frac78t\le\delta\le t,\quad
 2\sqrt\beta\le1+\beta,\quad
 \frac{\delta^2}{t^2(1+\beta)}\le\frac12.
\end{equation}
Let $U$ satisfy the assumptions of \autoref{lem:stage}.
If an undamped or damped Verlet step starts from $H(p,q)\le5/2$,
then $H<8$ at the new iterate and throughout all intermediate
momentum and position updates.
\end{lemma}
\begin{proof}
Since $0<t\le1/4$, the inequalities $e^{-s}\ge1-s$ and
$\delta=\int_0^t e^{-s}ds$ give
$\beta\ge3/4$ and $t-t^2/2\le\delta\le t$.
By convexity, the graph of $e^{-s}$ on $[0,t]$ lies below the line
joining $(0,1)$ and $(t,\beta)$. Integrating gives
$\delta\le t(1+\beta)/2$. Multiplying this inequality by
$\delta\le t$ proves the last bound in \eqref{eq:hb-parameter-bounds}.
The inequality $2\sqrt\beta\le1+\beta$ follows from
$1+\beta-2\sqrt\beta=(1-\sqrt\beta)^2\ge0$.

Finally, multiplying the momentum by $\sqrt\beta$ does not increase
$H$. Thus \autoref{lem:stage} also applies when damping is added,
and the energy during each update is at most
\begin{equation*}
 e^{2h}H(p,q)\le\frac52e^{1/2}<8.
\end{equation*}
In particular, every point of the position segment belongs to
$\{U<8\}$.
\end{proof}

\begin{lemma}[The decrease caused by one damping update]\label{lem:transfer-damping}
Let $0<\beta\le1$ and set $\delta:=1-\beta$.
Suppose $E_h$ satisfies the regularity assumptions
of \autoref{thm:transfer} and \eqref{eq:transfer-shape}.
If $H(p,q)<8$, then
\begin{equation}\label{eq:hb-dissipation}
 E_h(\sqrt\beta p,q)-E_h(p,q)
 \le-\frac{7\delta}{16}\norm p^2.
\end{equation}
\end{lemma}
\begin{proof}
Every pair $(up,q)$ with $0\le u\le1$ has Hamiltonian at most
$H(p,q)<8$, so the momentum-Hessian bound applies on the entire
segment. Differentiating the identity $E_h(-p,q)=E_h(p,q)$
with respect to $p$ at $p=0$ gives
$-\nabla_pE_h(0,q)=\nabla_pE_h(0,q)$, hence
$\nabla_pE_h(0,q)=0$. For $0\le s\le1$, the fundamental theorem
of calculus gives
\begin{equation*}
 \nabla_pE_h(sp,q)^\top p
 =\int_0^s p^\top\nabla^2_{pp}E_h(up,q)pdu
 \ge\frac78s\norm p^2.
\end{equation*}
Integrating from $\sqrt\beta$ to $1$, we obtain
\begin{equation*}
\begin{aligned}
 E_h(\sqrt\beta p,q)-E_h(p,q)
 &=-\int_{\sqrt\beta}^1\nabla_pE_h(sp,q)^\top pds\\
 &\le-\frac7{16}(1-\beta)\norm p^2.
\end{aligned}
\end{equation*}
\end{proof}

\paragraph{Which variable should enter the cross term?}
The damping estimate supplies a negative multiple of $\norm p^2$.
We also need a negative multiple of
$q^\top\nabla U(q)\ge U(q)$. To obtain it, we use the recurrence
\eqref{eq:hb-velocity-recurrence} in the coordinates defined in
\eqref{eq:hb-velocity-momentum}. By \eqref{eq:hb-backward-velocity},
$r_k$ is the previous displacement divided by $h$.

The first equality in \eqref{eq:hb-velocity-recurrence} contains
$-\nabla U(q_k)$. This suggests computing the change of
$q_k^\top r_k$: it produces the desired term
$-q_k^\top\nabla U(q_k)$. It also produces an unwanted term with
$q_k^\top r_{k+1}$. The change of $\norm{q_k}^2$ will cancel that
term. The following proof determines the two coefficients and
then chooses their common scale.

\begin{lemma}[Construction and change of the cross term]\label{lem:hb-cross}
Let $U\in C^2(\R^d)$ attain its minimum $U(0)=0$ and satisfy
$\kappa^{-1}I\preceq\nabla^2U\preceq I$ everywhere.
Use the parameters of \autoref{lem:hb-basic} and define
\begin{equation}\label{eq:hb-cross-function}
 C(q,r):=\frac{\delta}{4h^2(1+\beta)}
       \bigl(2h\beta q^\top r+\delta\norm q^2\bigr).
\end{equation}
Then, along \eqref{eq:hb-velocity-recurrence},
\begin{equation}\label{eq:hb-cross-identity}
 C(q_{k+1},r_{k+1})-C(q_k,r_k)=\frac\delta4
 \left(\norm{r_{k+1}}^2-q_k^\top\nabla U(q_k)\right).
\end{equation}
Moreover, for a damped Verlet step starting from $(p_k,q_k)$,
\begin{equation}\label{eq:hb-cross-bound}
 C(q_{k+1},r_{k+1})-C(q_k,r_k)
 \le\frac\delta3\norm{p_k}^2-\frac{7\delta}{32}U(q_k).
\end{equation}
\end{lemma}
\begin{proof}
We proceed in a series of steps.\par
\step{1. Obtain the term involving the gradient.}
Solve the first equation of \eqref{eq:hb-velocity-recurrence} for
$r_k$:
\begin{equation*}
 r_k=\frac1\beta r_{k+1}
       +\frac{h(1+\beta)}{2\beta}\nabla U(q_k).
\end{equation*}
Using $q_{k+1}=q_k+hr_{k+1}$, we obtain
\begin{equation*}
\begin{aligned}
 q_{k+1}^\top r_{k+1}-q_k^\top r_k
 &=-\frac\delta\beta q_k^\top r_{k+1}+h\norm{r_{k+1}}^2\\
 &\quad-\frac{h(1+\beta)}{2\beta}q_k^\top\nabla U(q_k).
\end{aligned}
\end{equation*}
The last term has the desired sign. The first term has no fixed
sign and must be canceled.

\step{2. Cancel the unwanted term and determine the scale.}
The position update also gives
\begin{equation*}
 \norm{q_{k+1}}^2-\norm{q_k}^2
 =2hq_k^\top r_{k+1}+h^2\norm{r_{k+1}}^2.
\end{equation*}
To cancel $-\delta q_k^\top r_{k+1}/\beta$ from Step~1, we
must add $\delta/(2h\beta)$ times this identity. Thus
\begin{equation*}
\begin{aligned}
 &\left(q_{k+1}^\top r_{k+1}
          +\frac\delta{2h\beta}\norm{q_{k+1}}^2\right)
 -\left(q_k^\top r_k+\frac\delta{2h\beta}\norm{q_k}^2\right)\\
 &=\frac{h(1+\beta)}{2\beta}
       \left(\norm{r_{k+1}}^2-q_k^\top\nabla U(q_k)\right).
\end{aligned}
\end{equation*}
Here $h+\delta h/(2\beta)=h(1+\beta)/(2\beta)$.
This determines the relative coefficients of $q^\top r$ and
$\norm q^2$. Their common scale is still free.
We choose it so that the coefficient on the right is $\delta/4$:
multiply both sides by $\delta\beta/[2h(1+\beta)]$.
The expression on the left is then the change of
\begin{equation*}
 \frac{\delta\beta}{2h(1+\beta)}
       \left(q^\top r+\frac\delta{2h\beta}\norm q^2\right)
 =C(q,r).
\end{equation*}
This proves \eqref{eq:hb-cross-identity}. The next step explains
why $\delta/4$ is a suitable scale.

\step{3. Leave enough decrease in the kinetic energy.}
For damped Verlet,
$r_{k+1}=\sqrt\beta p_k-h\nabla U(q_k)/2$.
Young's inequality gives
\begin{equation*}
 h\sqrt\beta|p_k^\top\nabla U(q_k)|
 \le\frac\beta3\norm{p_k}^2
       +\frac{3h^2}{4}\norm{\nabla U(q_k)}^2.
\end{equation*}
Expanding the square and substituting this estimate,
\begin{equation*}
\begin{aligned}
 \norm{r_{k+1}}^2
 &=\beta\norm{p_k}^2-h\sqrt\beta p_k^\top\nabla U(q_k)
   +\frac{h^2}{4}\norm{\nabla U(q_k)}^2\\
 &\le\frac43\beta\norm{p_k}^2+h^2\norm{\nabla U(q_k)}^2
 \le\frac43\norm{p_k}^2+2h^2U(q_k).
\end{aligned}
\end{equation*}
Use this and $q_k^\top\nabla U(q_k)\ge U(q_k)$ in
\eqref{eq:hb-cross-identity}. Since $h\le1/4$,
\begin{equation*}
\begin{aligned}
 C(q_{k+1},r_{k+1})-C(q_k,r_k)
 &\le\frac\delta3\norm{p_k}^2
              -\frac\delta4(1-2h^2)U(q_k)\\
 &\le\frac\delta3\norm{p_k}^2-\frac{7\delta}{32}U(q_k).
\end{aligned}
\end{equation*}
The positive kinetic term has coefficient $\delta/3$, whereas
one damping update decreases $E_h$ by at least
$7\delta\norm{p_k}^2/16$, by \autoref{lem:transfer-damping}.
Adding these two bounds gives the coefficient
$\delta/3-7\delta/16=-5\delta/48<0$ for $\norm{p_k}^2$.
Thus the sum of the cross-term and damping estimates has negative
coefficients for both $\norm{p_k}^2$ and $U(q_k)$.
\end{proof}

\subsection{Lyapunov function and full convergence proof}\label{app:transfer-proof}

\begin{proof}[Proof of \autoref{thm:transfer}]
We proceed in a series of steps.\par
\step{1. Define the Lyapunov function and bound its value.}
Write $t:=h/\sqrt\kappa$ and $\delta:=1-\beta$, as in
\autoref{lem:hb-basic}. Using \eqref{eq:hb-cross-function}, write the Lyapunov function
from \eqref{eq:transfer-main-lyapunov} as
\begin{equation}\label{eq:hb-lyapunov}
 V(p,q):=E_h(p,q)+C(q,r(p,q)),\quad
 V_k:=V(p_k,q_k).
\end{equation}
The coordinate $r(p,q)$ is defined in \eqref{eq:hb-velocity-momentum}.
Along the iterates, $V_k=E_h(p_k,q_k)+C(q_k,r_k)$.
We can therefore use \autoref{lem:hb-cross} to bound the change
of the second term, while the assumptions on $E_h$ apply at
$(p_k,q_k)$.

The cross term can have either sign. We therefore bound it before
computing the change of $V$. For the following comparisons, write
$r=r(p,q)$ and substitute \eqref{eq:hb-velocity-momentum} into $C(q,r)$:
\begin{equation}\label{eq:elem-cross-expansion}
\begin{aligned}
 C(q,r)={}&\frac{\delta\sqrt\beta}{2h(1+\beta)}q^\top p
 +\frac{\delta\beta}{4(1+\beta)}q^\top\nabla U(q)\\
 &+\frac{\delta^2}{4h^2(1+\beta)}\norm q^2.
\end{aligned}
\end{equation}
For a lower bound, complete the first and third terms into a square:
\begin{equation}\label{eq:cross-square}
\begin{aligned}
 C(q,r)
 &=\frac{\norm{\delta q+h\sqrt\beta p}^2-h^2\beta\norm p^2}
 {4h^2(1+\beta)}
 +\frac{\delta\beta}{4(1+\beta)}q^\top\nabla U(q)\\
 &\ge-\frac{\beta}{4(1+\beta)}\norm p^2
 \ge-\frac18\norm p^2.
\end{aligned}
\end{equation}
The omitted terms are nonnegative because
$q^\top\nabla U(q)\ge U(q)\ge0$.
For the upper bound, \eqref{eq:hb-basic} gives
\begin{equation*}
\begin{aligned}
 \frac{\norm q\norm p}{\sqrt\kappa}
 &\le\frac{\norm q^2}{2\kappa}+\frac12\norm p^2\le H(p,q),\\
 \norm q\norm{\nabla U(q)}&\le2\sqrt\kappa U(q),\quad
 \norm q^2\le2\kappa U(q).
\end{aligned}
\end{equation*}
Consequently, the three terms of \eqref{eq:elem-cross-expansion}
satisfy
\begin{equation*}
\begin{aligned}
 \left|\frac{\delta\sqrt\beta}{2h(1+\beta)}q^\top p\right|
 &\le\frac{\norm q\norm p}{4\sqrt\kappa}\le\frac14H(p,q),\\
 0\le\frac{\delta\beta}{4(1+\beta)}q^\top\nabla U(q)
 &\le\frac{\delta\sqrt\kappa}{4}U(q)\le\frac h4U(q),\\
 0\le\frac{\delta^2}{4h^2(1+\beta)}\norm q^2
 &\le\frac{\delta^2}{2t^2(1+\beta)}U(q)\le\frac14U(q).
\end{aligned}
\end{equation*}
Here we used \eqref{eq:hb-parameter-bounds}, including
$\beta/(1+\beta)\le1/2$. Since $U\le H$ and $h\le1/4$, their sum is at most
$H/4+hU/4+U/4\le9H/16$. Combining this estimate and
\eqref{eq:cross-square} with \eqref{eq:transfer-shape}, whenever
$H(p,q)\le8$ we obtain
\begin{equation}\label{eq:hb-comparison}
 \frac78U(q)+\frac5{16}\norm p^2
 \le V(p,q)\le\frac{27}{16}H(p,q)\le\frac74H(p,q).
\end{equation}
In particular, $V\ge5H/8$ and $V\ge7U/8$ on this set.

\step{2. Check the initialization.}
The prescribed momentum gives $r_0=0$. Hence
\begin{equation}\label{eq:hb-initial-bounds}
\begin{aligned}
 H(p_0,q_0)
 &=U(q_0)+\frac{\beta h^2}{8}\norm{\nabla U(q_0)}^2
 \le\frac{65}{64}U(q_0)<\frac52,\\
 V_0&\le\frac98H(p_0,q_0)+C(q_0,0)\\
 &\le\left(\frac98\frac{65}{64}+\frac14\right)U(q_0)
 =\frac{713}{512}U(q_0)\le\frac75U(q_0).
\end{aligned}
\end{equation}
The estimate $C(q_0,0)\le U(q_0)/4$ is the third bound in Step~1.
The assumption \eqref{eq:transfer-shape} has been used only at
$(p_0,q_0)$, where $H(p_0,q_0)<5/2<8$.

\step{3. Prove contraction for one step.}
Write $H_k:=H(p_k,q_k)$ and suppose $H_k\le5/2$.
By \autoref{lem:hb-stages}, all intermediate states and the
endpoint of this step lie in $\{H<8\}$. Thus the damping estimate
and the comparisons in Step~1 are available throughout this step.
The first damping also gives
\begin{equation*}
 H(\sqrt\beta p_k,q_k)\le H_k\le5/2,
\end{equation*}
so \eqref{eq:transfer-error} applies at the input of the undamped
Verlet map. The undamped
part of the iteration is
\begin{equation*}
 \Phi_h(\sqrt\beta p_k,q_k)
 =\left(\frac{p_{k+1}}{\sqrt\beta},q_{k+1}\right).
\end{equation*}
By \autoref{lem:transfer-damping}, the first damping decreases
$E_h$ by at least $7\delta\norm{p_k}^2/16$. By
\eqref{eq:transfer-error}, the undamped part increases it by at
most $tH_k/32$. For the final damping, apply
\autoref{lem:transfer-damping} at the endpoint of the undamped
step. Its Hamiltonian is already below $8$, so $E_h$ cannot
increase. Adding the three changes gives
\begin{equation*}
 E_h(p_{k+1},q_{k+1})-E_h(p_k,q_k)
 \le-\frac{7\delta}{16}\norm{p_k}^2+\frac t{32}H_k.
\end{equation*}
Add the cross-term bound \eqref{eq:hb-cross-bound}, using $7/16-1/3=5/48$:
\begin{equation}\label{eq:hb-balance}
\begin{aligned}
 V_{k+1}-V_k
 &\le-\frac{5\delta}{48}\norm{p_k}^2
       -\frac{7\delta}{32}U(q_k)+\frac t{32}H_k\\
 &\le-\frac{5\delta}{24}
       \left(\frac12\norm{p_k}^2+U(q_k)\right)+\frac t{32}H_k\\
 &=-\left(\frac{5\delta}{24}-\frac t{32}\right)H_k.
\end{aligned}
\end{equation}
We used $7/32\ge5/24$. Since $\delta\ge7t/8$,
\begin{equation*}
 \frac{5\delta}{24}-\frac t{32}
 \ge\left(\frac5{24}\frac78-\frac1{32}\right)t
 =\frac{29t}{192}.
\end{equation*}
Finally, Step~1 gives $H_k\ge4V_k/7$ and $V_k\ge0$, so
\begin{equation}\label{eq:transfer-contraction}
 V_{k+1}-V_k
 \le-\frac{29t}{192}H_k
 \le-\frac{29t}{336}V_k
 \le-\frac t{12}V_k.
\end{equation}

\step{4. Restore the starting bound and repeat by induction.}
We prove simultaneously that, for every $k\ge0$,
\begin{equation}\label{eq:transfer-induction}
 H_k\le\frac52,\quad
 0\le V_k\le\left(1-\frac t{12}\right)^kV_0.
\end{equation}
Steps~1 and 2 establish this at $k=0$. Suppose it holds at
iteration $k$. By \autoref{lem:hb-stages}, every state in the
next step, including its endpoint, has $H<8$.
Thus Step~3 applies, and the lower comparison
\eqref{eq:hb-comparison} is valid at the endpoint. Together they give
\begin{equation*}
 0\le V_{k+1}\le\left(1-\frac t{12}\right)V_k
 \le\left(1-\frac t{12}\right)^{k+1}V_0\le V_0.
\end{equation*}
The same lower comparison and the initial bound now restore the
smaller sublevel:
\begin{equation}\label{eq:transfer-return}
 H_{k+1}\le\frac85V_{k+1}\le\frac85V_0
 \le\frac{56}{25}U(q_0)\le\frac{56}{25}<\frac52.
\end{equation}
This proves \eqref{eq:transfer-induction} at $k+1$.
The induction uses the decrease of $V_k$; $H_k$ and $U(q_k)$
need not be monotone.

The bound $H_k\le56U(q_0)/25$ follows from
\eqref{eq:transfer-return} for $k\ge1$ and from
\eqref{eq:hb-initial-bounds} for $k=0$.
Using $U\le8V/7$ and the geometric bound just proved, we obtain
\begin{equation*}
\begin{aligned}
 U(q_k)&\le\frac87V_k
 \le\frac87\left(1-\frac t{12}\right)^kV_0\\
 &\le\frac85\left(1-\frac t{12}\right)^kU(q_0)
 \le\frac85e^{-kh/(12\sqrt\kappa)}U(q_0).
\end{aligned}
\end{equation*}
Solving this last bound for $k$ proves
\eqref{eq:transfer-iterations}.
\end{proof}

\subsection{Consequences of the convergence theorem}\label{app:transfer-consequences}

For nonzero energy errors, the bound on the one-step change is
the only part of the argument that changes with regularity.
The following consequence makes the resulting rate explicit.
The exponent in the energy-change bound is determined by the
regularity estimate.

\begin{corollary}[An algebraic bound on the energy change]\label{cor:algebraic}
Let $U$ and $q_0$ satisfy the assumptions on the potential and
initial position in \autoref{thm:transfer}.
Suppose that, for every $0<h\le h_*$, where $0<h_*\le1/4$,
an energy $E_h$ has the regularity required there and satisfies
\eqref{eq:transfer-shape}. Assume that for some $A>0$, $r\ge1$,
\begin{equation}\label{eq:algebraic-error}
 |E_h(\Phi_h(p,q))-E_h(p,q)|\le A h^{r+1}H(p,q),
 \quad H(p,q)\le5/2.
\end{equation}
Choose
\begin{equation}\label{eq:algebraic-step}
 h:=\min\{h_*,(32A\sqrt\kappa)^{-1/r}\},\quad
 \beta:=e^{-h/\sqrt\kappa}.
\end{equation}
Then damped Verlet with $p_0=-\sqrt\beta h\nabla U(q_0)/2$
satisfies \eqref{eq:transfer-rate}. In particular, with
$c:=\min\{h_*,(32A)^{-1/r}\}/12$,
\begin{equation}\label{eq:algebraic-rate}
 U(q_k)\le\frac85
 \left(1-c\kappa^{-\frac12-\frac1{2r}}\right)^k U(q_0).
\end{equation}
\end{corollary}
\begin{proof}
The chosen step gives $Ah^r\le1/(32\sqrt\kappa)$, so
\eqref{eq:algebraic-error} implies \eqref{eq:transfer-error}.
Apply \autoref{thm:transfer}. Since $\kappa\ge1$,
\begin{equation*}
 h\ge\min\{h_*,(32A)^{-1/r}\}\kappa^{-1/(2r)}.
\end{equation*}
Insert this lower bound into \eqref{eq:transfer-rate}.
\end{proof}

\begin{corollary}[Return to ordinary heavy-ball]\label{cor:transfer-hb}
Let $f\in C^2(\R^d)$ satisfy $\mu I\preceq\nabla^2f\preceq LI$
everywhere, with $0<\mu\le L$.
Let $x_\star$ be its minimizer and set
$F(x):=f(x)-f(x_\star)$ and $\kappa:=L/\mu$.
Choose $B>0$ with $F(x_0)\le B$ and use
\eqref{eq:elem-normalization}. Suppose the normalized potential admits
an energy and a step satisfying \autoref{thm:transfer}. Then ordinary
HB initialized at $x_{-1}=x_0$, with
\begin{equation*}
 \beta:=e^{-h/\sqrt\kappa},\quad
 \alpha:=\frac{1+\beta}{2L}h^2,
\end{equation*}
satisfies
\begin{equation}\label{eq:general-hb-rate}
 F(x_k)\le\frac85\left(1-\frac{h}{12\sqrt\kappa}\right)^kF(x_0),
 \quad k\ge0.
\end{equation}
In particular, $F(x_k)\le8B/5$ for every $k$, and every intermediate
Verlet position satisfies $F<8B$. The iteration count
\eqref{eq:transfer-iterations} gives the same relative accuracy for $F$.
\end{corollary}
\begin{proof}
By \autoref{lem:hb-reduction}, the positions of damped Verlet
are exactly the normalized HB iterates, including $q_{-1}=q_0$.
Multiply \eqref{eq:transfer-rate} by $B$ and use
$F(x_k)=BU(q_k)$. Along each intermediate stage, the theorem gives
$U\le H<8$, hence $F<8B$ in the original coordinates.
\end{proof}

\section{Modified equations and global Hamiltonians}\label{app:bea}

The proofs follow the construction order in \autoref{sec:construction}:
first identify the finite modified vector fields and their smooth
remainders, then use symplecticity to construct their Hamiltonians
on all of $\R^{2d}$.

\subsection{Finite modified equations and smooth remainders}\label{app:finite-matching}

We prove \autoref{prop:finite-matching}, including the smooth remainder
needed when differentiating the matching identity with respect to the state.
For each fixed $N$, the field
$F_{N,s}=\sum_{j=1}^N s^{j-1}X_j$ is smooth jointly in $(s,z)$.
On a fixed neighborhood of a compact set, $F_{N,s}$ and $D_zF_{N,s}$
are bounded for sufficiently small $|s|$. The local existence theorem
therefore gives a common positive existence time. Smooth dependence on
parameters and initial states gives a jointly smooth flow
$\widetilde\varphi_{N,t}(z)$; overlapping local flows agree by uniqueness.
These are the standard ODE results recorded in
\citet{hairer-ode}.

\begin{proof}[Proof of \autoref{prop:finite-matching}]
\step{1. Identify the next coefficient.}
For $N=1$, consistency and the differential equation give
\begin{equation*}
 \Psi_s(z)=z+sX(z)+O(s^2),\quad
 \widetilde\varphi_{1,s}(z)=z+sX(z)+O(s^2).
\end{equation*}
Thus \eqref{eq:modified-matching} holds for $N=1$.

Assume the matching condition holds for $N=r$:
\begin{equation*}
 F_{r,s}=\sum_{j=1}^r s^{j-1}X_j,\quad
 \Psi_s-\widetilde\varphi_{r,s}=O(s^{r+1}).
\end{equation*}
The derivatives in $s$ of this difference through order $r$ vanish
at zero. Taylor's formula identifies the first unmatched coefficient:
\begin{equation*}
 \Psi_s(z)-\widetilde\varphi_{r,s}(z)
 =s^{r+1}X_{r+1}(z)+O(s^{r+2}),
\end{equation*}
where $X_{r+1}$ is given by \eqref{eq:coefficient-recursion}.
Step 3 supplies the precise remainder in
\eqref{eq:modified-leading-difference}.
The derivative defining $X_{r+1}(z)$ exists at every $z$.
On the intersection of two neighborhoods, the local flows solve the
same initial-value problem and therefore agree for sufficiently small
times. Their derivatives with respect to $s$ at zero also agree.
Thus the local formulas for $X_{r+1}$ define one $C^\infty$ field
on $\R^{2d}$.

Add this coefficient to the vector field by setting
$F_{r+1,s}:=F_{r,s}+s^rX_{r+1}$.
Step 2 will prove that the corresponding endpoint changes by
\begin{equation}\label{eq:correction-effect}
 \widetilde\varphi_{r+1,s}(z)-\widetilde\varphi_{r,s}(z)
 =s^{r+1}X_{r+1}(z)+O(s^{r+2}).
\end{equation}
If we prove this identity, the leading differences cancel:
\begin{equation*}
\begin{aligned}
 \Psi_s-\widetilde\varphi_{r+1,s}
 &=(\Psi_s-\widetilde\varphi_{r,s})-(\widetilde\varphi_{r+1,s}-\widetilde\varphi_{r,s})\\
 &=\bigl(s^{r+1}X_{r+1}+O(s^{r+2})\bigr)
   -\bigl(s^{r+1}X_{r+1}+O(s^{r+2})\bigr)\\
 &=O(s^{r+2}).
\end{aligned}
\end{equation*}
This is the required matching condition for $N=r+1$.

\step{2. Compare the original and corrected trajectories.}
Fix $r$ and an initial state $z$. For small real $s$, write
$u(t):=\widetilde\varphi_{r,t}(z)$ and
$v(t):=\widetilde\varphi_{r+1,t}(z)$.
These curves start at the same state and solve
\begin{equation*}
 \dot u=F_{r,s}(u),\quad
 \dot v=F_{r,s}(v)+s^rX_{r+1}(v),\quad u(0)=v(0)=z.
\end{equation*}
Their values at $t=s$ are $\widetilde\varphi_{r,s}(z)$ and
$\widetilde\varphi_{r+1,s}(z)$. We will estimate their difference.

For initial states in a fixed compact set, local existence and joint
continuity put these trajectories in one fixed closed ball for small $|s|,|t|$.
On that ball, choose $C\ge1$ bounding the norms of
$F_{r+1,s}$, $X_{r+1}$, $DF_{r,s}$, and $DX_{r+1}$ for small $|s|$.
The constant may depend on $r$ and the compact set.
The derivative bounds give Lipschitz bounds on this ball.
Subtracting the integral forms of the two equations gives
\begin{equation*}
\begin{aligned}
 v(t)-u(t)
 &=\int_0^t\bigl(F_{r,s}(v(\tau))-F_{r,s}(u(\tau))\bigr)d\tau\\
 &\quad+s^r\int_0^tX_{r+1}(v(\tau))d\tau.
\end{aligned}
\end{equation*}
Set $E_s:=\sup_{|t|\le|s|}\norm{v(t)-u(t)}$.
Taking norms in this identity gives
$E_s\le C|s|E_s+C|s|^{r+1}$.
For $C|s|\le1/2$, it follows that $E_s\le2C|s|^{r+1}$.
Also, integrating the equation for $v$ gives
$\norm{v(t)-z}\le C|t|$.

Now evaluate the integral identity at $t=s$.
Its first integral has norm at most $C|s|E_s$.
In the second term, replacing $X_{r+1}(v(\tau))$ by $X_{r+1}(z)$
leaves an error bounded by
\begin{equation*}
 |s|^r C\int_0^{|s|}C\tau d\tau\le C^2|s|^{r+2}.
\end{equation*}
The constant part integrates to $s^{r+1}X_{r+1}(z)$.
Therefore
\begin{equation*}
 \norm{v(s)-u(s)-s^{r+1}X_{r+1}(z)}
 \le C|s|E_s+C^2|s|^{r+2}\le3C^2|s|^{r+2}.
\end{equation*}
This proves \eqref{eq:correction-effect} for positive and negative $s$,
uniformly on each fixed compact set of initial states.
Combining this with \eqref{eq:modified-leading-difference} gives
$\Psi_s-\widetilde\varphi_{r+1,s}=O(s^{r+2})$ and completes the induction.
To prove uniqueness, let $\widehat X_{r+1}:\R^{2d}\to\R^{2d}$
be another $C^\infty$ field, with $X_1,\ldots,X_r$ fixed, and let
$\widehat\varphi_{r+1,t}$ denote the flow of
$F_{r,s}+s^r\widehat X_{r+1}$. The trajectory comparison just proved
applies to this field and gives
\begin{equation*}
 \Psi_s(z)-\widehat\varphi_{r+1,s}(z)
 =s^{r+1}\bigl(X_{r+1}(z)-\widehat X_{r+1}(z)\bigr)+O(s^{r+2}).
\end{equation*}
If this difference is $O(s^{r+2})$, division by $s^{r+1}$ and the
limit $s\to0$ imply $\widehat X_{r+1}(z)=X_{r+1}(z)$ at every $z$.
Starting with $X_1=X$, induction proves uniqueness of the entire sequence.

\step{3. Justify the remainder and its state derivatives.}
Using a dummy step parameter $\tau$, the remainder in Step 1 has
the integral expression
\begin{equation*}
 R_r(s,z)=\frac1{(r+1)!}\int_0^1(1-\theta)^{r+1}
 \left.\partial_\tau^{r+2}
 \bigl(\Psi_\tau(z)-\widetilde\varphi_{r,\tau}(z)\bigr)\right|_{\tau=\theta s}d\theta.
\end{equation*}
For initial states in a fixed compact set and sufficiently small
$|s|$, every derivative of the integrand with respect to $(s,z)$ is
continuous and bounded uniformly for $0\le\theta\le1$.
Differentiation under the integral is therefore valid to every order.
It proves that $R_r$ is jointly $C^\infty$ and gives the asserted
uniform bounds on $R_r$ and $D_zR_r$.
Consequently, differentiating \eqref{eq:modified-leading-difference}
with respect to $z$ gives the exact identity
\begin{equation}\label{eq:modified-leading-derivative}
 D\Psi_s-D\widetilde\varphi_{r,s}
 =s^{r+1}DX_{r+1}+s^{r+2}D_zR_r.
\end{equation}
\end{proof}

\subsection{Construction of global modified Hamiltonians}\label{app:hamiltonians}

We prove the Hamiltonian conclusion of \autoref{thm:book-Hamiltonian}
for Verlet, following \citet[Theorem IX.3.1]{hairer}.
The vector fields $X_j$ are already fixed by
\autoref{prop:finite-matching}. We construct $H_j$ such that
$X_j=J^{-1}\nabla H_j$ and $H_j(0)=0$ for $j\ge2$.
The proof also establishes the required symplecticity of the truncated
Hamiltonian flow, as in
\citet[Theorem VI.2.4]{hairer}.

\begin{proof}[Direct construction of the Hamiltonians]
\step{1. State the induction hypothesis and goal.}
Set $H_1:=H$, so $X_1=J^{-1}\nabla H_1$.
Suppose $H_1,\ldots,H_r$ have been constructed with
$X_j=J^{-1}\nabla H_j$ for $1\le j\le r$.
We must construct $H_{r+1}$ with the same property.
Under this hypothesis,
\begin{equation*}
 F_{r,s}
 =J^{-1}\nabla\left(H+\sum_{j=2}^r s^{j-1}H_j\right)
 =J^{-1}\nabla \widetilde H_{r,s}=X_{\widetilde H_{r,s}}.
\end{equation*}
Both $F_{r,s}$ and $X_{\widetilde H_{r,s}}$ are vector fields.
Thus the differential equation defining $\widetilde\varphi_{r,t}$ is Hamiltonian.

\step{2. Prove that its solution map is symplectic.}
Fix $r,s$ and an initial state $z$.
Define the Jacobian with respect to that initial state by
$Y(t):=D_z\widetilde\varphi_{r,t}(z)\in\R^{2d\times2d}$.
For $v\in\R^{2d}$, $Y(t)v$ is the derivative at $a=0$ of
$\widetilde\varphi_{r,t}(z+av)$. It measures how the solution at time $t$
changes when its initial state is perturbed in direction $v$.
Joint $C^\infty$ dependence permits interchanging $D_z$ and $\partial_t$.
Differentiate \eqref{eq:modified-ivp} with respect to $z$ and use the
chain rule:
\begin{equation*}
\begin{aligned}
 \dot Y(t)
 &=DF_{r,s}(\widetilde\varphi_{r,t}(z))Y(t)\\
 &=J^{-1}\nabla^2\widetilde H_{r,s}(\widetilde\varphi_{r,t}(z))Y(t),\quad Y(0)=I.
\end{aligned}
\end{equation*}
This is the variational equation. The initial condition follows by
differentiating $\widetilde\varphi_{r,0}(z)=z$.
The Hessian is symmetric, $(J^{-1})^\top J=-I$, and $JJ^{-1}=I$.
Therefore
\begin{equation*}
\begin{aligned}
 \frac{d}{dt}(Y^\top JY)
 &=\dot Y^\top JY+Y^\top J\dot Y\\
 &=-Y^\top\nabla^2\widetilde H_{r,s}(\widetilde\varphi_{r,t}(z))Y
   +Y^\top\nabla^2\widetilde H_{r,s}(\widetilde\varphi_{r,t}(z))Y=0.
\end{aligned}
\end{equation*}
Since $Y(0)=I$, we have $Y(t)^\top JY(t)=J$.
By \autoref{def:method-structure}, this identity means that
$\widetilde\varphi_{r,t}$ is symplectic on its domain of definition.
In particular, it is symplectic at $t=s$.

\step{3. Use symplecticity to constrain the next coefficient.}
We return to the induction goal: prove that the already constructed
field $X_{r+1}$ has a Hamiltonian.
Apply \eqref{eq:modified-leading-difference} with $\Psi_s=\Phi_s$.
Symplecticity is an identity for Jacobians, so we differentiate this
comparison with respect to the initial state $z$.
The remainder statement in \autoref{prop:finite-matching} gives
\begin{equation*}
 D\Phi_s-D\widetilde\varphi_{r,s}
 =s^{r+1}DX_{r+1}+s^{r+2}D_zR_r.
\end{equation*}
Consequently, for each fixed $z$,
\begin{equation*}
 \frac{D\Phi_s-D\widetilde\varphi_{r,s}}{s^{r+1}}\longrightarrow DX_{r+1},\quad
 D\Phi_s\longrightarrow I,\quad D\widetilde\varphi_{r,s}\longrightarrow I
 \qquad(s\to0).
\end{equation*}
Both $\Phi_s$ and $\widetilde\varphi_{r,s}$ are symplectic.
Subtract their identities, with every derivative evaluated at $z$:
\begin{equation*}
\begin{aligned}
 0&=D\Phi_s^\top JD\Phi_s-D\widetilde\varphi_{r,s}^\top JD\widetilde\varphi_{r,s}\\
  &=(D\Phi_s-D\widetilde\varphi_{r,s})^\top JD\Phi_s
    +D\widetilde\varphi_{r,s}^\top J(D\Phi_s-D\widetilde\varphi_{r,s}).
\end{aligned}
\end{equation*}
Divide this identity by $s^{r+1}$ for $s\ne0$, and let $s\to0$
at a fixed state $z$. Applying the preceding limits to the two terms
in the factorization gives
\begin{equation*}
\begin{aligned}
 0&=\lim_{s\to0}
 \frac{D\Phi_s(z)^\top JD\Phi_s(z)
       -D\widetilde\varphi_{r,s}(z)^\top JD\widetilde\varphi_{r,s}(z)}{s^{r+1}}\\
  &=(DX_{r+1}(z))^\top J+JDX_{r+1}(z).
\end{aligned}
\end{equation*}
This identity holds at every $z\in\R^{2d}$.
Set $b(z):=JX_{r+1}(z)$.
Since $J^\top=-J$, this identity says
\begin{equation*}
 (Db)^\top=-(DX_{r+1})^\top J=JDX_{r+1}=Db.
\end{equation*}
Thus $b$ has a symmetric Jacobian.

\step{4. Construct the scalar function $H_{r+1}$.}
Use the segment-integral construction in
\citet[Integrability Lemma VI.2.7]{hairer}:
\begin{equation}\label{eq:structure-global-primitive}
 H_{r+1}(z):=\int_0^1 b(\lambda z)^\top zd\lambda.
\end{equation}
It is defined on all of $\R^{2d}$ and vanishes at zero.
Since $b$ is smooth, every derivative of the integrand is bounded
when $z$ ranges over a fixed compact set and $0\le\lambda\le1$.
Differentiation under the integral therefore proves
$H_{r+1}\in C^\infty$ and, for $v\in\R^{2d}$, gives
\begin{equation*}
\begin{aligned}
 DH_{r+1}(z)[v]
 &=\int_0^1\left(\lambda(Db(\lambda z)v)^\top z+b(\lambda z)^\top v\right)d\lambda\\
 &=v^\top\int_0^1\left(\lambda Db(\lambda z)z+b(\lambda z)\right)d\lambda\\
 &=v^\top\int_0^1\frac{d}{d\lambda}\left(\lambda b(\lambda z)\right)d\lambda\\
 &=v^\top\left[\lambda b(\lambda z)\right]_{\lambda=0}^{1}
 =v^\top b(z).
\end{aligned}
\end{equation*}
The second line uses the symmetry of $Db$ from Step 3.
Thus $\nabla H_{r+1}=b=JX_{r+1}$, which gives
$X_{r+1}=J^{-1}\nabla H_{r+1}$.
This constructs the next Hamiltonian and completes the induction.
Any two Hamiltonians for the same field $X_j$ have the same gradient,
so their difference is constant on the connected set $\R^{2d}$.
The normalization $H_j(0)=0$ therefore identifies these functions
with the Hamiltonians in \autoref{lem:Verlet-structure}.
\end{proof}

\section{Complex multilinear extensions and norm bounds}\label{app:complex-multilinear}

We record the multilinear estimate used in Step~2 of the proof of
\autoref{prop:factorial-analytic}.

\begin{lemma}[Norm bound for a complex multilinear extension]\label{lem:complex-multilinear}
Let $m,d,\ell\ge1$ be integers, and let
$T:(\R^d)^m\to\R^\ell$ be a symmetric real multilinear map.
Real multilinearity means that, for each $j\in\{1,\ldots,m\}$
and each fixed choice of the other $m-1$ inputs, the following map is linear over $\R$:
\begin{equation*}
 v\longmapsto T[x_1,\ldots,x_{j-1},v,x_{j+1},\ldots,x_m].
\end{equation*}
Symmetry means invariance under every permutation of the $m$ arguments,
as defined in \autoref{sec:prelim}.
Define its real operator norm by
\begin{equation*}
 \norm T_{\rm op}:=
 \sup_{\substack{x_1,\ldots,x_m\in\R^d\\
                  \norm{x_1}=\cdots=\norm{x_m}=1}}
       \norm{T[x_1,\ldots,x_m]}.
\end{equation*}
Then there is a unique complex multilinear map
$T^{\C}:(\C^d)^m\to\C^\ell$ agreeing with $T$ on real inputs.
It is symmetric and, for $v=u+iw$ with $u,w\in\R^d$, satisfies
\begin{equation*}
 \norm{T^{\C}[v,\ldots,v]}
 \le\norm T_{\rm op}(\norm u+\norm w)^m
 \le\norm T_{\rm op}(2\norm v)^m.
\end{equation*}
\end{lemma}

\begin{proof}
\step{1. Construct the extension and expand its complex inputs.}
Let $e_1,\ldots,e_d$ be the standard basis of $\R^d$.
For $z_1,\ldots,z_m\in\C^d$, define
\begin{equation*}
 T^{\C}[z_1,\ldots,z_m]
 :=\sum_{j_1,\ldots,j_m=1}^d
       (z_1)_{j_1}\cdots(z_m)_{j_m}
       T[e_{j_1},\ldots,e_{j_m}].
\end{equation*}
The coordinate formula is complex linear in each argument.
For real $z_1,\ldots,z_m$, multilinearity of $T$ identifies the
displayed finite sum with $T[z_1,\ldots,z_m]$.
Thus $T^{\C}$ agrees with $T$ on $(\R^d)^m$.

To prove uniqueness, let $S:(\C^d)^m\to\C^\ell$ be any complex
multilinear map agreeing with $T$ on real inputs. For $r=1,\ldots,m$,
write $z_r=\sum_{j=1}^d(z_r)_je_j$. Complex multilinearity gives
\begin{equation*}
\begin{aligned}
 S[z_1,\ldots,z_m]
 &=\sum_{j_1,\ldots,j_m=1}^d
       (z_1)_{j_1}\cdots(z_m)_{j_m}S[e_{j_1},\ldots,e_{j_m}]\\
 &=T^{\C}[z_1,\ldots,z_m],
\end{aligned}
\end{equation*}
where the second equality uses $S[e_{j_1},\ldots,e_{j_m}]
=T[e_{j_1},\ldots,e_{j_m}]$. Hence $S=T^{\C}$.

To verify symmetry, let $\pi$ be a permutation of $\{1,\ldots,m\}$.
Reindexing the finite sum gives
\begin{equation*}
\begin{aligned}
 T^{\C}[z_{\pi(1)},\ldots,z_{\pi(m)}]
 &=\sum_{j_1,\ldots,j_m=1}^d
       (z_1)_{j_1}\cdots(z_m)_{j_m}
       T[e_{j_{\pi(1)}},\ldots,e_{j_{\pi(m)}}]\\
 &=T^{\C}[z_1,\ldots,z_m].
\end{aligned}
\end{equation*}
The second equality follows from the symmetry of $T$ on real inputs.
Thus $T^{\C}$ is symmetric on complex inputs.

For $v=u+iw$, complex multilinearity expands
$T^{\C}[v,\ldots,v]$ into $2^m$ terms, each with either $u$ or $iw$
in every argument. For example, when $m=2$,
\begin{equation*}
\begin{aligned}
 T^{\C}[u+iw,u+iw]
 &=T[u,u]+iT[u,w]+iT[w,u]-T[w,w]\\
 &=T[u,u]+2iT[u,w]-T[w,w].
\end{aligned}
\end{equation*}
For each $k\in\{0,\ldots,m\}$, exactly $\binom{m}{k}$ terms have
$iw$ in $k$ arguments and $u$ in the remaining $m-k$ arguments.
Complex multilinearity contributes the factor $i^k$.
Symmetry allows the arguments in each such term to be reordered with
all copies of $u$ preceding all copies of $w$. Therefore
\begin{equation*}
 T^{\C}[v,\ldots,v]
 =\sum_{k=0}^m\binom{m}{k}i^k
       T[\underbrace{u,\ldots,u}_{m-k},
         \underbrace{w,\ldots,w}_{k}].
\end{equation*}

\step{2. Bound the real mixed terms.}
For nonzero real input vectors $r_1,\ldots,r_m\in\R^d$,
multilinearity gives
\begin{equation*}
 T[r_1,\ldots,r_m]
 =\left(\prod_{j=1}^m\norm{r_j}\right)
 T\left[\frac{r_1}{\norm{r_1}},\ldots,
         \frac{r_m}{\norm{r_m}}\right].
\end{equation*}
Each normalized argument on the right is a real unit vector.
The definition of $\norm T_{\rm op}$ therefore gives
\begin{equation*}
 \norm{T[r_1,\ldots,r_m]}
 \le\norm T_{\rm op}\prod_{j=1}^m\norm{r_j}.
\end{equation*}
Applying this inequality to $m-k$ copies of $u$ and $k$ copies of $w$ gives
\begin{equation*}
 \left\|T[\underbrace{u,\ldots,u}_{m-k},
          \underbrace{w,\ldots,w}_{k}]\right\|
 \le\norm T_{\rm op}\norm u^{m-k}\norm w^k.
\end{equation*}
If one of the arguments is zero, multilinearity makes the value
of that term zero. A product over an empty argument block is interpreted as $1$.

\step{3. Take norms and sum the terms.}
Since $|i^k|=1$, the triangle inequality and the mixed-term bound give
\begin{equation*}
\begin{aligned}
 \norm{T^{\C}[v,\ldots,v]}
 &\le\sum_{k=0}^m\binom{m}{k}
       \left\|T[\underbrace{u,\ldots,u}_{m-k},
                \underbrace{w,\ldots,w}_{k}]\right\|\\
 &\le\norm T_{\rm op}
       \sum_{k=0}^m\binom{m}{k}\norm u^{m-k}\norm w^k\\
 &=\norm T_{\rm op}(\norm u+\norm w)^m.
\end{aligned}
\end{equation*}
The last equality is the binomial identity
\begin{equation*}
 (a+b)^m=\sum_{k=0}^m\binom{m}{k}a^{m-k}b^k,
 \quad a:=\norm u,\quad b:=\norm w.
\end{equation*}
Indeed, expanding the product of $m$ copies of $a+b$ produces
$\binom{m}{k}$ terms in which $b$ is chosen from exactly $k$ factors.
Finally, the complex Euclidean norm satisfies
\begin{equation*}
 \norm v^2=\sum_{j=1}^d|u_j+iw_j|^2
 =\sum_{j=1}^d(u_j^2+w_j^2)=\norm u^2+\norm w^2.
\end{equation*}
Hence $\norm u\le\norm v$ and $\norm w\le\norm v$, so
$\norm u+\norm w\le2\norm v$.
Substituting this bound proves the second inequality in the statement.
\end{proof}

\section{Numerical constants and fixed parameter choices}
\label{app:explicit-upper}

We give the quantitative energy-to-rate calculation used in
\autoref{thm:hb}. The polynomial and analytic corrected energies
use the same damped Verlet updates. The common calculation below
retains both damping losses and adjusts the cross term to the
desired contraction. We then compare the resulting rates and
give the optional third parameter pair.

\subsection{Two damping updates and a tunable cross term}
\label{app:explicit-lyapunov}

We use the velocity $r(p,q)$ from
\eqref{eq:hb-velocity-momentum}.  Fix $\kappa\ge1$ and
$0<h\le1/4$.  Throughout this appendix, write
\begin{equation*}
 t:=\frac h{\sqrt\kappa},\quad \beta:=e^{-t},\quad
 \delta:=1-\beta,\quad
 \vartheta:=\frac\delta t,\quad
 g:=\nabla U(q),\quad
 X:=\frac{\norm q}{\sqrt\kappa}.
\end{equation*}
The curvature assumptions imply
\begin{equation}\label{eq:explicit-basic-inequalities}
 \norm g^2\le2U(q),\quad X^2\le2U(q),\quad
 q^\top g\ge U(q)+\frac{X^2}{2},\quad
 1-\frac t2\le\vartheta\le\frac{1+\beta}{2}\le1.
\end{equation}
The first three inequalities follow from smoothness and strong
convexity.  The last bounds follow by integrating the tangent and
secant bounds for $e^{-s}$ on $[0,t]$.

Consider one damped step and abbreviate
\begin{equation*}
 w:=\sqrt\beta p-\frac h2g,\quad q^+:=q+hw,\quad
 P:=\norm p,\quad W:=\norm w.
\end{equation*}
Suppose that an energy $E$ is even in $p$ and that, for some $m\ge0$,
$\nabla^2_{pp}E\succeq mI$ on the momentum segments joining zero
to the input momentum of each damping update, at its fixed position.
Radial integration, with $\nabla_pE(0,q)=0$, gives
$E(\sqrt\beta p,q)-E(p,q)\le-m\delta P^2/2$.
The sum of the losses in the two damping updates is therefore at least
\begin{equation}\label{eq:explicit-two-damping}
 m\delta\left[\left(1-\frac{h^2}{2}\right)W^2
                      +\frac\delta2P^2\right].
\end{equation}
Indeed, their input momenta are $p$ and
$w-h\nabla U(q^+)/2$.  Since
$\beta P^2=\norm{w+hg/2}^2$, the sum of their squared norms is
\begin{equation*}
\begin{aligned}
 &\norm{w+hg/2}^2+
       \norm{w-h\nabla U(q^+)/2}^2+\delta P^2\\
 &=2W^2-hw^\top(\nabla U(q^+)-g)
       +\frac{h^2}{4}\bigl(\norm g^2+\norm{\nabla U(q^+)}^2\bigr)
       +\delta P^2\\
 &\ge(2-h^2)W^2+\delta P^2.
\end{aligned}
\end{equation*}
Here $w^\top(\nabla U(q^+)-g)\le hW^2$ by $1$-smoothness.

For $0\le c\le2/3$, $\lambda\ge0$, and $0<h\le1/4$, define
\begin{equation}\label{eq:explicit-cross-term}
\begin{aligned}
 V(p,q)&:=E(p,q)+C(q,r(p,q)),\\
 C(q,r)&:=a q^\top r+b\norm q^2,\\
 a&:=\frac{2\lambda\beta\delta}{h(1+\beta)},\quad
 b:=\frac{a(\delta-ct)}{2h\beta}.
\end{aligned}
\end{equation}
The inequality $\vartheta\ge7/8>c$ ensures $b\ge0$.
Substitute $r=(w+h(1+\beta)g/2)/\beta$ and $r^+=w$
into $C(q^+,r^+)-(1-ct)C(q,r)$.  The coefficient of
$q^\top w$ vanishes because
$a(ct-\delta)/\beta+2bh=0$.  The remaining terms yield
\begin{equation}\label{eq:explicit-cross-change}
\begin{aligned}
 \Delta C+ctC
 &=\lambda\delta\left[
       \left(1-\frac{ct}{1+\beta}\right)W^2
       -(1-ct)q^\top g\right]+ctb\norm q^2\\
 &\le\lambda\delta\left[W^2-(1-ct)U(q)\right].
\end{aligned}
\end{equation}
For the last inequality, the coefficient of $\lambda\delta X^2$
is at most
$-(1-ct)/2+c(\vartheta-c)/(1+\beta)$.
It is negative since $(1-ct)/2\ge5/12$ and
$c(\vartheta-c)/(1+\beta)\le c(1-c)\le1/4$.

Suppose also that $E\ge lH$, where $l>0$, and that $t\le T\le1/4$.
Set
\begin{equation*}
 b_0:=\frac{(1-T/2)(1-T/2-c)}2.
\end{equation*}
In the $(p,q)$ coordinates, the coefficient of $q^\top p/\sqrt\kappa$
in $C$ lies between zero and $\lambda$, its $q^\top g$ term
is nonnegative, and its coefficient of $X^2$ is at least
$\lambda b_0$.  Minimizing $lP^2/2-\lambda PX$ in $P$ and then
using $X^2\le2U(q)$ gives
\begin{equation}\label{eq:explicit-value-comparison}
 V(p,q)\ge
 \left[l+\min\left\{0,2\lambda b_0-\frac{\lambda^2}{l}\right\}\right]U(q).
\end{equation}
The weaker bound $PX\le H$ also gives
\begin{equation}\label{eq:explicit-energy-comparison}
 V(p,q)\ge(l-\lambda)H(p,q).
\end{equation}
The initialization $q_{-1}=q_0$ gives $r(p_0,q_0)=0$. Since
$2\vartheta/(1+\beta)\le1$ and $\vartheta-c\le1-c$, we have
\begin{equation}\label{eq:explicit-initial-comparison}
 V(p_0,q_0)\le E(p_0,q_0)+\lambda(1-c)U(q_0).
\end{equation}

\subsection{A polynomial corrected energy}
\label{app:polynomial-certificate}

\begin{proposition}[Damped Verlet with the polynomial step]\label{prop:polynomial-certificate}
Assume the hypotheses of \autoref{thm:verlet}, put $\sigma:=\min\{1,\rho\}$,
and suppose $U(q_0)\le1$.  Choose
\begin{equation}\label{eq:polynomial-step}
 h=h_{\mathrm p}:=\min\left\{\frac14,
                 \left(\frac{2\sigma^3}{25\sqrt\kappa}\right)^{1/4}\right\},
 \quad \beta:=e^{-h/\sqrt\kappa}.
\end{equation}
Then damped Verlet initialized by \eqref{eq:hb-initial-momentum}
satisfies
\begin{equation}\label{eq:polynomial-rate}
 U(q_k)\le\frac85
       \left(1-\frac{17h_{\mathrm p}}{40\sqrt\kappa}\right)^kU(q_0),
 \quad H(p_k,q_k)\le\frac{64}{63}U(q_0).
\end{equation}
\end{proposition}
\begin{proof}
Write $A(q):=\nabla^2U(q)$, $G(q):=\norm{\nabla U(q)}^2$, and define
\begin{equation}\label{eq:polynomial-energy}
 E_h(p,q):=H(p,q)+\frac{h^2}{12}p^\top A(q)p
          -\frac{h^2}{24}G(q)
          -\frac{h^4}{48}\nabla U(q)^\top A(q)\nabla U(q).
\end{equation}
This energy is even in $p$, satisfies $\nabla^2_{pp}E_h\succeq I$,
and obeys, globally,
\begin{equation}\label{eq:polynomial-shape}
 lH\le E_h\le U+\frac{e_{\mathrm p}}2\norm p^2,\quad
 l:=1-\frac1{192}-\frac1{6144}=\frac{2037}{2048},\quad
 e_{\mathrm p}:=1+\frac1{96}=\frac{97}{96}.
\end{equation}
These estimates use $\norm{\nabla U}^2\le2U$, $0\preceq A\preceq I$,
and $h\le1/4$.  At initialization, with $U_0:=U(q_0)$,
\begin{equation}\label{eq:polynomial-initial-energy}
\begin{aligned}
 E_h(p_0,q_0)
 &=U_0+\frac{(3\beta-1)h^2}{24}G(q_0)
       -\frac{\delta h^4}{48}\nabla U(q_0)^\top A(q_0)\nabla U(q_0)\\
 &\le(1+h^2/6)U_0\le e_{\mathrm p}U_0.
\end{aligned}
\end{equation}

\step{1. Bound the undamped energy error.}
For a position increment $d$, define
\begin{equation*}
 \mathcal T[J]:=J(q+d)-J(q)
     -\frac12d^\top\bigl(\nabla J(q+d)+\nabla J(q)\bigr).
\end{equation*}
The input and output momenta of an undamped Verlet step are
$d/h+h\nabla U(q)/2$ and $d/h-h\nabla U(q+d)/2$.
Substitution in \eqref{eq:polynomial-energy} cancels the differences
of $\nabla U^\top A\nabla U$ and gives the exact identity
\begin{equation}\label{eq:polynomial-error-identity}
 \Delta_{\rm und}E_h
 =\mathcal T[U]+\frac1{12}d^\top\bigl(A(q+d)-A(q)\bigr)d
       +\frac{h^2}{12}\mathcal T[G].
\end{equation}
For $\varphi(s):=U(q+sd)$, integration by parts gives
\begin{equation*}
 \mathcal T[U]+\frac{\varphi''(1)-\varphi''(0)}{12}
 =\frac1{24}\int_0^1s^2(1-s)^2\varphi^{(5)}(s)ds.
\end{equation*}
Also, for $g(q):=\nabla U(q)$,
\begin{equation*}
 D^3G(q)[d,d,d]
 =6\inner{A(q)d}{D^2g(q)[d,d]}
       +2\inner{g(q)}{D^3g(q)[d,d,d]}.
\end{equation*}
Thus, if $M_j:=\sup_q\norm{D^jU(q)}_{\rm op}$,
\begin{equation*}
 |\Delta_{\rm und}E_h|
 \le\frac{M_5}{720}\norm d^5
       +\frac{h^2}{144}\left(6M_3+2M_4
                 \sup_{0\le s\le1}\norm{g(q+sd)}\right)\norm d^3.
\end{equation*}

Suppose $H_k:=H(p_k,q_k)\le64U_0/63$.  The first damping update
does not increase $H$, so Cauchy--Schwarz gives
$W^2\le2(1+h^2/4)H_k$.
The stage estimate in \autoref{lem:stage} gives
$H\le e^{2h}H_k$ throughout the undamped step.  Since $U_0\le1$
and $h\le1/4$, these bounds imply
$W<1.44$ and $\sup_{0\le s\le1}\norm{g(q+shw)}<1.84$.
Using $M_j\le j!\sigma^{2-j}$ and $\sigma\le1$ now yields
\begin{equation}\label{eq:polynomial-defect}
\begin{aligned}
 |\Delta_{\rm und}E_h|
 &\le\left(\frac{1.44^3}{6}
       +\frac{(36+48\cdot1.84)1.44}{144}\right)
             \sigma^{-3}h^5W^2\\
 &\le\frac74\sigma^{-3}h^5W^2
 \le\frac7{50}tW^2.
\end{aligned}
\end{equation}
The final inequality uses $h^4\sqrt\kappa/\sigma^3\le2/25$.
By \eqref{eq:explicit-two-damping}, the two damping losses dominate
this error: $\vartheta(1-h^2/2)\ge(7/8)(31/32)>7/50$.
Consequently $E_h(p_{k+1},q_{k+1})\le E_h(p_k,q_k)$.
Together with \eqref{eq:polynomial-shape} and
\eqref{eq:polynomial-initial-energy}, this restores
\begin{equation*}
 H_{k+1}\le\frac{E_h(p_0,q_0)}l
           \le\frac{e_{\mathrm p}}lU_0=\frac{64}{63}U_0.
\end{equation*}
The same estimate holds initially, so induction justifies the
energy-error estimate at every step.

\step{2. Establish geometric decrease.}
Use \eqref{eq:explicit-cross-term} with
$c:=17/40$ and $\lambda:=3/5$.
Combining \eqref{eq:explicit-two-damping},
\eqref{eq:explicit-cross-change}, \eqref{eq:polynomial-shape},
and \eqref{eq:polynomial-defect} gives
\begin{equation*}
 -\frac{\Delta V}{t}-cV
 \ge A(t)W^2+Q(t)U-D(t)\norm{w+hg/2}^2,
\end{equation*}
where
\begin{equation*}
\begin{aligned}
 A(t)&:=\left(1-\frac t2\right)
                 \left(1-\frac1{32}-\lambda\right)-\frac7{50},\\
 Q(t)&:=\lambda\left[1-\left(\frac12+c\right)t\right]-c,\\
 D(t)&:=\frac{ce_{\mathrm p}}{2}-\left(\frac12-\frac{569}{1000}ce_{\mathrm p}\right)t.
\end{aligned}
\end{equation*}
For the last coefficient, the exact expression is
\begin{equation*}
 \frac{ce_{\mathrm p}-\vartheta\delta}{2\beta}
 =\frac{ce_{\mathrm p}}{2}e^t-\frac{\cosh t-1}{t}\le D(t).
\end{equation*}
Here $e^t\le1+1.138t$ and $\cosh t-1\ge t^2/2$ on
$0\le t\le1/4$.  The former follows from the secant bound for
$e^t$ on that interval.  Since $D(t)>0$, $h\le1/4$, and
$\norm g\le\sqrt{2U}$, the preceding lower bound is at least
the quadratic form on $(W,\sqrt U)$ with matrix
\begin{equation*}
 \begin{pmatrix}
 A(t)-D(t)&-D(t)/\sqrt{32}\\
 -D(t)/\sqrt{32}&Q(t)-D(t)/32
 \end{pmatrix}.
\end{equation*}
This matrix is affine in $t$.  At $t=0$ its diagonal entries exceed
$0.0140$ and $0.1682$, and its determinant exceeds $0.00092$.
At $t=1/4$ these bounds are $0.0318$, $0.0315$, and $0.00029$.
Both endpoint matrices are positive definite; convexity of the
positive-definite cone proves the same throughout the interval.
Therefore $V_{k+1}\le(1-17t/40)V_k$.
Finally, \eqref{eq:explicit-value-comparison} and
\eqref{eq:explicit-initial-comparison}, with $T=1/4$, give
\begin{equation*}
 V\ge0.8689348U,\quad V_0\le1.3554167U_0,
 \quad \frac{1.3554167}{0.8689348}<1.56<\frac85.
\end{equation*}
This proves \eqref{eq:polynomial-rate}.
\end{proof}

\subsection{The analytic candidate}
\label{app:analytic-certificate}

We apply the common Lyapunov calculation with the sharper shape
bounds supplied by \autoref{thm:verlet}. A preliminary choice of
the cross term bounds the entire trajectory. A second choice then
gives the numerical contraction factor.

\begin{proposition}[Damped Verlet with the analytic step]
\label{prop:analytic-certificate}
Let $U$ satisfy the assumptions of \autoref{thm:verlet}, let
$U_0:=U(q_0)\le1$, and put $\sigma=\min\{1,\rho\}$.
Choose
\begin{equation}\label{eq:analytic-candidate-step}
 h_{\mathrm I}=\frac{57\sigma}
 {100e\max\{24,\log(3200e)+\frac12\log\kappa\}},\quad
 \beta=e^{-h_{\mathrm I}/\sqrt\kappa},\quad
 p_0=-\frac{\sqrt\beta h_{\mathrm I}}{2}\nabla U(q_0).
\end{equation}
Then the damped Verlet iterates satisfy, for every $k\ge0$,
\begin{equation}\label{eq:analytic-candidate-rate}
 H(p_k,q_k)\le\frac{151}{100}U_0,\quad
 U(q_k)\le\frac85
 \left(1-\frac{119h_{\mathrm I}}{200\sqrt\kappa}\right)^kU_0.
\end{equation}
Every intermediate state of a real step has energy less than $5/2$.
\end{proposition}
\begin{proof}
Write $h=h_{\mathrm I}$, $t=h/\sqrt\kappa$, and $E=H_h^\sharp$.
The zero-energy start is stationary, so suppose $U_0>0$.
The chosen step obeys $h<0.009$ and
\begin{equation*}
 100e\exp\left(-\frac{57\sigma}{100e h}\right)
 \le\frac1{32\sqrt\kappa}.
\end{equation*}
Consequently \autoref{thm:verlet} gives, on $H\le5/2$,
\begin{equation}\label{eq:analytic-certificate-shape}
 lH\le E\le e_0H,\quad
 \nabla^2_{pp}E\succeq mI,\quad
 |E(\Phi_h(z))-E(z)|\le\frac{t}{32}H(z),
\end{equation}
where
\begin{equation*}
 l=\frac{1249}{1250},\quad e_0=\frac{1251}{1250},\quad
 m=\frac{497}{500},\quad T=\frac9{1000}.
\end{equation*}

\step{1. A sufficient condition for contraction.}
Choose $c,\lambda$ satisfying the conditions in
Appendix~\ref{app:explicit-lyapunov}, and set $V=E+C$, with $C$
defined in \eqref{eq:explicit-cross-term}.
Suppose all stages of the current step lie in $H\le5/2$.
Let $P=\norm p$, $W=\norm w$, and choose $0<s<1$.
Set
\begin{equation}\label{eq:analytic-transfer-test}
\begin{aligned}
 r_0&=1-T/2,&
 A_0&=r_0\bigl[m(1-T^2/2)-\lambda\bigr],\\
 J_0&=1/32+ce_0,&
 a_0&=A_0(1-s)e^{-T}-J_0/2,\\
 u_0&=\lambda r_0(1-cT)-J_0
       -A_0(1/s-1)T^2/2.
\end{aligned}
\end{equation}
If $A_0\ge0$, the two damping losses
\eqref{eq:explicit-two-damping}, the cross-term identity
\eqref{eq:explicit-cross-change}, and
\eqref{eq:analytic-certificate-shape} imply
\begin{equation*}
 -\frac{V(p^+,q^+)-V(p,q)}t-cV(p,q)
 \ge A_0W^2+\lambda r_0(1-cT)U-J_0H.
\end{equation*}
The first damping reduces $H$, so the undamped error is at most
$tH(p,q)/32$. The remaining nonnegative damping term was dropped.
Young's inequality and $\norm g^2\le2U$ give
\begin{equation*}
 W^2=\norm{\sqrt\beta p-hg/2}^2
 \ge(1-s)\beta P^2-(1/s-1)h^2U/2.
\end{equation*}
Since $\beta\ge e^{-T}$ and $h,t\le T$, substitution yields
\begin{equation}\label{eq:analytic-transfer-lower-bound}
 -\frac{V(p^+,q^+)-V(p,q)}t-cV(p,q)
 \ge a_0P^2+u_0U.
\end{equation}
Thus $a_0,u_0\ge0$ imply $V(p^+,q^+)\le(1-ct)V(p,q)$.

\step{2. Establish the energy region for every iteration.}
First choose $c=0$, $\lambda=1/5$, and $s=1/2$.
Substitution into \eqref{eq:analytic-transfer-test} gives
$a_0>0.376$ and $u_0>0.167$.
In the momentum coordinates, the mixed part of $C$ has magnitude
at most $\lambda PX$, where $X=\norm q/\sqrt\kappa$;
its other two terms are nonnegative.
Since $X^2\le2U$, we have $PX\le H$ and hence
\begin{equation*}
 V\ge(l-1/5)H=\frac{999}{1250}H.
\end{equation*}
At initialization,
$H(p_0,q_0)\le(1+h^2/4)U_0$, and
\eqref{eq:explicit-initial-comparison} gives
\begin{equation*}
 V(p_0,q_0)\le\bigl[e_0(1+T^2/4)+1/5\bigr]U_0
 <1.201U_0.
\end{equation*}
Therefore $V\le V(p_0,q_0)$ implies $H<1.51U_0$.
The initial state satisfies this energy bound directly.
Starting from a state with $H\le1.51U_0$, each kick or drift
has $|dH/ds|=|p^\top g|\le H$, and the sum of their durations is
$2h$. Damping decreases $H$. Thus every stage has energy at most
$1.51e^{2T}U_0<5/2$. Radial momentum segments needed in the
damping estimate have no larger energy than their endpoints.
All hypotheses of \eqref{eq:analytic-transfer-lower-bound} are
therefore valid for this step, giving $V_{k+1}\le V_k$ and
restoring $H_{k+1}<1.51U_0$. Induction proves the claimed region
for the entire trajectory.

\step{3. Obtain the contraction and objective comparison.}
Now use $c=119/200$, $\lambda=16/25$, and $s=1/100$.
Substitution into \eqref{eq:analytic-transfer-test} gives
\begin{equation*}
 a_0>0.0323,\quad u_0>0.0055.
\end{equation*}
Thus $V_{k+1}\le(1-119t/200)V_k$ on the trajectory just bounded.
For
$b_0=(1-T/2)(1-T/2-c)/2$, the common comparisons
\eqref{eq:explicit-value-comparison} and
\eqref{eq:explicit-initial-comparison} give
\begin{equation*}
\begin{aligned}
 V_k&\ge\left[l+\min\{0,2\lambda b_0-\lambda^2/l\}\right]U(q_k)
       \ge0.84443U(q_k),\\
 V_0&\le\left[e_0(1+T^2/4)+\lambda(1-c)\right]U_0
       <1.26003U_0.
\end{aligned}
\end{equation*}
The ratio of the two exact displayed constants is less than
$1.493<8/5$. This proves \eqref{eq:analytic-candidate-rate}.
\end{proof}

\subsection{Comparison of the two steps}
\label{app:two-candidate-comparison}

Combine \autoref{prop:polynomial-certificate} and
\autoref{prop:analytic-certificate}. The selected pair gives the
contraction factor $1-s_*$, where
\begin{equation*}
 s_*:=\frac1{\sqrt\kappa}
        \max\left\{\frac{17h_{\mathrm p}}{40},
                         \frac{119h_{\mathrm I}}{200}\right\}.
\end{equation*}
Both branches have prefactor at most $8/5$.  To obtain the stated
uniform bound, put $\xi:=\log\kappa\ge0$.
On $0\le\xi\le24$, the function
$(1+\xi)e^{-\xi/8}$ has a single interior maximum, and its
endpoint values are at least one.  Thus
\begin{equation*}
 (1+\xi)h_{\mathrm p}
 =\min\left\{\frac{1+\xi}{4},
       \left(\frac2{25}\right)^{1/4}\sigma^{3/4}
                    (1+\xi)e^{-\xi/8}\right\}
 \ge\frac\sigma4.
\end{equation*}
On $\xi\ge24$, the ratio
$(1+\xi)/\max\{24,\log(3200e)+\xi/2\}$ is nondecreasing.
Its value at $24$ gives
\begin{equation*}
 \frac{119}{200}(1+\xi)h_{\mathrm I}
 \ge\frac{119}{200}\frac{57}{100e}\frac{25}{24}\sigma
 >\frac{17}{160}\sigma.
\end{equation*}
Consequently, for the two-candidate rule,
\begin{equation}\label{eq:two-candidate-gap}
 s_*\ge\frac{17\min\{1,\rho\}}
                  {160\sqrt\kappa(1+\log\kappa)}.
\end{equation}
The objective bound and its iteration count follow from
$F(x_k)=BU(q_k)$ and $1-s_*\le e^{-s_*}$.

\subsection{A third choice with small positive momentum}
\label{app:third-candidate}

The two Verlet candidates control the large-condition-number regime.
A further fixed pair improves the uniform numerical constant while
remaining ordinary heavy-ball with positive momentum.

\begin{proposition}[Three-candidate numerical rate]
\label{prop:three-candidate}
Under the assumptions of \autoref{cor:hb-units}, set
$\sigma:=\min\{1,\rho\}$ and consider the polynomial and analytic
parameter pairs above together with
\begin{equation}\label{eq:third-candidate-pair}
 \alpha_3:=\frac2{L+\mu},\quad
 \beta_3:=\frac1{40\kappa},\quad
 q_{\rm GD}:=\frac{\kappa-1}{\kappa+1},\quad
 r_3:=\frac{q_{\rm GD}+\beta_3+
        \sqrt{(q_{\rm GD}-\beta_3)^2+4\beta_3\alpha_3L}}2.
\end{equation}
Choose once the pair corresponding to the largest of
$17h_{\mathrm p}/(40\sqrt\kappa)$,
$119h_{\mathrm I}/(200\sqrt\kappa)$, and $1-r_3^2$.
Then for every $k\ge0$,
\begin{equation}\label{eq:three-candidate-rate}
 F(x_k)\le\frac85
 \left(1-\frac{4\min\{1,\rho\}}
                   {25\sqrt\kappa(1+\log\kappa)}\right)^kF(x_0).
\end{equation}
If the third pair is selected, its stronger individual estimate is
$F(x_k)\le r_3^{2k}F(x_0)$.
\end{proposition}
\begin{proof}
For $\alpha=2/(L+\mu)$, \citet{thg-proximal} give the sharp gradient-descent bound
\begin{equation*}
 F(x-\alpha\nabla f(x))\le q_{\rm GD}^2F(x).
\end{equation*}
Set $a(x):=\sqrt{2F(x)/L}$. Away from $x_\star$, its gradient has norm
$\norm{\nabla f(x)}/\sqrt{2LF(x)}\le1$.
By continuity, $a$ is $1$-Lipschitz across the minimizer as well.
For $a_k:=a(x_k)$ and $v_k:=\norm{x_k-x_{k-1}}$, the gradient-step
estimate and the HB recurrence therefore imply the componentwise bound
\begin{equation*}
 \begin{pmatrix}a_{k+1}\\v_{k+1}\end{pmatrix}
 \le
 \begin{pmatrix}q_{\rm GD}&\beta_3\\\alpha_3L&\beta_3\end{pmatrix}
 \begin{pmatrix}a_k\\v_k\end{pmatrix}.
\end{equation*}
The nonnegative matrix has a positive eigenvector
$(1,(r_3-q_{\rm GD})/\beta_3)^\top$ with eigenvalue $r_3$.
Since $v_0=0$, comparison with that eigenvector gives
$a_k\le r_3^ka_0$ and hence $F(x_k)\le r_3^{2k}F(x_0)$.
Moreover $r_3<1$.  Indeed, the characteristic polynomial evaluated
at one is
\begin{equation*}
 (1-q_{\rm GD})-\beta_3[(1-q_{\rm GD})+\alpha_3L]
 =\frac2{\kappa+1}-2\beta_3>0,
\end{equation*}
while its smaller root is at most
$\min\{q_{\rm GD},\beta_3\}<1$.

Let $\xi:=\log\kappa$.  For $0\le\xi\le1$, we have
$q_{\rm GD}<0.47$, $\beta_3\le0.025$, and $\alpha_3L<1.47$.
The matrix is bounded entrywise by the matrix with these three
upper bounds, whose spectral radius is less than $0.6$.
Thus $\sqrt\kappa(1+\xi)(1-r_3^2)>0.64$.
For $1\le\xi\le30$, the endpoint values of
$(1+\xi)e^{-\xi/8}$ give
\begin{equation*}
 \frac{17}{40}(1+\xi)h_{\mathrm p}
 \ge\frac{17\sigma}{40}
 \min\left\{\frac12,\left(\frac2{25}\right)^{1/4}
                \min\{2e^{-1/8},31e^{-30/8}\}\right\}
 >0.164\sigma.
\end{equation*}
For $\xi\ge30$, monotonicity of the analytic ratio gives
\begin{equation*}
 \frac{119}{200}(1+\xi)h_{\mathrm I}
 \ge\frac{119}{200}\frac{57\sigma}{100e}
       \frac{31}{\max\{24,\log(3200e)+15\}}
 >0.1606\sigma.
\end{equation*}
All three ranges imply the gap
$4\sigma/[25\sqrt\kappa(1+\log\kappa)]$.
The first two candidates have prefactor at most $8/5$ and the third
has prefactor one, proving \eqref{eq:three-candidate-rate}.
\end{proof}

\paragraph{A finite numerical comparison.}
At $\rho=1$ and $\kappa=100$, the polynomial step is $h=1/4$
and $t=1/40$.  Keeping the exact $\vartheta=\delta/t$ in the
preceding polynomial calculation permits $c=1/2$ and $\lambda=0.55$.
In place of $A(t),D(t),Q(t)$, use
\begin{equation*}
\begin{aligned}
 A_*&:=\vartheta(1-h^2/2-\lambda)-\frac74h^4\sqrt\kappa,\\
 D_*&:=\frac{ce_{\mathrm p}-\vartheta\delta}{2\beta},\quad
 Q_*:=\lambda\vartheta(1-ct)-c.
\end{aligned}
\end{equation*}
The matrix on $(W,\sqrt U)$ has diagonal entries
$A_*-D_*>0.09870$ and $Q_*-D_*h^2/2>0.02868$,
and determinant greater than $0.000932$.
The coefficient of $X^2$ in $C$ is $\lambda b_*$, where
$b_*:=\vartheta(\vartheta-c)/(1+\beta)>0.24378$.
Using it in \eqref{eq:explicit-value-comparison} gives $V\ge0.9586633U$.
At initialization $r(p_0,q_0)=0$, so $V_0\le(e_{\mathrm p}+2\lambda b_*)U_0\le1.2785847U_0$.
Thus
\begin{equation*}
 F(x_k)\le1.334e^{-k/80}F(x_0),\quad
 \left\lceil80\log(2\cdot1.334)\right\rceil=79.
\end{equation*}
For the third pair, $\beta_3=1/4000$ and
$r_3^{36}<0.49585<1/2$, so $F(x_k)\le F(x_0)/2$ for every $k\ge18$.
It is the selected candidate at
these class parameters: $1-r_3^2>0.0382$, whereas the other two
contraction gaps are less than $0.011$.
Gradient descent at $\alpha=2/(L+\mu)$ gives the same guarantee,
since $(99/101)^{36}<0.48675$.

\section{Lower bound for stationary heavy-ball with equal initial points}
\label{app:analytic-lower-bound}

We prove \autoref{thm:analytic-lower-bound}. Normalize $L=B=1$,
so that $\mu=1/\kappa$ and the analytic radius is the fixed number
$\rho>0$. This normalization replaces the original step by $\alpha L$.
The class consists of functions $f:\R^3\to\R$ satisfying, everywhere,
\begin{equation}\label{eq:lower-class}
 \kappa^{-1}I\preceq\nabla^2f\preceq I,\qquad
 \norm{D^jf}_{\rm op}\le j!\rho^{2-j},\quad j\ge3.
\end{equation}
The start obeys $x_{-1}=x_0$ and $F(x_0)\le1$.
All constants below are independent of $\kappa$, the chosen parameters,
and the period introduced below; they may depend on $\rho$. Constants denoted
by $C$ may increase between inequalities.

\begin{proof}
\step{1. Necessary parameter restrictions.}
Apply the method to a quadratic coordinate of curvature one, with
initial amplitude one. Its characteristic polynomial is
$p(r)=r^2-(1+\beta-\alpha)r+\beta$, and its first amplitudes are
$1$ and $1-\alpha$. Since $p(1-\alpha)=\alpha\beta$,
both characteristic modes occur when $\alpha\beta\ne0$; for a
repeated root, the coefficient of the linear factor in the iteration
index is nonzero. Convergence therefore requires both roots to lie
strictly inside the unit disk. Their product, together with
$p(1)=\alpha$ and $p(-1)=2(1+\beta)-\alpha$, gives
\begin{equation}\label{eq:lower-stable-parameters}
 -1<\beta<1,\qquad 0<\alpha<2(1+\beta)<4.
\end{equation}
For $\alpha=0$, a nonzero equal start stays at its initial point. For
$\beta=0$, the same restrictions follow directly from the scalar
gradient-descent recurrence. These quadratic tests belong to
\eqref{eq:lower-class} after adjoining independent quadratic
coordinates with curvatures $1/\kappa$ and one.

\step{2. Interpolation with an exponential cost.}
Let $n$ be the least multiple of four not smaller than
$4\pi/\sqrt\alpha$. Define
\begin{equation*}
 m=n/2,\qquad \theta=2\pi/n,\qquad
 \nu=2-2\cos\theta,\qquad A=1/2.
\end{equation*}
Then $n\ge8$, and the elementary sine bounds give
\begin{equation}\label{eq:lower-period-scale}
 \frac{4\pi}{\sqrt\alpha}\le n
 \le\frac{4\pi+8}{\sqrt\alpha},\qquad
 a_0:=\frac{16}{(4\pi+8)^2}
 \le\frac\nu\alpha\le\frac14.
\end{equation}
The sequence $s_j=A\cos((j+1/2)\theta)$ has period $n$ and
$s_{-1}=s_0$. Its distinct values are the scaled Chebyshev roots
\begin{equation*}
 S=\left\{A\cos\frac{(2i+1)\pi}{2m}:0\le i<m\right\}.
\end{equation*}
For $s\in S$, set $b_s=\sum_{t\in S\setminus\{s\}}\cot(s-t)$,
and define the entire function
\begin{equation}\label{eq:lower-interpolation}
 W(z)=\frac12\sum_{s\in S}
 \sin^2(z-s)\bigl(1-4b_s\sin(z-s)\bigr)
 \prod_{t\in S\setminus\{s\}}
 \left(\frac{\sin(z-t)}{\sin(s-t)}\right)^4.
\end{equation}
It is real on the real axis and even, because $S=-S$ and
$b_{-s}=-b_s$. Near a node $s$, the product in its own summand is
$1+4b_s(z-s)+O((z-s)^2)$; every other summand vanishes to order
four. Consequently,
\begin{equation}\label{eq:lower-node-jets}
 W(s)=W'(s)=W'''(s)=0,\qquad W''(s)=1
 \quad(s\in S).
\end{equation}

For each fixed strip width $R>0$, there is $C_R$ independent of $n$
such that
\begin{equation}\label{eq:lower-strip-bound}
 \sup_{|\operatorname{Im}z|\le R}|W(z)|\le e^{C_Rn}.
\end{equation}
To verify this scale, let $T_m$ be the Chebyshev polynomial defined
by $T_m(\cos t)=\cos(mt)$. Differentiating the monic polynomial
$2^{1-m}A^mT_m(z/A)$ at $s\in S$ gives
\begin{equation*}
 \prod_{t\ne s}|s-t|
 =\frac{m(A/2)^{m-1}}{\sqrt{1-(s/A)^2}}
 \ge m(A/2)^{m-1}.
\end{equation*}
All node differences have absolute value at most one, so
$|\sin(s-t)|\ge\sin(1)|s-t|$. Consecutive nodes are separated
by at least $4A/m^2$, hence
$|b_s|\le m^3/(4A\sin(1))$. Finally,
$|\sin(z-t)|\le\cosh R$ throughout the strip. Substituting these
three bounds into \eqref{eq:lower-interpolation} proves
\eqref{eq:lower-strip-bound}; the polynomial factors in $m$ are
absorbed into $e^{C_Rn}$.

\step{3. An admissible objective and its return map.}
Take $R=\rho+3$. Choose $D=D_\rho$ sufficiently large and put
\begin{equation}\label{eq:lower-objective}
 \eta=\alpha e^{-Dn},\qquad
 \psi(x)=\frac\nu2x^2+\eta W(x),\qquad
 f(x,y,z)=\frac{\psi(x)}\alpha+\frac{y^2}{2\kappa}+\frac{z^2}2.
\end{equation}
By \eqref{eq:lower-strip-bound}, Cauchy's estimate on disks of radius one
bounds the second derivative of the perturbation $e^{-Dn}W$ by $2e^{-(D-C_R)n}$. Increasing $D$ ensures
\begin{equation*}
 \frac{a_0}2\le\frac{\psi''(x)}\alpha\le\frac12
 \quad(x\in\R).
\end{equation*}
Cauchy's estimate on disks of radius $\rho$ gives, for $j\ge3$,
\begin{equation*}
 \left|\left(\frac\psi\alpha\right)^{(j)}(x)\right|
 \le j!\rho^{-j}e^{-(D-C_R)n}
 \le j!\rho^{2-j},
\end{equation*}
after one further increase of $D$. Thus \eqref{eq:lower-class}
holds whenever $\kappa\ge2/a_0$. The two auxiliary coordinates
realize both curvature endpoints. Evenness and strong convexity
place the minimizer at the origin. The start $(s_0,0,0)$ is
admissible, since $0<F(s_0,0,0)\le s_0^2/2\le1$.

Both auxiliary coordinates stay zero from this start. Write $\delta=1-\beta$.
On the active coordinate, the state
$(x_k,x_{k-1})$ evolves by
\begin{equation*}
 T_\delta(x,y)=((2-\delta)x-(1-\delta)y-\psi'(x),x),
 \qquad P_\delta=T_\delta^n.
\end{equation*}
At $\delta=0$, \eqref{eq:lower-node-jets} gives
$T_0(s_j,s_{j-1})=(s_{j+1},s_j)$, so $P_0(u)=u$ at the
initial state $u=(s_0,s_0)$. At every node,
\begin{equation*}
 DT_0=\begin{pmatrix}2-\nu-\eta&-1\\1&0\end{pmatrix}
 =:B_0,\qquad D^2T_0=0.
\end{equation*}
The chain rule therefore gives $DP_0(u)=B_0^n$ and
$D^2P_0(u)=0$. Define $\theta'$ by
$2\cos\theta'=2\cos\theta-\eta$. By increasing $D$,
we have $\theta<\theta'<2\theta\le\pi/2$. The mean-value
theorem and \eqref{eq:lower-period-scale} then give
\begin{equation}\label{eq:lower-angle}
 \varphi:=n(\theta'-\theta)\asymp n^2\eta\asymp e^{-Dn},
 \qquad 0<\varphi<1/10.
\end{equation}
Here both comparison constants are uniform in $n$ and $\alpha$.
Since $n\theta=2\pi$, the eigenvalues of $DP_0(u)$ are
$e^{\pm i\varphi}$.

We also need bounds on the return map that are uniform as $n$ grows.
The strip bound and Cauchy's estimates give a uniform bound on the
first derivatives of the extended one-step map
$(v,\delta)\mapsto(T_\delta(v),\delta)$ in fixed complex
neighborhoods of the real orbit at $\delta=0$. Let $K\ge1$
bound its Lipschitz constant there. A perturbation of size at most
a fixed multiple of $(2K)^{-n}$ remains in these neighborhoods
through $n$ steps. Hence $(v,\delta)\mapsto P_\delta(v)$ is
holomorphic and uniformly bounded on a complex polydisk of radius
$e^{-Cn}$ about $(u,0)$. Cauchy's estimates on a smaller polydisk
bound all joint derivatives through order three by $e^{Cn}$.

\step{4. The initial state lies in the basin of the continued orbit.}
We show that there is $K_\rho>0$, independent of $n$, such that
every $0<\delta\le e^{-K_\rho n}$ produces a nonzero attracting
periodic orbit of the scalar HB dynamics whose basin contains $u$.

Set $A_0=DP_0(u)$ and $S_0=A_0-I$. By
\eqref{eq:lower-angle},
$\det S_0=2-2\cos\varphi\ge e^{-Cn}$.
The two-dimensional inverse formula and the derivative bound give
$\norm{S_0^{-1}}\le e^{Cn}$. On a ball of radius $e^{-C_1n}$
about $u$, consider
\begin{equation*}
 v\longmapsto v-S_0^{-1}(P_\delta(v)-v).
\end{equation*}
Its derivative with respect to $v$ vanishes at $(v,\delta)=(u,0)$. The preceding
second-derivative bounds make its derivative norm at most $1/2$
on the ball when $C_1$ is sufficiently large and
$\delta\le e^{-K_\rho n}$ with $K_\rho$ sufficiently large.
Its displacement at the center is at most $e^{Cn}\delta$;
increasing $K_\rho$ makes this less than half the ball radius.
The contraction theorem gives a real fixed point $u_\delta$ of
$P_\delta$ satisfying
\begin{equation}\label{eq:lower-continuation}
 \begin{aligned}
  \norm{u_\delta-u}&\le e^{Cn}\delta,\\
  \norm{A_\delta-A_0}&\le e^{Cn}\delta,\qquad
       A_\delta:=DP_\delta(u_\delta),\\
  \norm{D^2P_\delta(u_\delta)}&\le e^{Cn}\delta.
 \end{aligned}
\end{equation}
The last estimate uses $D^2P_0(u)=0$ and the joint
third-derivative bound.

Each one-step Jacobian has determinant $1-\delta$, so
$\det A_\delta=(1-\delta)^n$. Equations
\eqref{eq:lower-angle}--\eqref{eq:lower-continuation} imply
\begin{equation*}
 \det A_\delta-\left(\frac{\operatorname{tr}A_\delta}2\right)^2
 \ge e^{-Cn}>0
\end{equation*}
after increasing $K_\rho$. Write its eigenvalues as $a\pm ib$,
where $b>0$, and set $J=(A_\delta-aI)/b$. Then $J^2=-I$ and
$\norm J\le e^{Cn}$. Define
\begin{equation*}
 |v|_*^2=\norm v^2+\norm{Jv}^2.
\end{equation*}
In this inner product $J$ is orthogonal and skew-adjoint.
Consequently,
\begin{equation}\label{eq:lower-adapted-norm}
 |A_\delta v|_*=(1-\delta)^{n/2}|v|_*,\qquad
 \norm v\le |v|_*\le e^{Cn}\norm v.
\end{equation}

For $|v|_*\le e^{-Cn}$, Taylor's theorem at $u_\delta$,
\eqref{eq:lower-continuation}, and the third-derivative bound give
\begin{equation*}
 |P_\delta(u_\delta+v)-u_\delta|_*
 \le (1-\delta)^{n/2}|v|_*
       +e^{Cn}\delta|v|_*^2+e^{Cn}|v|_*^3.
\end{equation*}
Choose $C_2$ large enough. On the ball
$|v|_*\le e^{-C_2n}\sqrt\delta$, the last two terms sum to at
most $\delta|v|_*/2$. Since $n\ge8$ and $0<\delta<1$,
$(1-\delta)^{n/2}\le1-\delta$. Thus this ball is invariant
and distances to $u_\delta$ decrease by a factor at most
$1-\delta/2$. Meanwhile,
$|u-u_\delta|_*\le e^{Cn}\delta$, which is inside this ball
for sufficiently large $K_\rho$. All constants were chosen in a
finite sequence, and each required smallness condition involves
only a fixed product or power of $e^{Cn}$. One threshold
$\delta\le e^{-K_\rho n}$ therefore satisfies them all.

It follows that $P_\delta^j(u)\to u_\delta$. We can also make
$\norm{u_\delta-u}\le s_0/2$, uniformly in $n$, since
$s_0=A\cos(\pi/n)\ge A\cos(\pi/8)$. The first coordinate
of $u_\delta$ is then nonzero. This subsequence does not approach
the minimizer of \eqref{eq:lower-objective}, so heavy-ball fails
to converge with the prescribed initialization $u=(s_0,s_0)$.

\step{5. Necessary damping and the weak quadratic mode.}
If the chosen parameters give convergence for every objective in
\eqref{eq:lower-class},
Step~4 and \eqref{eq:lower-period-scale} imply, for some
$D'_\rho>0$,
\begin{equation}\label{eq:lower-necessary-damping}
 \delta=1-\beta>\exp(-D'_\rho/\sqrt\alpha).
\end{equation}
For $\delta\ge1$ this condition is automatic; thus negative
momentum parameters are included. The objective may depend on the
chosen parameters, while the analytic radius $\rho$ remains fixed.

On the scalar quadratic of curvature $1/\kappa$, put
$s=\alpha/\kappa$. Let $r_1,r_2$ be the roots of
$r^2-(1+\beta-s)r+\beta$ and let $r=\max_i|r_i|<1$.
The identities
\begin{equation*}
 s=(1-r_1)(1-r_2),\qquad
 \delta=(1-r_1)+r_1(1-r_2)
\end{equation*}
give
\begin{equation}\label{eq:lower-root-gap}
 1-r\le\min\{\sqrt s,2s/\delta\}.
\end{equation}
Indeed, $1-r\le\min_i|1-r_i|$, the product of those two
absolute values is $s$, and at least one is at least $\delta/2$.

With the initialization $x_{-1}=x_0=1$, the scalar iterates have
generating function
\begin{equation*}
 \sum_{j\ge0}x_jz^j
 =\frac{1-\beta z}{1-(1+\beta-s)z+\beta z^2}.
\end{equation*}
When $\beta\ne0$, its numerator cannot cancel a pole because
$s>0$. The power-series radius therefore yields
$\limsup_j|x_j|^{1/j}=r$, including repeated and complex roots.
For $\beta=0$, the same identity follows from scalar gradient
descent. A geometric objective estimate with a finite prefactor
consequently requires $r^2\le1-\gamma_\kappa$, hence
$\gamma_\kappa\le2(1-r)$.

Split at $\sqrt\alpha=4D'_\rho/\log\kappa$. Below this
threshold, \eqref{eq:lower-root-gap} gives
$1-r\le4D'_\rho/(\sqrt\kappa\log\kappa)$. Above it,
\eqref{eq:lower-necessary-damping} gives
$\delta>\kappa^{-1/4}$, and
\begin{equation*}
 1-r\le\frac{2\alpha}{\kappa\delta}
 <8\kappa^{-3/4}
 =O((\sqrt\kappa\log\kappa)^{-1}).
\end{equation*}
This proves the claimed restriction on $\gamma_\kappa$.

\step{6. A lower bound on the iteration count.}
For the same weak quadratic, summing the velocity recurrence with
$x_{-1}=x_0=1$ gives
\begin{equation}\label{eq:lower-rest-identity}
 x_k=1-s\sum_{j=0}^{k-1}
       \frac{1-\beta^{k-j}}{1-\beta}x_j.
\end{equation}
For $-1<\beta<1$, these weights are nonnegative and at most
$\min\{k-j,2/\delta\}$. Let $k$ be the first index with
$x_k\le1/\sqrt2$. All earlier amplitudes are positive; applying
\eqref{eq:lower-rest-identity} at those earlier indices also
shows that they are at most one. Therefore
\begin{equation*}
 1-\frac1{\sqrt2}
 \le s\min\left\{\frac{k(k+1)}2,\frac{2k}\delta\right\}.
\end{equation*}
For sufficiently large $\kappa$, this gives
\begin{equation*}
 k\ge c\max\left\{\sqrt{\frac\kappa\alpha},
                          \frac{\kappa\delta}\alpha\right\}
\end{equation*}
with an absolute constant $c>0$. For every $j<k$, we have $x_j>1/\sqrt2$,
so $F(x_j)=x_j^2/(2\kappa)>F(x_0)/2$. The first iterate to halve
the initial error on this quadratic therefore has index at least $k$.
Using the same split
in $\alpha$, the first term is at least a constant depending only
on $\rho$ times $\sqrt\kappa\log\kappa$ below the threshold;
above it, the second is at least $\kappa^{3/4}/4$.
This proves \eqref{eq:analytic-halving-lower} and completes the
proof.
\end{proof}

\end{document}